\documentclass[a4paper,10pt]{article}
\DeclareRobustCommand{\mathrm}[1]{\ifmmode\text{\upshape #1}\else\text{\upshape #1}\fi}

\usepackage{amssymb}
\usepackage{color,xcolor}

\usepackage{amsthm}

\usepackage{amsmath}
\usepackage{graphicx}
\usepackage{mathrsfs}

\usepackage{amsfonts}

\usepackage{enumerate,amsmath,amssymb,amsthm}
\usepackage{enumerate,amsmath,amssymb,amsthm}

\usepackage{hyperref}
\hypersetup{
    colorlinks=true,
    linkcolor=blue
}

\usepackage{accents}

\usepackage{etoolbox}
\usepackage{mathtools}
\makeatletter

\patchcmd{\@maketitle}
  {\uppercasenonmath\@title}
  {}
  {}{}
\patchcmd{\@maketitle}
  {\MakeUppercase{\@title}}
  {\@title}
  {}{}

\patchcmd{\@setauthors}
  {\MakeUppercase}
  {}
  {}{}

\patchcmd{\@setaddresses}
  {\scshape}
  {\normalfont}
  {}{}
\makeatother

\usepackage{comment}

\usepackage{mathtools}
\mathtoolsset{showonlyrefs=true}

\numberwithin{equation}{section}
\def\theequation{\arabic{section}.\arabic{equation}}
\newcommand{\be}{\begin{eqnarray}}
\newcommand{\ee}{\end{eqnarray}}
\newcommand{\ce}{\begin{eqnarray*}}
\newcommand{\de}{\end{eqnarray*}}
\newtheorem{theorem}{Theorem}[section]
\newtheorem{lemma}[theorem]{Lemma}
\newtheorem{remark}[theorem]{Remark}
\newtheorem{definition}[theorem]{Definition}
\newtheorem{proposition}[theorem]{Proposition}

\newtheorem{corollary}[theorem]{Corollary}
\newtheorem{assumption}{Assumption}[section]

\let\dotlessi\i
\def\d{\text{\rm{d}}}
\def\dx{\text{\rm{d}}x}
\def\ds{\text{\rm{d}}s}

\def\i{\mathrm{i}}
\def\Re{\operatorname{Re}}
\def\Im{\operatorname{Im}}
\def\E{\mathbb{E}}
\def\R{\mathbb{R}}
\def\P{\mathbb{P}}

\def\vep{\varepsilon}

\allowdisplaybreaks
\usepackage{color}

\allowdisplaybreaks

\newcommand\dela[1]{}

\title{Finite time extinction for stochastic nonlinear Schr\"odinger  equations with nonlinear damping}

\author{Zdzis{\l}aw Brze\'{z}niak$^{a}$\footnote{E-mail: zdzislaw.brzezniak@york.ac.uk (Z. Brze\'{z}niak)},  ~~ Jianliang Zhai$^{b}$\footnote{E-mail: zhaijl@ustc.edu.cn (J. Zhai)},~~  and  Jiahui Zhu$^c$\footnote{E-mail: jiahuizhu@zjut.edu.cn (J. Zhu, corresponding author)} \\
{\small{$a.$   Department of Mathematics, University of York,  York, UK}}\\
{\small{ $b.$ School of Mathematical Sciences, University of Science and Technology of China, Hefei, China}}\\
{\small{ $c.$    School of Mathematical Sciences, Zhejiang University of Technology, Hangzhou, China}}
}

\begin{document}
\date{}
\maketitle

\begin{abstract}
In this paper, we investigate the stochastic nonlinear Schr\"odinger equation with a power-type nonlinearity and a non-Lipschitz sublinear damping term on compact Riemannian manifolds without boundary. Under suitable conditions on the parameters, we establish  global well-posedness, mean-square exponential decay in the Sobolev space $H^1$, and almost-sure finite time extinction for arbitrary initial data in $H^1$ in dimensions one and two. Notably, in two dimensions, our argument employs Strichartz estimates and requires neither $H^2$ regularity of the initial data nor a smallness assumption on the initial mass. To the best of our knowledge, this extinction result is new even in the deterministic setting. Moreover, when the sublinear damping parameter $\alpha$ is sufficiently small, our two-dimensional extinction result also covers mass-supercritical nonlinearities.
\end{abstract}



\section{Introduction}

The phenomenon of finite time extinction in evolution equations has garnered significant attention, particularly in models involving nonlinear damping.  Finite time extinction and stabilization are qualitative
features of dissipative evolution equations, in which a solution vanishes or reaches an equilibrium after a finite time.  Sublinear absorption can induce finite time extinction, as illustrated by semilinear heat equations with strong absorption \cite{FH1987} and scalar conservation laws with sublinear damping \cite{BCE2020}. Related stabilization phenomena arise in mechanical systems with dry or strong friction. Finite time stabilization under suitable assumptions has been studied for nonlinear oscillators subject to Coulomb friction \cite{AAC2006} and for wave equations with nonsmooth damping \cite{BCD2007}. For continuous sublinear friction, the dynamics can be more delicate, as finite time arrival at equilibrium may coexist with convergence occurring only as time tends to infinity \cite{AD2003}. These examples highlight the role of the interaction between nonlinear damping and the underlying evolution.

Nonlinear Schr\"odinger equations with damping also arise in nonlinear optics as models for the propagation of optical fields in dissipative media \cite{BD20}. In particular, sublinear damping can be interpreted as a singular limit of certain saturating non-Kerr response laws \cite{BD22}. In this optical interpretation, the evolution variable may represent propagation distance, so finite time extinction corresponds to complete attenuation after a finite propagation distance within the idealized model.

In this paper, we study global well-posedness, exponential decay, and finite time extinction for  a  stochastic nonlinear Schr\"odinger equation on a $d$-dimensional ($d=1,2$) compact Riemannian manifold without boundary $(M, g)$ of the form
\begin{align}\label{eq-main}
\begin{aligned}
\d u(t)  &=\i\Delta u(t) \d t-\i\lambda|u(t)|^{2\sigma_1}u(t)\d t-a|u(t)|^{2\sigma_2}u(t)\d t-  (\gamma+\i\eta)  \frac{u(t)}{|u(t)|^{\alpha}}  \d t - \i   u(t) \circ \d W(t)\\
u(0) & =u_0,
\end{aligned}
\end{align}
 where  $u:[0, \infty) \times M \times \Omega \rightarrow \mathbb{C}$,  $\Delta$ is the Laplace-Beltrami operator on $M$, $\alpha \in (0, 1)$,   $W(t)$ is a spatially colored $L^2(M;\mathbb{R})$-valued  Wiener process, explicitly given by
$$W(t,x)=\sum_{m=1}^{\infty}e_m(x)\beta_m(t),\quad t\geq 0,x\in M,$$
where $e_m, m \in \mathbb{N}$, are real-valued functions, and $\beta_m, m \in \mathbb{N}$, are independent real-valued $\mathbb{F}$-Brownian motions on a filtered probability space $(\Omega, \mathcal{F}, \mathbb{P}, \mathbb{F})$. Here $\circ\,\d W$ denotes Stratonovich integration, and $u/|u|^\alpha$ is defined to be zero at $u=0$.

For deterministic Schr\"odinger equations,  homogeneous sublinear damping, analogous to strong friction in mechanics, can produce  finite time extinction. This phenomenon was first rigorously studied in this setting by Carles and Gallo \cite{CG11}. They considered the equation on a compact manifold and proved that in the one-dimensional case, weak solutions with initial data in the energy space $H^1$ vanish completely in finite time. However, in the two and three dimensional cases, proving this finite time stabilization required the assumption of extra regularity on the initial datum, specifically in $H^2$.  Carles and Ozawa in \cite{CO15} expanded upon this framework by studying the nonlinear Schr\"odinger equation with a power nonlinearity, harmonic confinement, and a combination of sublinear and superlinear damping.
The superlinear damping  is introduced to prevent finite time blow-up caused by the focusing power nonlinearity. Within this extended framework, they proved finite time extinction in one and two dimensions. However, in two dimensions, the extinction result requires additional restrictions on the initial data and the power nonlinearity.

Related work by B\'egout and D{\'{\dotlessi}}az \cite{BD20,BD22,BD23} developed a functional framework for Schr\"odinger equations with singular, non-Lipschitz damping of the form $b|u|^{-(1-m)}u$, where $m\in[0,1)$ and $b\in\mathbb C$ satisfies suitable dissipativity conditions.
For $0<m<1$, this nonlinearity has the same sublinear power structure as the damping considered here, with $m=1-\alpha$. Using maximal monotone operator theory to handle the singular damping, they established well-posedness and obtained finite time extinction under suitable assumptions. Their subsequent work \cite{BD24} treated  the saturated case $m=0$ on unbounded domains.

In these works, the  use of  $H^2$ regularity of  the initial data for  multidimensional models is  rooted in the  interplay between spatial dimension, Sobolev embeddings, and the limited regularity of the nonlinear damping.  Their extinction argument can be illustrated by a differential inequality for the mass  $y(t)=\|u(t)\|_{L^2}^2$  of the form $y'+Cy^\delta\leq0$ , where $C>0$. This inequality guarantees finite time extinction  when  $0<\delta<1$. Through the  Gagliardo--Nirenberg inequality, the  exponent $\delta$ depends   on the spatial dimension and the order of the controlled Sobolev norm. With only $H^1$  control, the condition $\delta<1$ holds  in one dimension, whereas  $H^2$   control allows this condition in dimensions up to three. The required second-order estimates are obtained by estimating $\partial_tu$ and then using the equation,   together with bounds on its remaining terms, to control $\Delta u$. When the available upper bound for $H^2$-norm grows in time, as in \cite{CO15}, the coefficient in the mass inequality is time dependent.  This argument yields finite time extinction when the accumulated damping exceeds the initial mass contribution, leading to the smallness condition in that work.

In \cite{CO15}, on  two-dimensional domains, Carles and Ozawa obtained an exponential decay of the $L^2$-norm for initial data in the energy space $\Sigma^1$. However, their  finite time extinction result requires higher regularity $u_0 \in \Sigma^2$ (where $\Sigma^2$ is  an $H^2$-type space with potential weights)  and a sufficiently small initial mass relative to a bound on the $\Sigma^2$-norm. Furthermore, their extinction result in 2D was constrained by the power of the nonlinearity, specifically requiring $1/2 \le \sigma_1 \le 3/2$. Related studies by B\'egout and D{\'{\dotlessi}}az \cite{BD20,BD22,BD23,BD24} address finite time extinction and stabilization for Schr\"odinger equations with the same type of singular damping, with the two-dimensional extinction results in these works also relying on $H^2$-type regularity of the initial data and uniform $L^2$ control of $\Delta u$.

At the same time, realistic physical systems are often subject to random fluctuations and stochastic perturbations from their environment. This raises the question of whether finite time extinction persists in the
presence of random phase perturbations. Over the past two decades, the well-posedness and blow-up behavior of stochastic nonlinear Schr\"odinger (NLS) equations have been extensively studied.  In their pioneering work,  de Bouard and Debussche \cite{BD99} examined the stochastic NLS with conservative linear noise in $L^2(\R^d)$. Similar results were subsequently established in \cite{BD03}  for conservative stochastic NLS in $H^1(\mathbb{R}^d)$.  Further advances in the energy-space theory were obtained by Barbu, R{\"o}ckner and Zhang \cite{BRZ16}. Hornung constructed global martingale solutions in a framework covering unbounded domains and non-compact manifolds \cite{Hor20}, while Zhang established global well-posedness in the defocusing mass-critical and energy-critical cases \cite{Zhang23}. See also \cite{BHM20,BLZ21,ZLZ26} for related results on stochastic nonlinear Schr{\"o}dinger equations driven by L{\'e}vy noise.

On compact manifolds, the geometry changes the dispersive estimates available for the analysis. Brze{\'z}niak and Millet developed stochastic Strichartz estimates and established existence and uniqueness results, including global energy-space solutions on two-dimensional compact manifolds under suitable assumptions \cite{BM14}. Brze{\'z}niak, Hornung and Weis subsequently constructed global martingale solutions in the energy space for subcritical nonlinearities in a framework encompassing compact manifolds and bounded domains, and proved pathwise uniqueness in the two-dimensional setting \cite{BHW2019}.

The influence of noise on finite time blow-up has also received considerable attention. Early blow-up results for focusing stochastic NLS were established by de Bouard and Debussche \cite{BD02,BD05}.  More recent developments include the construction of log-log blow-up solutions by Fan, Su and Zhang \cite{FSZ22}, minimal-mass blow-up solutions by Su and Zhang \cite{SZ23}, and stochastic multi-bubble blow-up solutions in dimensions one and two, together with conditional uniqueness results, by Su and Zhang \cite{SZ25}.
Recent work of Millet and Roudenko provides positive-probability blow-up criteria for positive-energy initial data in the intercritical and energy-critical regimes, under suitable threshold and finite-variance assumptions and sufficiently small additive or multiplicative noise \cite{MR26,MR26b}. While the above works concern finite time blow-up under stochastic perturbations, the present work focuses on finite time extinction induced by sublinear damping.

Finite time extinction has been studied for several classes of stochastic diffusion equations.  Barbu, Da Prato and R{\"o}ckner \cite{BDPR2009,BDPR2012} obtained quantitative bounds on extinction probabilities for fast diffusion equations driven by linear multiplicative noise, yielding finite time extinction with positive probability under suitable assumptions.  R{\"o}ckner and Wang \cite{RW2013} developed general extinction criteria based on It\^o-type norm inequalities and semigroup estimates, with applications to fast diffusion equations with fractional Laplacians and singular diffusion equations associated with the Zhang model. For the latter model, they obtained almost-sure finite time extinction and exponential integrability of the extinction time under appropriate assumptions, including sufficiently small noise.   Gess established almost-sure finite time extinction for stochastic sign fast diffusion equations with spatially dependent linear multiplicative noise, using a pathwise transformation and estimates adapted to the singular diffusion structure, see \cite{Gess2015}. More recently, Hong, Li and Liu in \cite{HLL26} obtained almost-sure finite time extinction for a class of stochastic evolution equations driven by nonlinear multiplicative noise under an  coercivity condition on the drift and suitable structural conditions on the noise, with applications to fast diffusion equations and singular $p$-Laplace equations with source terms.

For the fast diffusion and singular $p$-Laplace equations discussed above, the extinction proofs use the dissipative properties of the nonlinear spatial operators,  together with It\^o estimates or pathwise estimates.  In the singular $p$-Laplace equation with a quadratic heat source in \cite{HLL26}, the structural conditions on the nonlinear noise ensure that the negative noise correction in an It\^o estimate controls the growth caused by the heat source.
 For equation \eqref{eq-main}, however, the Schr\"odinger operator and the Hamiltonian power nonlinearity do not contribute to the mass dissipation, and neither does the  Stratonovich noise. The mass decreases through the damping terms, with the sublinear damping responsible for finite-time extinction.

 The difficulty is to establish the almost-sure extinction in the presence of dispersion, the power nonlinearity, and the  stochastic perturbations for arbitrary initial data in the natural energy space $H^1$. The main challenge arises in two dimensions, where the standard interpolation argument combining sublinear damping with a uniform $H^1$ bound yields only a linear differential inequality for the squared $L^2$-norm and therefore does not yield finite time extinction. A further difficulty is that  trajectories of the solution in the stochastic case  generally lack classical time differentiability. Consequently, the classical method of estimating the time derivative $\partial_t u$ used in the deterministic  setting for $d=2$ cannot be applied directly.

Our main contributions are twofold, namely the existence and  uniqueness of solutions and the finite time extinction. In two dimensions, our finite time extinction result holds for arbitrary $H^1$ initial data under the stated parameter assumptions and is,  to the best of our knowledge, new even in the deterministic setting.  In the compact-manifold setting, this removes the $H^2$ regularity and small-mass assumptions required in \cite[Theorem 1.7]{CO15}. Let us emphasize that the first contribution is motivated by the second one. Let us next describe these achievements in more detail.
\begin{itemize}
\item Existence and uniqueness: We establish the existence and  pathwise uniqueness of   global solutions to the stochastic nonlinear Schr\"odinger equation \eqref{eq-main} for any initial data in $H^1(M)$, in both the focusing and defocusing cases, including mass-supercritical powers under our parameter assumptions. A difficulty arises from the sublinear
damping map
\begin{align*}
g:\mathbb{C}\to\mathbb{C},\qquad
g(z)=\frac{z}{|z|^{\alpha}} \quad (z\neq0),\qquad g(0)=0.
\end{align*}
For $0<\alpha<1$, this map is only $(1-\alpha)$-H{\"o}lder continuous and fails to be locally Lipschitz at the origin, where its derivative becomes singular. Consequently, standard arguments based on local Lipschitz continuity do not apply directly. To overcome this difficulty, we introduce a regularization tailored to the structure of the damping and first establish the existence and  uniqueness of solutions to the regularized equations, together with uniform energy estimates. More precisely, we construct martingale solutions via a modified Faedo–Galerkin scheme based on the Littlewood–Paley decomposition. In the case of a  two-dimensional compact manifold, we employ the Strichartz estimates to establish the pathwise uniqueness. In the spatial dimensions one and two, we also obtain the exponential decay estimates in the $H^1$-norm, uniformly with respect to the regularization parameter. To pass to the limit as $\vep\to 0$ in the regularized equations, we adopt a direct Cauchy convergence argument. Unlike the approach in the deterministic case \cite{CG11},  which relies on compactness arguments, we show that the regularized solutions form a Cauchy sequence  in the space $L^2(\Omega ; L^{\infty}(0, T ; L^2(M)))$. This gives strong convergence of the full regularized family in
$L^2(\Omega;C([0,T];L^2(M)))$. Subsequences are used for almost-sure convergence and for the additional compactness arguments. Combining this convergence with $H^1$-estimates that are uniform in the regularization parameter $\varepsilon$, we establish the existence of global solutions to equation \eqref{eq-main} in $H^1(M)$, while uniqueness follows from the monotonicity of the damping map with respect to the real inner product on $\mathbb{C}$, together with suitable estimates for the remaining nonlinear terms.

\item Finite Time Extinction in 2D with Weakened Regularity: Another main contribution of this work is to establish finite time extinction at the natural energy regularity for a class of damped stochastic nonlinear Schr{\"o}dinger equations in two dimensions. For every initial datum in $H^1$, we prove that the solution reaches zero in finite time and remains identically zero thereafter, without imposing a smallness condition on the initial datum or requiring $H^2$ regularity. The central challenge is therefore to obtain enough space-time integrability to prove finite time extinction at the $H^1$ level, relying solely on estimates that do not require time differentiability of the stochastic solutions.   We use Strichartz estimates to establish that $u$ belongs to $L^r(\Omega;L^q(0,T;H^{1-\alpha-\nu-\frac1q,p}(M)))$, for suitable exponents $r,p,q$ and $\nu>0$. Interpolating between the spaces $L^{2-\alpha}(M)$, $H^1(M)$  and $H^{1-\alpha-\nu-\frac1q,p}(M)$, we  control the $L^2(M)$-norm and obtain  finite time  extinction.   This novel method eliminates the strict $H^2$ spatial requirement. Under our parameter assumptions, we obtain exponential decay in mean square  in the  $H^1$-norm.   By comparison, the decay estimate in \cite[Theorem~1.7(1)]{CO15} is formulated in the $L^2$-norm, together with uniform control in the energy space. Our $H^1$ decay estimate is a key ingredient in the proof of finite time extinction for arbitrary $H^1$ initial data in two dimensions.
Moreover, our two-dimensional extinction result allows any power exponent $\sigma_1>0$, provided that $\alpha>0$ is sufficiently small and  the conditions on the remaining parameters ensuring global well-posedness are satisfied. Together with the requirement of only $H^1$ initial regularity and the absence of a smallness condition on the initial mass,  this improves upon the regularity and parameter restrictions in \cite[Theorem~1.7(2)]{CO15}, where finite-time extinction requires second-order energy regularity, sufficiently small initial mass relative to a bound on that norm, and $1/2\leq\sigma_1\leq3/2$.

\end{itemize}

 Our main result is summarized in the following theorem:
\begin{theorem}\label{Th-main}
Let $M$ be a compact Riemannian manifold without boundary of dimension $d\in\{1,2\}$.  Assume that $\alpha\in (0,1)$ and $\sigma_1\in(0,\infty)$. We  assume that Assumptions \ref{ass-noise}, \ref{assum-main-b}, and \ref{assu-sigma2} hold.   If $d=2$, we assume further that
\begin{equation}\label{eqn-sigma-d=2}
 \begin{aligned}
  &\alpha\in (0,\frac12)      \mbox{ when } \sigma_1\in(0,1],
  \\
  &\alpha\in (0,\frac1{2\sigma_1}) \mbox{ when } \sigma_1\in(1,\infty).
 \end{aligned}
\end{equation}

Then   for every $u_0 \in H^1(M)$ there exists a unique solution $u$ of Equation   \eqref{eq-main}  in the sense of Definition \ref{defi-solu-weak}.
Moreover, there exist constants $\kappa >0 $ and  $C>0$, independent of $t$,   such that
\begin{align}\label{eq-expo}
 \E \|u(t)\|_{H^1}^2\leq C e^{-\kappa t},\quad \mbox{for any}\quad t\geq 0.
\end{align}
Let $\tau_e$ be the following extinction time
\begin{align}\label{eqn-tau_eps}
\tau_e:=\inf \left\{t \geq 0:  \Vert u(t)\Vert_H=0\right\}.
\end{align}
Then \[\mathbb{P}(\tau_e<\infty)=1\]  and, almost surely, for any $t\geq \tau_e$,
\begin{align}\label{eqn-tau_eps-after}
   u(t,x)=0,\quad \text{for almost every } x\in M.
\end{align}
\end{theorem}

\begin{remark}
    In dimension two, condition \eqref{eqn-sigma-d=2} restricts the singularity exponent $\alpha$ in terms of the power exponent $\sigma_1$. For $\sigma_1>1$,  the higher the nonlinearity exponent $\sigma_1$ in our problem, the smaller the upper bound on the singularity exponent $\alpha$ allowed by \eqref{eqn-sigma-d=2}. This condition, together with the established moment bounds, ensures that for every $T>0$, $u\in L^{2\sigma_1}\bigl(\Omega; L^{2\sigma_1}(0,T;L^\infty(M))\bigr)$,  which provides the almost-sure space-time integrability required in the uniqueness proof. The bound $\alpha<1/2$ is also used in the two-dimensional extinction argument.

If the Hamiltonian power nonlinearity $-\mathrm i\lambda |u|^{2\sigma_1}u$ is omitted, the well-posedness argument extends to every $0<\alpha<1$, under  Assumptions \ref{ass-noise} and \ref{assum-main-b}. Indeed, the monotonicity of the damping terms gives an $L^2$ contraction estimate for two solutions driven by the same noise, so the space--time integrability used above is no longer needed for uniqueness. However, the present two-dimensional extinction argument still requires $\alpha<1/2$, even when this power nonlinearity is absent. This restriction arises from combining the $1/q$-derivative loss in the Strichartz estimate used here with the $H^{1-\alpha-\nu}$ regularity available for the sublinear damping term.

\end{remark}

A natural direction for future work is to investigate finite time extinction for the corresponding equation on $\mathbb{R}^2$, with initial data in a suitable weighted energy space. The main issue is to replace the finite-volume estimates used here by weighted interpolation inequalities and to obtain the spatial moment bounds needed to close the extinction argument.

The remainder of the paper is structured as follows. Section \ref{sec-pre} sets up the precise mathematical framework and details the core assumptions of our study. To pave the way for our main analysis, Section \ref{sec-pre} also provides the essential compactness results. In Section \ref{sec-re}, we introduce the regularized approximation model. In Section \ref{sec-EP}, using the  Galerkin approximation, we not only prove the well-posedness and pathwise uniqueness of this regularized equation but also establish crucial a priori bounds and exponential decay estimates. Drawing upon these preparatory results, Section \ref{sec-proof} is ultimately dedicated to the complete proof of our main theorem (Theorem \ref{Th-main}). The appendix \ref{sec-app} contains auxiliary results for the sublinear damping.

\section{Preliminaries}\label{sec-pre}
Let $M$ be a compact $d$-dimensional Riemannian manifold (without boundary). For $x_1, x_2 \in M$,  we will denote by $|x_2-x_1|$ the Riemannian distance between $x_1$ and $x_2$. We write $\d x$ for the Riemannian volume measure on $M$. By $L^p(M;\mathbb{C})$, $p \in[1, \infty]$ (or $L^p(M)$, when there is no risk of confusion) we will denote the classical real Banach space of all [equivalence classes of ] $\mathbb{C} \cong \mathbb{R}^2$-valued $p$-integrable functions on $M$, endowed with the classical norm   $\|\cdot\|_{L^p}$. We further abbreviate    $H:=L^2(M;\mathbb{C})$   with the scalar product
\begin{align*}
(u, v)_{H}=\operatorname{Re} \int_{M} u(x) \overline{v(x)}\d  x.
\end{align*}

Note that $H$ is a real Hilbert space with this scalar product, which induces the same norm as the standard complex inner product $\int_M u(x)\overline{v(x)}\,dx$.
Let $H^m(M, \mathbb{C})$ (or simply $H^m(M)$) be the classical Sobolev spaces equipped with their usual norms $\|\cdot\|_{H^{m}}$.

Let $\Delta$ denote the Laplace--Beltrami operator on $L^2(M)$. It generates the strongly continuous contraction  semigroup $(e^{t\Delta})_{t\geq 0}$, which extends consistently to a strongly continuous
contraction semigroup on $L^p(M)$ for $1\leq p<\infty$.
For every $s\in\mathbb{R}$, the fractional power $(I-\Delta)^{s/2}$ is defined on its natural domain in $L^2(M)$ by the spectral calculus. For $1\leq p<\infty$ and $s\geq 0$, we define the
Bessel potential spaces
\begin{align*}
  H^{s,p}(M):=\left\{u\in L^p(M):u=(I-\Delta)^{-s/2}v\text{ for some }v\in L^p(M)\right\},  
\end{align*}
equipped with the norm
\begin{align*}
\|u\|_{H^{s,p}}:=\|v\|_{L^p},\qquad u=(I-\Delta)^{-s/2}v,
\end{align*}
where $v$ is uniquely determined by $u$. For $s<0$, we define $H^{s,p}(M)$ as the completion of $L^p(M)$ with respect to the norm
\begin{align*}
\|u\|_{H^{s,p}}:=\bigl\|(I-\Delta)^{s/2}u\bigr\|_{L^p}.
\end{align*}
For every $s\in\mathbb{R}$, we write $H^s(M):=H^{s,2}(M)$. In particular, $H^1(M)$ coincides with the classical Sobolev space $W^{1,2}(M)$, and
\begin{align*}
\|u\|_{H^1}^2=\|u\|_{L^2}^2+\|\nabla u\|_{L^2}^2,\qquad u\in H^1(M).
\end{align*}

In the sequel, given two Banach spaces $E$ and $F$, we denote by $\mathcal{L}(E, F)$ the space of all linear bounded operators $B: E \rightarrow F$ and abbreviate $\mathcal{L}(E):=\mathcal{L}(E, E)$. Furthermore, we write $E \hookrightarrow F$, if $E$ is continuously embedded in $F$, i.e., $E \subset F$ with natural embedding $j \in \mathcal{L}(E, F)$. 
Given the Hilbert space $H$, $C_w([0, T];H)$ stands for the space of all continuous functions from the interval $[0, T]$ to the space $H$ endowed with the weak topology.

For $x, y \geq 0$, we write $x \lesssim_A y$ to indicate $x \leq C_A\, y$ for some constant $C_A > 0$ depending on $A$. We adopt the standard convention that such constants may change from line to line implicitly. We will explicitly specify the constant only when its exact value or exact dependence is of particular importance.

\begin{assumption}\label{ass-noise}
Assume  that $e_m\in W^{1,\infty}(M;\mathbb R)$ and that  the spatial coefficients $\{e_m\}_{m=1}^\infty$ satisfy
    \begin{equation}\label{ass-B-H}
       K_e:= \sum_{m=1}^{\infty} \left( \|e_m\|_{L^\infty(M)}^2 + \|\nabla e_m\|_{L^{\infty}(M)}^2 \right) < \infty.
    \end{equation}
\end{assumption}

\noindent Then, equation \eqref{eq-main} can be rewritten as the It\^o form
\begin{align}\label{eqn-Ito}
\begin{split}
\d u(t)  &=\i\Delta u(t) \d t-\i\lambda|u(t)|^{2\sigma_1}u(t)\d t-a|u(t)|^{2\sigma_2}u(t)\d t- (\gamma+\i\eta)\frac{u(t)}{|u(t)|^{\alpha} }\d t\\
&\quad\quad- \i  \sum_{m=1}^{\infty}e_m u(t)   \d \beta_m(t)- \mu u(t)\mathrm{d} t,\\
u(0,\cdot)&=u_0,
\end{split}
\end{align}
where
\begin{align*}
\mu(x):=\frac{1}{2}\sum_{m=1}^{\infty} e_m^2(x),\quad x\in M.
\end{align*}
is the coefficient of the Stratonovich correction term.

\begin{assumption}\label{assum-main-b}
  Assume that $\alpha\in(0,1)$ and
   \begin{align}\label{assm-b}
    \gamma>0,\quad |\eta|<\frac{2\gamma\sqrt{1-\alpha}}{\alpha}.
   \end{align}

 \end{assumption}

\begin{assumption}\label{assu-sigma2}
We assume the parameters $\lambda \in \{-1,1\}$, $a>0$, $\sigma_1$ and $\sigma_2$ fall into one of the following two regimes
\begin{itemize}
\item[(i)] linear damping regime $\sigma_2=0$:
\begin{itemize}
\item[(a)] Defocusing case: $\lambda=1$ and $\sigma_1\in(0,\infty)$; or
\item[(b)] Focusing subcritical case: $\lambda=-1 $ and $\sigma_1\in(0,\frac2{d})$.
\end{itemize}
\item[(ii)] Superlinear damping regime:   \[\sigma_2> \sigma_1>0. \]
\end{itemize}
\end{assumption}

The energy  for the nonlinear Schr\"odinger equation is given by
\begin{align*}
\mathcal{E}(u)
&=\frac12\|\nabla u\|_H^2+\frac{\lambda}{2\sigma_1+2}\|u\|_{L^{2\sigma_1+2}}^{2\sigma_1+2}.
\end{align*}

\begin{definition}\label{defi-solu-weak}
Let $T>0$ and $u_0\in H^1(M)$. Fix a filtered probability space $(\Omega,\mathcal F,\mathbb P,\mathbb F)$ satisfying the usual conditions and a sequence $\{\beta_m\}_{m\ge1}$ of independent standard real $\mathbb F$-Brownian motions.
 An $H$-valued, $\mathbb{F}$-adapted process $u$ is said to be a solution to equation \eqref{eq-main} if
\begin{itemize}
    \item[\textup{(i)}] $u\in C([0,T];H)\cap C_w([0,T];H^1(M))$, $\P$-a.s.;
    \item[\textup{(ii)}] $\mathbb E\sup_{t\in[0,T]}\|u(t)\|_{H^1(M)}^2<\infty$;
    \item[\textup{(iii)}]$\mathbb P$-almost surely, for all $t\in[0,T]$,
\begin{align}\label{eq-main-solution}
u(t) & = u_0+ \int_0^t \i\Delta u(s) \d s-\int_0^t \i\lambda|u(s)|^{2\sigma_1}u(s)\d s-\int_0^t a|u(s)|^{2\sigma_2}u(s)\d s \nonumber \\
&-\int_0^t (\gamma+\i\eta) \frac{u(s)}{|u(s)|^{\alpha} } \d s -\int_0^t \mu u(s) \mathrm{d} s -\int_0^t \i  \sum_{m=1}^{\infty}e_m u(s)   \d \beta_m(s).
\end{align}
 in $H^{-1}(M)$, with the convention $u/|u|^\alpha=0$ at $u=0$.
\end{itemize}
 A global solution is a process satisfying these conditions on every
finite time interval.

\end{definition}

\begin{remark}
Solutions in Definition~\ref{defi-solu-weak} are strong in the probabilistic sense, as the stochastic basis and
the driving Brownian motions are prescribed. From the PDE point of view, our solution satisfies \eqref{eq-main-solution} as an integral identity in $H^{-1}(M)$, with the spatial regularity specified in Definition~\ref{defi-solu-weak}. Within this regularity class, this formulation is equivalent to the weak formulation, which uses test functions, as well as to the mild formulation, which uses the group generated by $\i\Delta$, see e.g. Proposition 4.2 in \cite{BRZ95}.

\end{remark}

Let us recall the following compactness results, which will be used to obtain a martingale solution as the limit of the Faedo-Galerkin approximation.

We define the space
\begin{equation}\label{eq-ZT}
Z_T:=C\left([0, T], H^{-1}(M)\right) \cap L^{2\sigma_1+2}\left(0, T ; L^{2\sigma_1+2}(M)\right) \cap C_w\left([0, T], H^1(M)\right)
\end{equation}
with the topology $\mathscr{T}_T$ given by the supremum of the corresponding topologies. By $\mathscr{B}\left(Z_T\right)$ we denote the associated Borel $\sigma$-field, i.e. the $\sigma$-field generated by the open sets in the locally convex topology $\mathscr{T}_T$ of $Z_T$.

 We give a criterion for compactness in $Z_T$, see \cite[Proposition 4.2]{BHW2019}.

\begin{proposition}\label{prop-com}Let $K$ be a subset of $Z_T$ and $r>0$ such that
\begin{enumerate}
\item[(a)] $\sup _{u \in K}\|u\|_{L^{\infty}\left(0, T ; H^1(M)\right)} \leq r$;
\item[(b)] $K$ is equicontinuous in $C\left([0, T], H^{-1}(M)\right)$, i.e.
$$
\lim _{\delta \rightarrow 0} \sup _{u \in K} \sup _{|t-s| \leq \delta}\|u(t)-u(s)\|_{H^{-1}(M)}=0 .
$$
\end{enumerate}
Then, $K$ is relatively compact in $Z_T$.
\end{proposition}

In the following, we give a criterion for tightness in $Z_T$.

\begin{definition} Let $\left(X_n\right)_{n \in \mathbb{N}}$ be a sequence of stochastic processes in a Banach space $E$. Assume that for every $\varepsilon>0$ and $\eta>0$ there is $\delta>0$ such that for every sequence $\left(\tau_{n,\vep}\right)_{n \in \mathbb{N}}$ of $[0, T]$-valued stopping times, one has
$$
\sup _{n \in \mathbb{N}} \sup _{0<\theta \leq \delta} \mathbb{P}\left\{\left\|X_n\left(\left(\tau_{n,\vep}+\theta\right) \wedge T\right)-X_n\left(\tau_{n,\vep}\right)\right\|_E \geq \eta\right\} \leq \varepsilon .
$$
In this case, we say that $\left(X_n\right)_{n \in \mathbb{N}}$ satisfies the Aldous condition $[A]$.
\end{definition}

The following lemma, which generalizes \cite[Lemma A.7]{Mo13}, gives us a useful consequence of the Aldous condition $[A]$.
\begin{lemma}
Let $\left(X_n\right)_{n \in \mathbb{N}}$ be a sequence of continuous stochastic processes in a Banach space $E$, which satisfies the Aldous condition $[A]$. Then, for every $\varepsilon>0$ there exists a measurable subset $A_{\varepsilon} \subset C([0, T], E)$ such that

$$
\mathbb{P}^{X_n}\left(A_{\varepsilon}\right) \geq 1-\varepsilon, \quad \lim _{\delta \rightarrow 0} \sup _{u \in A_{\varepsilon}} \sup _{|t-s| \leq \delta}\|u(t)-u(s)\|_E=0 .
$$
\end{lemma}

The deterministic compactness result in Proposition \ref{prop-com} and the above Lemma can be used to get the following criterion for tightness in $Z_T$.

\begin{proposition}Let $\left(X_n\right)_{n \in \mathbb{N}}$ be a sequence of continuous adapted $H^{-1}(M)$-valued processes satisfying the Aldous condition $[A]$ in $H^{-1}(M)$ and
$$
\sup _{n \in \mathbb{N}} \mathbb{E}\left[\left\|X_n\right\|_{L^{\infty}\left(0, T ; H^{1}(M)\right)}^2\right]<\infty .
$$
Then the sequence $\left(\mathbb{P}^{X_n}\right)_{n \in \mathbb{N}}$ is tight in $Z_T$, i.e. for every $\varepsilon>0$ there is a compact set $K_{\varepsilon} \subset Z_T$ with
$$
\mathbb{P}^{X_n}\left(K_{\varepsilon}\right) \geq 1-\varepsilon
$$
for all $n \in \mathbb{N}$.
\end{proposition}

Since the space $Z_T$ is a locally convex space, we use the following generalization to nonmetric spaces.

\begin{proposition}[Skorohod-Jakubowski]\label{prop-SJ-cri} Let $\mathcal{X}$ be a topological space such that there is a sequence of continuous functions $f_m: \mathcal{X} \rightarrow \mathbb{C}$ that separates points of $\mathcal{X}$. Let $\mathcal{A}$ be the $\sigma$-algebra generated by $\left(f_m\right)_m$. Then, we have the following assertions:
\begin{enumerate}
\item[(a)] Every compact set $K \subset \mathcal{X}$ is metrizable.
\item[(b)] Let $\left( \mu_{n}\right)_{n \in \mathbb{N}}$ be a tight sequence of probability measures on $(\mathcal{X}, \mathcal{A})$. Then, there exist a subsequence $\left(\mu_{n_k}\right)_{k \in \mathbb{N}}$, and $\mathcal{X}$-valued Borel measurable random variables $X_k,$  $k \in \mathbb{N}$, and $X$ on a common probability space $(\tilde{\Omega}, \tilde{\mathcal{F}}, \tilde{\mathbb{P}})$ with $\tilde{\mathbb{P}}^{X_k}=\mu_{n_k}$ for $k \in \mathbb{N}$, and $X_k \rightarrow X$,  $\tilde{\mathbb{P}}$-almost surely  for $k \rightarrow \infty$.
\end{enumerate}
\end{proposition}

\begin{corollary}\label{coro-cri}Let $(X_n)_{n \in \mathbb{N}}$ be a sequence of  continuous  adapted $H^{-1}(M)$-valued processes satisfying the Aldous condition $[A]$ in $H^{-1}(M)$ and
$$
\sup _{n \in \mathbb{N}} \mathbb{E}\left[\|X_n\|_{L^{\infty}\left(0, T ; H^{1}(M)\right)}^2\right]<\infty .
$$
Then, there exist a subsequence $\left(X_{n_k}\right)_{k \in \mathbb{N}}$ and $Z_T$-valued random variables $\tilde{X}_k, \tilde{X}$ for $k \in \mathbb{N}$ on a second  probability space $(\tilde{\Omega}, \tilde{\mathcal{F}}, \tilde{\mathbb{P}})$ with $\tilde{\mathbb{P}}^{\tilde{X}_k}=\mathbb{P}^{X_{n_k}}$ for $k \in \mathbb{N}$, and $\tilde{X}_k \rightarrow \tilde{X},$  $\tilde{\mathbb{P}}$-almost surely in $Z_T$ for $k \rightarrow \infty$.
\end{corollary}

\section{Regularized equation}\label{sec-re}

Due to the mathematical difficulties arising from the singular nonlinear term,
 we first introduce the following regularized approximating equation, smoothed with a small  parameter $0< \varepsilon< 1$,
\begin{align}\label{app-main-Eq-1}
  \d u_{\varepsilon}(t)=&[\i\Delta u_{\varepsilon}(t)-\i\lambda|u_{\varepsilon}(t)|^{2\sigma_1}u_{\varepsilon}(t)-a|u_{\varepsilon}(t)|^{2\sigma_2}u_{\varepsilon}(t) -(\gamma+\i \eta) g_{\varepsilon}(u_{\varepsilon}(t))]\d t\nonumber\\
&-\mu u_{\varepsilon}(t) \mathrm{d} t -\i \sum_{m=1}^\infty e_m u_{\varepsilon}(t) \d \beta_m(t) ,  \\
u_{\varepsilon}(0)=&u_0,\nonumber
\end{align}
where
\begin{equation}
g_{\varepsilon}(u)=\frac{u}{(|u |^2+\varepsilon)^{\alpha/2}}   \quad \forall u \in \mathbb{C}.
\end{equation}
For the sake of notational brevity, let us denote the power-type nonlinearities by $$f_i(u)=|u|^{2\sigma_i}u, \quad i=1,2.$$ Furthermore, we define the singular term $$g(u) = \frac{u}{|u|^{\alpha}}$$ for $u \neq 0$, with the standard convention that $g(0) = 0$.

\begin{definition}
Let $T>0$ and $u_0 \in H^1(M)$. A martingale solution to Problem \eqref{app-main-Eq-1} is a system $(\Omega, \mathcal{F}, \mathbb{P}, W, \mathbb{F}, u)$  with
\begin{itemize}
\item A probability space $(\Omega, \mathcal{F}, \mathbb{P})$
\item An $L^2(M;\mathbb{R})$-valued  Wiener process $W$  on $\Omega$ of the form
\begin{align}\label{eq-1115-1}
    W(t,x) = \sum_{m=1}^{\infty} e_m(x) {\beta}_m(t),
\end{align}
where $\{\beta_m\}_{m \in \mathbb{N}}$ is a  sequence of independent, standard real-valued $\mathbb{F}$-Brownian motions;

\item A filtration $\mathbb{F}=\left(\mathcal{F}_t\right)_{t \in[0, T]}$ with the usual conditions;
\item A continuous, $\mathbb{F}$-adapted  $H$-valued process $u$ with paths in $C_w([0,T];H^1(M))$ and $\mathbb{E}\sup_{t\in[0,T]}\|u(t)\|_{H^1}^2<\infty$
such that, $\mathbb P$-almost surely, for all $t\in[0,T]$, the following identity holds  in $H^{-1}(M)$:
\begin{align}
u(t)={}&u_0+\int_0^t\big[\i\Delta u(s)-\i\lambda f_1(u(s))
-af_2(u(s))-(\gamma+\i\eta)g_\vep(u(s))-\mu u(s)\big]\,\d s\nonumber\\
&-\i\sum_{m=1}^{\infty}\int_0^t e_m u(s)\,\d\beta_m(s).
\label{solu-1}
\end{align}

 \end{itemize}

\end{definition}

\begin{definition}
Given a filtered probability space $(\Omega, \mathcal{F}, \mathbb{F},\mathbb{P})$ satisfying the usual conditions and an $L^2(M;\mathbb{R})$-valued  Wiener process $W$ on $\Omega$ with the  representation \eqref{eq-1115-1}, where $\{\beta_m\}_{m\geq1}$ are independent standard real $\mathbb F$-Brownian motions, a strong solution to Problem \eqref{app-main-Eq-1} is a continuous, $\mathbb{F}$-adapted process $u$ with values in $H^{-1}(M)$ such that almost all paths are in $C_w\left([0, T], H^1(M)\right)$,
$$
\mathbb{E}\|u\|_{L^{\infty}(0, T ; H^1)}^2<\infty
$$
and \eqref{solu-1} holds  $\mathbb{P}$-almost surely in $H^{-1}(M)$ for all $t \in[0, T]$.

\end{definition}

\subsection{Galerkin approximation}
In this subsection, we construct a Galerkin approximation  to establish the existence of solutions to the regularized equation \eqref{app-main-Eq-1}.  Fix $\sigma=\max\{\sigma_1,\sigma_2\}$.

Let $S:=I-\Delta$. Then $S$ is selfadjoint, strictly positive and commutes with $A=-\Delta$ on $H$. Moreover, $S$ has a compact resolvent and $\mathcal{D}\left(S^k\right) \hookrightarrow H^1(M)$ holds for every $k \in \mathbb{N}$.  Furthermore, $S$ has upper Gaussian bounds, i.e.  for all $t>0$ there is a measurable function $p(t, \cdot, \cdot): M \times M \rightarrow \mathbb{R}$ with
$$
\left(e^{-t S} f\right)(x)=\int_M p(t, x, y) f(y) \d y, \quad t>0, \quad \text { a.e. } x \in M
$$
for all $f \in H$ and
$$
|p(t, x, y)| \leq \frac{C}{ \operatorname{vol}\big(B(x, t^{\frac{1}{2}})\big)} \exp \left\{-c\frac{|x-y|^2}{t}\right\},
$$
for all $t>0$ and almost all $(x, y) \in M \times M$ with constants $c, C>0$.

The scale of Sobolev spaces on $M$ is given by
$$
H^s(M)=R\left(S^{-\frac{s}{2}}\right)=\mathcal{D}\left(S^{\frac{s}{2}}\right)=\mathcal{D}\left(\left(-\Delta\right)^{\frac{s}{2}}\right), \quad s>0,
$$
The embeddings
$$
H^1(M) \hookrightarrow H^{-1}(M), \quad H^1(M) \hookrightarrow L^{2}(M), \quad H^1(M) \hookrightarrow L^{2\sigma_1+2}(M)
$$
are compact for every $\sigma_1>0$, since $d=1,2$.

Then there is an orthonormal basis $\left(h_n\right)_{n \in \mathbb{N}}$ and a nondecreasing sequence $\left(\lambda_n\right)_{n \in \mathbb{N}}$ with $\lambda_n>0$ and $\lambda_n \rightarrow \infty$ as $n \rightarrow \infty$ and
\begin{align*}
S x=\sum_{n=1}^{\infty} \lambda_n\left(x, h_n\right)_H h_n, \quad x \in \mathcal{D}(S)=\left\{x \in H: \sum_{n=1}^{\infty} \lambda_n^2\left|\left(x, h_n\right)_H\right|^2<\infty\right\} .
\end{align*}
 For $n \in \mathbb{N}_0$, we set
\begin{align*}
H_n:=\operatorname{span}\left\{h_m: m \in \mathbb{N}, \lambda_m<2^{n+1}\right\}.
\end{align*}
Denote the orthogonal projection from $H$ to $H_n$ by $P_n$, i.e.
\begin{align*}
P_n x=\sum_{\lambda_m<2^{n+1}}\left(x, h_m\right)_H h_m, \quad x \in H .
\end{align*}
Although all norms on $H_n$ are equivalent, it is natural to equip $H_n$ with the restriction of the $H$-norm, i.e.
\begin{align*}
\|u\|_{H_n}^2=\sum_{\lambda_m<2^{n+1}}\left|\left(u, h_m\right)_H\right|^2, \quad u \in H_n .
\end{align*}
 As an eigenvector of $S$, each $h_m$ satisfies $h_m \in \bigcap_{k \in \mathbb{N}} \mathcal{D}\left(S^k\right)$. Since  $\mathcal{D}\left(S^k\right) \hookrightarrow H^1(M)$ holds for every $k \in \mathbb{N}$, we obtain that $H_n$ is a closed subspace of $H^1(M)$ for all $n\in\mathbb{N}$. In particular, $H_n$ is a closed subspace of $H^{-1}(M)$.  We have $P_n$ commutes with $(-\Delta)^{\frac12}$ and  $(\operatorname{Id}-\Delta)^{\frac{1}{2}}$. Moreover, $P_n$ is an orthogonal projection in $H$ with range $H_n \subset H^1(M)$ and
\begin{align}\label{est-P_n}
\left\|P_n x\right\|_H \leqslant\|x\|_H, \; x \in H, \quad  \left\|P_n x\right\|_{H^1} \leqslant\|x\|_{H^1}, \; x \in H^1,\quad \text { and } \quad\left\|P_n x\right\|_{H^{-1}} \leqslant\|x\|_{H^{-1}}, \; x \in H^{-1},
\end{align}
 and by density, $P_n$ can be extended to an operator  $P_n:H^{-1}(M) \rightarrow H^{-1}(M)$  with $\|P_n\|_{H^{-1}(M)  \rightarrow H^{-1}(M) } \leq 1, P_n(H^{-1}(M) )=H_n$ and
\begin{align}\label{eq-adjoint-pn}
\left\langle v, P_n v\right\rangle \in \mathbb{R}, \quad\left\langle v, P_n w\right\rangle=\left(P_n v, w\right)_H, \quad v \in H^{-1}(M) , \quad w \in H .
\end{align}
However, $P_n$  need not be  uniformly bounded from $L^{2\sigma+2}(M)$ to $L^{2\sigma+2}(M)$. To overcome this deficit, we construct another sequence $\left(S_n\right)_{n \in \mathbb{N}}$ of operators $S_n: H \rightarrow H_n$:
\[
S_nx=\sum_{\lambda_m<2^n}(x,h_m)_Hh_m
+\sum_{2^n\leq\lambda_m<2^{n+1}}
\rho(2^{-n}\lambda_m)(x,h_m)_Hh_m,
\]
where $\rho\in C_c^\infty((0,\infty))$ is nonnegative,
$\operatorname{supp}\rho\subset[1/2,2]$, and
$\sum_{j\in\mathbb Z}\rho(2^{-j}t)=1$ for $t>0$.
According to  \cite[Proposition 5.2]{BHW2019},
 the operators $S_n$  are self-adjoint, commute with multiplication by $\mathrm i$
(as do the operators $P_n$), and satisfy $S_n\psi\to\psi$  in $H^1(M)$
for  every $\psi\in H^1(M)$. They obey  the uniform norm estimates
\begin{align}\label{est-S_n}
\sup _{n \in \mathbb{N}}\|S_n\|_{\mathcal{L}(H)} \leq 1, \quad \sup _{n \in \mathbb{N}_0}\|S_n\|_{\mathcal{L}(H^1)} \leq 1, \quad \sup _{n \in \mathbb{N}}\|S_n\|_{\mathcal{L}(L^{2\sigma+2})}<\infty .
\end{align}

Using the operators $P_n$ and $S_n, n \in \mathbb{N}$, we consider the Faedo-Galerkin approximation of \eqref{app-main-Eq-1}
\begin{align}
\d u_{n,\varepsilon}(t)  &=\i\Delta u_{n,\varepsilon}(t) \d t-\i\lambda P_n f_1( u_{n,\varepsilon}(t))\d t-a P_n f_2(u_{n,\varepsilon}(t))\d t- (\gamma+\i\eta)S_n g_{\varepsilon}(S_n u_{n,\varepsilon}(t))\d t\nonumber\\
&\quad\quad- \i  \sum_{m=1}^{\infty}S_n e_m S_n u_{n,\varepsilon}(t)   \d \beta_m(t)- \mu_{n} u_{n,\varepsilon}(t)\mathrm{d} t,\label{eqn-Ito-Galer}\\
&u_{n,\varepsilon}(0,\cdot)=P_nu_0,\nonumber
\end{align}
where $f_i(u)=|u|^{2\sigma_i}u$ and
\begin{align*}
 \mu_{n}:=\frac{1}{2} \sum_{m=1}^{\infty}\left(S_n e_m S_n\right)^2.
\end{align*}
Since $g_\vep \in \mathcal{C}^{\infty}(\mathbb{C}, \mathbb{C})$ is globally Lipschitzian, the local well-posedness of this equation follows from classical results for
finite-dimensional stochastic differential equations with locally Lipschitz
coefficients. The global well-posedness follows from the a priori estimates.

The following result can be found in \cite[Theorem III.1.2]{Bolleyer2015}, \cite[Proposition B.2]{BHW2019} and \cite[Section 7.4.5]{Triebel1992}.

\begin{proposition}\label{lem-Sob-embedding}
Let $(M, g)$ be a complete $d$-dimensional Riemannian manifold without boundary, with $M$ being complete with a positive injectivity radius and bounded geometry. Let $s \geq 0$ and $p \in(1, \infty)$.
\begin{enumerate}
\item[(i)] For $s>\frac{d}{p}$, we have $H^{s, p}(M) \hookrightarrow L^{\infty}(M)$.
\item[(ii)] Let $s \geq 0$ and $p \in(1, \infty)$. Suppose $p \in\left[2, \frac{2 d}{(d-2 s)_{+}}\right)$or $p=\frac{2 d}{d-2 s}$ if $s<\frac{d}{2}$. Then, the embedding
\begin{align}\label{emb-101}
H^s(M) \hookrightarrow L^p(M)\text{ is continuous. }
\end{align}
If $M$ is compact, for $0<s \leq 1$ and $p \in\left[1, \frac{2 d}{(d-2 s)_{+}}\right)$, the embedding
\begin{align}\label{emb-102}
H^s(M) \hookrightarrow L^p(M)\text{ is compact.}
\end{align}
\item[(iii)] For $s, s_0, s_1 \geq 0$ and $p, p_0, p_1 \in(1, \infty)$ and $\theta \in(0,1)$ with
$$
s=(1-\theta) s_0+\theta s_1, \quad \frac{1}{p}=\frac{1-\theta}{p_0}+\frac{\theta}{p_1},
$$
we have
\begin{align}\label{emb-103}
\left[H^{s_0, p_0}(M), H^{s_1, p_1}(M)\right]_\theta=H^{s, p}(M).
\end{align}
\end{enumerate}
\end{proposition}
\begin{lemma}\label{lem-est-H}

Let $u_0\in H$. For each $n \in \mathbb{N}$, there is a unique global solution $u_{n,\varepsilon}$ of \eqref{eqn-Ito-Galer}
 with continuous paths in $H_n$ and
 for all $0\leq t\leq T$, we have
  \begin{align}\label{mass-ind-1}
 \|u_{n,\varepsilon}(t)\|_{H_n}^{2}=\|P_n u_0\|_{H}^2-2a\int_0^t \| u_{n,\varepsilon}(s)\|_{L^{2\sigma_2+2}}^{2\sigma_2+2}\d s-2\gamma\int_0^t \int_{M} \frac{|S_n u_{n,\vep}(s)|^2}{(|S_n u_{n,\vep}(s)|^2+\vep)^{\frac\alpha2}}\d x \d s.
  \end{align}
  In particular,
 \begin{align}\label{eq-418-1}
\|u_{n,\varepsilon}(t)\|_{H_n}^{2}=\|u_{n,\varepsilon}(t)\|_{H}^{2}\leq \|u_0\|_H^2,\quad\mathbb{P}\text{-a.s.}
 \end{align}

\end{lemma}

\begin{proof}
We fix $n \in \mathbb{N}$ and let $\left(u_{n,\varepsilon}, \tau_{n,\vep}\right)$ be the unique maximal solution to \eqref{eqn-Ito-Galer}. We show that the estimate \eqref{eq-418-1}  holds almost surely on $\left\{t \leq \tau_{n,\vep}\right\}$.  For the sequence $\left(\tau_{n, k}\right)_{k \in \mathbb{N}}$ of stopping times
$$
\tau_{n, k}:=\inf \left\{t \in[0, \tau_{n,\vep}]:\|u_{n,\vep}(t)\|_{H_n} \geq k\right\} \wedge \tau_{n,\vep}, \quad k \in \mathbb{N},
$$
we have $\tau_{n, k} \nearrow \tau_{n,\vep}$ almost surely and the It\^o process $u_{n,\vep}$ has the representation
\begin{align*}
     u_{n,\varepsilon}(t)  &=P_n u_0+ \int_0^t \i\Delta u_{n,\varepsilon}(s) \d s-\int_0^t \i\lambda P_n f_1(u_{n,\varepsilon}(s))\d s-\int_0^t aP_nf_2(u_{n,\varepsilon}(s))\d s\nonumber\\
&\quad\quad- \int_0^t (\gamma+\i\eta)S_ng_{\varepsilon}(S_n u_{n,\varepsilon}(s)) \d s- \int_0^t \mu_{n}u_{n,\vep}(s)\d s -\int_0^t \i \sum_{m=1}^{\infty}S_n(e_m S_n u_{n,\vep}(s)) \mathrm{d}
\beta_m(s)
\end{align*}
almost surely on $\left\{t \leq \tau_{n, k}\right\}$ for all $k \in \mathbb{N}$. We fix $k \in \mathbb{N}$.
 Applying the It\^o lemma yields
\begingroup\small
\begin{align}
    \|u_{n,\varepsilon}(t)\|_{H}^2=&    \|P_n u_0\|_{H}^2+2\int_0^t \Re\big(u_{n,\varepsilon}(s),
\i\Delta u_{n,\varepsilon}(s)  -\i \lambda P_nf_1(u_{n,\varepsilon}(s)) \big)_{H}\d s \nonumber\\
&+2\int_0^t \Re\big(u_{n,\varepsilon}(s),
  -a P_nf_2(u_{n,\varepsilon}(s)) \big)_{H}\d s +2\int_0^t \Re\big(u_{n,\varepsilon}(s),
  -(\gamma+\i\eta)S_ng_{\varepsilon}(S_nu_{n,\varepsilon}(s)) \big)_{H}\d s\nonumber \\
&+2\int_0^t \Re\big(u_{n,\vep}(s), - \mu_{n} u_{n,\vep}(s)\big)_{H}\d s+2\sum_{m=1}^{\infty}\int_0^t \Re\big(u_{n,\vep}(s),   -\i S_n(e_m S_n u_{n,\vep}(s)) \big)_{H} \mathrm{d}
\beta_m(s)\nonumber\\
    &+\int_0^t \sum_{m=1}^{\infty} \|S_n e_m(S_nu_{n,\vep}(s))\|_{H}^2\d s\nonumber\\
    = & \|P_n u_0\|_{H}^2-2a\int_0^t \| u_{n,\varepsilon}(s)\|_{L^{2\sigma_2+2}}^{2\sigma_2+2}\d s-2\gamma\int_0^t \int_{M} \frac{|S_n u_{n,\vep}(s)|^2}{(|S_n u_{n,\vep}(s)|^2+\vep)^{\frac\alpha2}}\d x \d s,\label{eq-mass-Ito}
 \end{align}
\endgroup
 where we used the following facts that for $v\in H_n$
\begin{align*}
   \Re(v,\mathrm{i} \Delta v)_{H} &=-\Re \big(\mathrm{i} \|\nabla
v\|_{H}^2\big)=0,\\
    \Re (v, \i S_ng_{\varepsilon}(S_n v))_{H}& =\Re (S_n v, \i g_{\varepsilon}(S_nv))_{H}=0\\
   \Re\big(v, - \mu_{n} v\big)_{H}&= \sum_{m=1}^{\infty} \operatorname{Re}\Big(v,-\frac12(S_n e_m S_n)^2 v\Big)_H=-\frac12\sum_{m=1}^{\infty}\left\|S_n e_m S_n v\right\|_H^2,
 \end{align*}
 together with
\begin{align*}
 &\sum_{m=1}^{\infty}\int_0^t \Re\big(u_{n,\vep}(s),   -\i S_n(e_m S_n u_{n,\vep}(s)) \big)_{H} \mathrm{d}
\beta_m(s)=0,
 \end{align*}
which follows from $\operatorname{Re}(v,-\mathrm{i} S_n e_m S_n v)_H=0$.
 Hence, Gronwall's lemma gives  in $\{t\leq \tau_{n,k}\}$,
 \begin{align}\label{eq-418-2}
\|u_{n,\vep}(t)\|_{H}^{2}\leq \|u_0\|_H^2,\quad\text{a.s.}
 \end{align}

To show $\tau_{n,\vep}=T$ almost surely, we assume the contrary. Suppose that there is $\Omega_0 \in \mathcal{F}$ with $\mathbb{P}\left(\Omega_0\right)>0$ such that $\tau_{n,\vep}(\omega)<T$ and $\tau_{n, k}(\omega) \nearrow \tau_{n,\vep}(\omega)$ for all $\omega \in \Omega_0$. Hence, $\tau_{n, k}<T$ on $\Omega_0$ and by the continuity of the paths of $u_{n,\vep}$ and the definition of $\tau_{n, k}$, we get $\left\|u_{n,\vep}(\tau_{n, k}(\omega), \omega)\right\|_{H_n}^2=k^2$ for all $\omega \in \Omega_0$ and  integers $k>\|P_nu_0\|_H$ . This is a contradiction to \eqref{eq-418-2}. Therefore, $u_{n,\vep}$ is a global solution and we have
$$
\left\|u_{n,\vep}(t)\right\|_{H_n}=\left\|u_{n,\vep}(t)\right\|_H\leq \|u_0\|_H,
$$
almost surely for all $t \in[0,T]$.

\end{proof}
The proof of the uniform estimates is divided into two distinct cases depending on the value of $\sigma_2$, namely $\sigma_2 = 0$ and $\sigma_2 > 0$. Let us first address the case $\sigma_2 = 0$, which corresponds to the linear damping regime. Within this setting, we will establish the desired estimates for both the defocusing case, which holds for all $\sigma_1 \in (0, \infty)$, as well as the focusing subcritical case $\lambda=-1$, $\sigma_1\in(0,\frac2{d})$.

\begin{proposition}\label{prop-defo-subcritial}
Let $u_0\in H^1(M)$ and $\sigma_2=0$.
Under Assumptions \ref{ass-noise}, \ref{assum-main-b} and \ref{assu-sigma2} the following assertions hold true.

\begin{enumerate}
\item[(i)]
For all $r \in[1, \infty)$ there is $C_2:=C_2\left(r,\left\|u_0\right\|_{H^1}, \sigma_1,a,\gamma,\eta,\alpha,M,K_e,T\right)>0$ , but independent of $\varepsilon$, such that
\begin{align}\label{eq-uni-est-707-1}
\sup _{n \in \mathbb{N}} \mathbb{E}\left[\sup _{t \in[0, T]}\|u_{n,\vep}(t)\|_{H^1(M)}^r\right] \leq C_2 .
\end{align}
\item[(ii)] The sequence $(u_{n,\vep})_{n \in \mathbb{N}}$ satisfies the Aldous condition $[A]$ in $H^{-1}(M)$.
\end{enumerate}

\end{proposition}

\begin{proof}(i)
Let $\sigma_2=0$. Then equation \eqref{eqn-Ito-Galer} is reduced to
\begin{align}
\d u_{n,\varepsilon}(t)  &=\i\Delta u_{n,\varepsilon}(t) \d t-\i\lambda P_n f_1( u_{n,\varepsilon}(t))\d t-a P_n u_{n,\varepsilon}(t)\d t- (\gamma+\i\eta)S_n g_{\varepsilon}(S_n u_{n,\varepsilon}(t))\d t\nonumber\\
&\quad\quad- \i  \sum_{m=1}^{\infty}S_n e_m S_n u_{n,\varepsilon}(t)   \d \beta_m(t)- \mu_{n} u_{n,\varepsilon}(t)\mathrm{d} t.
\end{align}
Consider the restriction of the energy $\mathcal{E}:H_n\rightarrow \mathbb{R}$.
Then the first and second Fr\'echet derivative are given by
\begin{align*}
\mathcal{E}^{\prime}(v)\left[h_1\right]=&\Re\langle - \Delta v+\lambda f_1(v),
h_1\rangle\\
\mathcal{E}^{\prime \prime}(v)\left[h_1, h_2\right]=&\Re(\nabla h_1, \nabla h_2 )_H+\Re\langle \lambda f'_1(v)h_2,h_1\rangle\\
= &  \int_{M}
\Re\left(\nabla h_1 \cdot \overline{\nabla h_2}\right) \d x  +\lambda \int_{M}\Big[=\left( 2\sigma_1|v|^{2\sigma_1-2}\right)
\Re\left(v \overline{h_1}\right) \Re\left(v\overline{h_2}\right)+|v|^{2\sigma_1} \Re\left(\overline{h_1}h_2\right) \Big]\d x ,
\end{align*}
for $v, h_1, h_2 \in H_n$.

We first consider the focusing case $\lambda=-1$. In this case, $0<\sigma_1<2/d$.

Observe that when $0<\sigma_1<2/d$
\begin{align}\label{eq-902-1}
   \frac{1}{2 \sigma_1+2}\|u\|_{L^{2\sigma_1+2}(M)}^{2 \sigma_1+2} \leq \frac{1}{4+\sigma_1}\|\nabla u\|_H^2+G_0\|u\|_H^{2+\frac{4 \sigma_1}{2-\sigma_1 d}}+ G_0'\|u\|_H^{2\sigma_1+2},
\end{align}
where $G_0 = \frac{2-d\sigma_1}{2} \big( \tfrac{d\sigma_1}{2} \big)^{\tfrac{d\sigma_1}{2-d\sigma_1}} (4+\sigma_1)^{\frac{d\sigma_1}{2-d\sigma_1}} \big( \tfrac{C_{GN}^{2\sigma_1+2}}{2\sigma_1+2} \big)^{\frac{2}{2-d\sigma_1}}$, $G_0'=\frac{C_{G N}^{2 \sigma_1+2}}{2 \sigma_1+2}$ and $C_{GN}$ is chosen so that the inhomogeneous
Gagliardo--Nirenberg inequality  takes the form
\begin{align*}
   \|u\|_{L^{2\sigma_1+2}}^{2\sigma_1+2}
\leq C_{GN}^{2\sigma_1+2}\big(
\|\nabla u\|_H^{d\sigma_1}\|u\|_H^{2\sigma_1+2-d\sigma_1}
+\|u\|_H^{2\sigma_1+2}\big).
\end{align*}
 Let $n_0:=2+\frac{4\sigma_1}{2-\sigma_1 d}$.  By \eqref{eq-902-1} and  \eqref{eq-418-1}, when $0<\sigma_1<2/d$ we obtain
\begingroup\small
\begin{align}\label{eq-114-5}
\mathcal{E}(u_{n,\varepsilon}(t))
 +G_0\|u_{n,\varepsilon}(t)\|_H^{n_0}
 +G_0'\|u_0\|_H^{2\sigma_1+2}
&\geq
\left(\frac12-\frac{1}{4+\sigma_1}\right)
\|\nabla u_{n,\varepsilon}(t)\|_H^2+G_0'\left(\|u_0\|_H^{2\sigma_1+2}-\|u_{n,\varepsilon}(t)\|_H^{2\sigma_1+2}
\right)\nonumber
\\
&\geq \frac14
\|\nabla u_{n,\varepsilon}(t)\|_H^2.
\end{align}
\endgroup

Applying  the It\^o lemma  to the function $\mathcal{E}(u)+G_0\|u\|_H^{n_0}$, we find almost surely for all $t \in[0, T]$,
\begin{align*}
&G_0\|u_{n,\vep}(t)\|_H^{n_0}+ \mathcal{E}(u_{n,\vep}(t))\\
&=G_0\|P_n u_{0}\|_H^{n_0}+\mathcal{E}(P_nu_0)
\\
&+\int_0^t \Re\big(G_0 n_0 \|u_{n,\vep}(s)\|_H^{n_0-2} u_{n,\vep}(s)  - \Delta
u_{n,\vep}(s)+\lambda  f_1(u_{n,\vep}(s)),\i\Delta u_{n,\vep}(s) \big)_H \d s\\
&+\int_0^t \Re\big( G_0 n_0 \|u_{n,\vep}(s)\|_H^{n_0-2} u_{n,\vep}(s)- \Delta u_{n,\vep}(s)+\lambda f_1(u_{n,\vep}(s)),  -\i\lambda P_n f_1(u_{n,\vep}(s)) \big)_H \d s\\
&+\int_0^t \Re\big( G_0 n_0 \|u_{n,\vep}(s)\|_H^{n_0-2} u_{n,\vep}(s)- \Delta u_{n,\vep}(s)+\lambda f_1(u_{n,\vep}(s)),  -a u_{n,\vep}(s)  \big)_H \d s\\
&+\int_0^t \Re\big( G_0 n_0 \|u_{n,\vep}(s)\|_H^{n_0-2} u_{n,\vep}(s)- \Delta u_{n,\vep}(s)+\lambda f_1(u_{n,\vep}(s)),  -(\gamma+\i\eta)S_ng_{\varepsilon}(S_n u_{n,\varepsilon}(s))  \big)_H \d s\\
&+\int_0^t \Re\left(G_0 n_0 \|u_{n,\vep}(s)\|_H^{n_0-2} u_{n,\vep}(s) - \Delta u_{n,\vep}(s)+\lambda  f_1(u_{n,\vep}(s)),- \mu_{n} u_{n,\vep}(s)\right)_H \d s\\
&+\int_0^t \sum_{m=1}^{\infty}\Re\big( G_0 n_0 \|u_{n,\vep}(s)\|_H^{n_0-2} u_{n,\vep}(s)- \Delta u_{n,\vep}(s)+\lambda  f_1(u_{n,\vep}(s)),  -\i
S_ne_m S_n u_{n,\vep}(s) \big)_H  \mathrm{d} \beta_m(s) \\
&+\frac12 \sum_{m=1}^{\infty}\int_0^t G_0 n_0 \|u_{n,\vep}(s)\|_H^{n_0-2} \left\|S_n e_m S_n
u_{n,\vep}(s)\right\|_H^2 \d s+\frac12 \sum_{m=1}^{\infty}\int_0^t  \left\|\nabla S_n e_m S_n
u_{n,\vep}(s)\right\|_H^2 \d s\\
&+\frac12\sum_{m=1}^{\infty}\int_0^t \Re \big( \lambda f_1'(u_{n,\vep}(s))\big(-\i S_n e_m S_n u_{n,\vep}(s)\big),-\i S_n e_m S_n u_{n,\vep}(s)\big)_H \d s.
\end{align*}
By using \eqref{eq-adjoint-pn}, we have
\begin{align}
&\Re( - \Delta u_{n,\vep}(s), \i  \Delta u_{n,\vep}(s) )_{H}=0\label{eq-616-1}\\
&\Re( \lambda f_1(u_{n,\vep}(s)), -\i \lambda P_n f_1(u_{n,\vep}(s)) )_{H}
=0.\label{eq-616-3}
\end{align}
Since $u_{n,\vep}\in H_n$, $P_n$ is self-adjoint in $H$ and commutes with $\Delta$
\begin{align}
&\Re( \lambda f_1(u_{n,\vep}(s)),  \i  \Delta u_{n,\vep}(s) )_{H} +\Re\big(-\Delta u_{n,\vep}(s), -\i \lambda P_n f_1(u_{n,\vep}(s)) \big)_{H}\nonumber\\
&=-\lambda
 \Re\big( \nabla f_1(u_{n,\vep}(s)), \i\nabla u_{n,\vep}(s) \big)_{H}-\lambda
\Re\big( \nabla u_{n,\vep}(s),  \i\nabla  f_1(u_{n,\vep}(s)) \big)_{H} =0.\label{eq-616-4}
\end{align}
Insertion of these identities into the Ito formula leads to
\begingroup\small
\begin{align}\label{eq-909-1}
    &G_0\|u_{n,\vep}(t)\|_H^{n_0}+ \mathcal{E}(u_{n,\vep}(t))\nonumber\\
    &=G_0\|P_n u_{0}\|_H^{n_0}+\mathcal{E}(P_nu_0)-aG_0 n_0 \int_0^t \|u_{n,\vep}(s)\|_H^{n_0} \d s\nonumber\\
    &- G_0 n_0 \gamma \int_0^t \|u_{n,\vep}(s)\|_H^{n_0-2} \int_M \frac{ |S_n u_{n,\vep}(s)|^{2}}{(|S_n u_{n,\vep}(s)|^2+\vep)^{\frac\alpha2}} \d x\d s
    -a \int_0^t\| \nabla u_{n,\vep}(s)\|_H^2\d s-a\lambda \int_0^t\| u_{n,\vep}(s)\|_{L^{2\sigma_1+2}(M)}^{2\sigma_1+2}\d s \nonumber\\
&+\int_0^t \Re\big(- \Delta u_{n,\vep}(s)+\lambda f_1(u_{n,\vep}(s)),  -(\gamma+\i\eta)S_ng_{\varepsilon}(S_n u_{n,\varepsilon}(s))  \big)_H \d s\nonumber\\
&+\int_0^t \Re\left(G_0 n_0 \|u_{n,\vep}(s)\|_H^{n_0-2} u_{n,\vep}(s) - \Delta u_{n,\vep}(s)+\lambda  f_1(u_{n,\vep}(s)),- \mu_{n} u_{n,\vep}(s)\right)_H \d s\nonumber\\
&+\int_0^t \sum_{m=1}^{\infty}\Re\big( G_0 n_0 \|u_{n,\vep}(s)\|_H^{n_0-2} u_{n,\vep}(s)- \Delta u_{n,\vep}(s)+\lambda  f_1(u_{n,\vep}(s)),  -\i
S_ne_m S_n u_{n,\vep}(s) \big)_H  \mathrm{d} \beta_m(s) \nonumber\\
&+\frac12 \sum_{m=1}^{\infty}\int_0^t G_0 n_0 \|u_{n,\vep}(s)\|_H^{n_0-2} \left\|S_n e_m S_n
u_{n,\vep}(s)\right\|_H^2 \d s+\frac12 \sum_{m=1}^{\infty}\int_0^t  \left\|\nabla S_n e_m S_n
u_{n,\vep}(s)\right\|_H^2 \d s\nonumber\\
&+\frac12\sum_{m=1}^{\infty}\int_0^t \Re \big( \lambda f_1'(u_{n,\vep}(s))\big(-\i S_n e_m S_n u_{n,\vep}(s)\big),-\i S_n e_m S_n u_{n,\vep}(s)\big)_H \d s.
\end{align}
\endgroup
Moreover, we infer
\begin{align}
    \Re\big( - \Delta u_{n,\vep}(s),  -a u_{n,\varepsilon}(s) \big)_H
    &=-a\|\nabla  u_{n,\vep}(s)\|_H^2\leq 0.
\end{align}
If $\lambda=1$,  then for all $\sigma_1\in(0,\infty)$ we have
\begin{align*}
    -a\lambda \int_0^t\| u_{n,\vep}(s)\|_{L^{2\sigma_1+2}(M)}^{2\sigma_1+2}\d s\leq 0.
\end{align*}
If $\lambda=-1$ and $\sigma_1\in(0,\frac{2}d)$, by using \eqref{eq-902-1} we have
\begingroup\small
\begin{align*}
     &-a\lambda \int_0^t\| u_{n,\vep}(s)\|_{L^{2\sigma_1+2}(M)}^{2\sigma_1+2}\d s\\
     &\leq
\frac{a(2\sigma_1+2)}{4+\sigma_1}
\int_0^t\|\nabla u_{n,\vep}(s)\|_H^2\,\d s
+aG_0(2\sigma_1+2)
\int_0^t\|u_{n,\vep}(s)\|_H^{n_0}\,\d s
+aG_0'(2\sigma_1+2)
\int_0^t\|u_{n,\vep}(s)\|_H^{2\sigma_1+2}\,\d s\\
   &\leq a\int_0^t \|\nabla  u_{n,\vep}(s)\|_H^2 \d s+a  G_0 n_0\int_0^t  \| u_{n,\vep}(s)\|_H^{n_0} \d s+aG_0'(2\sigma_1+2)
\int_0^t\|u_{n,\vep}(s)\|_H^{2\sigma_1+2}\,\d s,
\end{align*}
\endgroup
where we used $
\frac{2\sigma_1+2}{4+\sigma_1}<1$, and
$2\sigma_1+2<n_0
=2+\frac{4\sigma_1}{2-d\sigma_1}$ when $\sigma_1\in(0,\frac{2}d)$.

\noindent Meanwhile, by using \eqref{eq-302}, we infer
\begin{align}
\Re\big( - \Delta u_{n,\vep}(s),  -(\gamma+\i\eta)S_ng_{\varepsilon}(S_n u_{n,\varepsilon}(s))  \big)_H &=
-\Big( \nabla S_nu_{n,\vep}(s),  \nabla (\gamma+\i\eta) g_{\varepsilon}(S_n u_{n,\varepsilon}(s)) \Big)_{H}\nonumber\\
&=- \Re \int_M \nabla S_n u_{n,\vep}(s,x)\overline{\nabla (\gamma+\i\eta) g_{\varepsilon}(S_n u_{n,\varepsilon}(s))} \d x\nonumber\\
& = \Re \int_M \Delta S_nu_{n,\vep}(s,x)\overline{ (\gamma+\i\eta) g_{\varepsilon}(S_n u_{n,\varepsilon}(s))} \d x\nonumber\\
&= \Re \int_M \Delta \overline {S_n u_{n,\vep}(s,x)}{ (\gamma+\i\eta) g_{\varepsilon}(S_n u_{n,\varepsilon}(s))} \d x\nonumber\\
&\leq  0.\label{eq-1104-2}
\end{align}
Since
$|g_\varepsilon(z)|\leq |z|^{1-\alpha}\leq 1+|z|$
for $0<\alpha<1$, the uniform boundedness of $S_n$
on $L^{2\sigma_1+2}(M)$, H\"older's inequality,
and Young's inequality imply that
\begin{align}
&\left|\operatorname{Re}\big(\lambda f_1(u_{n,\varepsilon}),-(\gamma+\mathrm{i}\eta)
S_n g_\varepsilon(S_nu_{n,\varepsilon})\big)_H\right|\nonumber\\
&\leq C\|f_1(u_{n,\varepsilon})\|_{L^{{(2\sigma_1+2)}/{(2\sigma_1+1)}}}\| g_\varepsilon(S_nu_{n,\varepsilon})\|_{L^{2\sigma_1+2}}\nonumber\\
&\leq C\|u_{n,\varepsilon}\|_{L^{2\sigma_1+2}(M)}^{2\sigma_1+1}\big(|M|^{1/(2\sigma_1+2)}+\|S_n u_{n,\varepsilon}\|_{L^{2\sigma_1+2}(M)}
\big)\nonumber\\
&\leq C\left(1+\|u_{n,\varepsilon}\|_{L^{2\sigma_1+2}(M)}^{2\sigma_1+2}\right)\label{eq-1104-1}
\end{align}
where we used   Young's inequality in the last inequality   and $C$ is independent of $n$ and $\varepsilon$.

Combining the  estimate \eqref{eq-1104-2}  with \eqref{eq-1104-1}, the seventh term on the right-hand-side of \eqref{eq-909-1} becomes
\begin{align*}
\operatorname{Re}\big(-\Delta u_{n,\varepsilon}(s)+\lambda f_1(u_{n,\varepsilon}(s)),-(\gamma+\mathrm i\eta)S_ng_\varepsilon(S_nu_{n,\varepsilon}(s))\big)_H
\leq C\left(1+\|u_{n,\varepsilon}\|_{L^{2\sigma_1+2}(M)}^{2\sigma_1+2}\right).
\end{align*}

\noindent Since $S_n$ commutes with $(-\Delta)^{1/2}$ and is a contraction on $H^1(M)$, we infer
\begin{align}
\|\nabla(S_n e_m S_n u)\|_H
&\leq \|\nabla(e_m S_n u)\|_H\nonumber\\
&\leq \|e_m\|_{L^\infty(M)}\|\nabla S_n u\|_H
 +\|\nabla e_m\|_{L^{\infty}(M)}\|S_n u\|_{H}\nonumber\\
&\lesssim
\left(\|e_m\|_{L^\infty(M)}^2
+\|\nabla e_m\|_{L^\infty(M)}^2\right)^{1/2}
\|u\|_{H^1(M)}.\label{eq-714-5}
\end{align}
Similarly, in view of \eqref{est-S_n},  we find
\begin{align}
\sum_{m=1}^{\infty}\|\nabla (S_n e_m S_n)^2 u_{n,\vep}\|_H &\lesssim \sum_{m=1}^{\infty}\|S_n\|_{\mathcal{L}(H^1)}^4 \Big( \|e_m\|_{L^\infty(M)}^2 + \|\nabla e_m\|_{L^\infty(M)}^2 \Big) \|u_{n,\vep}\|_{H^1}\nonumber\\
&\lesssim  K_e\big(\|u_{n,\vep}\|_H+\|\nabla u_{n,\vep}\|_H\big)\label{eq-706-1}\\
\sum_{m=1}^{\infty}\|(S_n e_m S_n)^2 u_{n,\vep}\|_{L^{2\sigma_1+2}} &\leq \sum_{m=1}^{\infty}\|S_n\|_{\mathcal{L}(L^{2\sigma_1+2})}^4  \|e_m\|_{L^\infty(M)}^2  \|u_{n,\vep}\|_{L^{2\sigma_1+2}}\lesssim  K_e\|u_{n,\vep}\|_{L^{2\sigma_1+2}} .\label{eq-706-2}
\end{align}
Here the implicit constants are independent of $n$ and $\varepsilon$. Since $S_ne_mS_n$ is self-adjoint and $ \mu_{n}=\frac12\sum_{m=1}^{\infty}(S_ne_mS_n)^2$, we infer
\begin{align*}
\operatorname{Re}\big(
G_0n_0\|u_{n,\varepsilon}\|_H^{n_0-2}u_{n,\varepsilon},- \mu_{n}u_{n,\varepsilon}\big)_H
&=-\frac12G_0n_0\|u_{n,\varepsilon}\|_H^{n_0-2}\sum_{m=1}^{\infty}\|S_ne_mS_nu_{n,\varepsilon}\|_H^2,
\end{align*}
which cancels with the tenth  term on the right hand side of \eqref{eq-909-1}.  For the eighth term on the right hand side of \eqref{eq-909-1}, integration by parts, H\"older's inequality, \eqref{eq-706-1} and \eqref{eq-706-2}
give
\begingroup\small
\begin{align*}
&\Re\left(- \Delta u_{n,\vep}+\lambda  f_1(u_{n,\vep}),- \mu_{n} u_{n,\vep}\right)_H  \\
&\leq\frac12\|\nabla u_{n,\varepsilon}\|_H\sum_{m=1}^{\infty}\|\nabla(S_ne_mS_n)^2u_{n,\varepsilon}\|_H
+\frac12\|u_{n,\varepsilon}\|_{L^{2\sigma_1+2}}^{2\sigma_1+1}\sum_{m=1}^{\infty}\|(S_ne_mS_n)^2u_{n,\varepsilon}\|_{L^{2\sigma_1+2}}\\
&\leq CK_e\Big(\|u_{n,\varepsilon}\|_{H^1}^2+\|u_{n,\varepsilon}\|_{L^{2\sigma_1+2}}^{2\sigma_1+2}\Big).
\end{align*}
\endgroup
Hence combining the eighth term with tenth term  on the right-hand-side of \eqref{eq-909-1}, then using H\"older's inequality, \eqref{eq-706-1} and \eqref{eq-706-2}, 
\begin{align}\label{eq-326-1}
&\operatorname{Re}\big(G_0n_0\|u_{n,\varepsilon}(s)\|_H^{n_0-2}u_{n,\varepsilon}(s)-\Delta u_{n,\varepsilon}(s)+\lambda f_1(u_{n,\varepsilon}(s)),
- \mu_{n}u_{n,\varepsilon}(s)\big)_H\nonumber\\
&\quad+\frac12G_0n_0\|u_{n,\varepsilon}\|_H^{n_0-2}\sum_{m=1}^{\infty}\|S_ne_mS_nu_{n,\varepsilon}\|_H^2\nonumber\\
&\leq CK_e\Big(\|u_{n,\varepsilon}(s)\|_{H^1}^2
+\|u_{n,\varepsilon}(s)\|_{L^{2\sigma_1+2}}^{2\sigma_1+2}\Big).
\end{align}
Moreover, H\"older's inequality and the uniform boundedness of $S_n$ on $L^{2\sigma_1+2}(M)$ give
\begin{align}\label{eq-319-3}
\left|\operatorname{Re}\Big(\lambda f_1'(u_{n,\varepsilon}(s))
[-\mathrm iS_ne_mS_nu_{n,\varepsilon}(s)],-\mathrm iS_ne_mS_nu_{n,\varepsilon}(s)\Big)_H\right|\leq C\|e_m\|_{L^\infty}^2
\|u_{n,\varepsilon}(s)\|_{L^{2\sigma_1+2}}^{2\sigma_1+2}.
\end{align}
Similarly, \eqref{eq-714-5} and \eqref{eq-319-3} imply the last two terms
\begin{align*}
&\frac12\sum_{m=1}^{\infty}\|\nabla(S_ne_mS_nu_{n,\varepsilon})\|_H^2+\frac12\sum_{m=1}^{\infty}\left|\operatorname{Re}\big(\lambda f_1'(u_{n,\varepsilon})
[-\mathrm iS_ne_mS_nu_{n,\varepsilon}],
-\mathrm iS_ne_mS_nu_{n,\varepsilon}\big)_H\right|\\
&\leq CK_e\Big(\|u_{n,\varepsilon}\|_{H^1}^2
+\|u_{n,\varepsilon}\|_{L^{2\sigma_1+2}}^{2\sigma_1+2}\Big).
\end{align*}
Since $S_ne_mS_n$ is self-adjoint on $H$, we have
\begin{align}\label{eq-903-1}
\operatorname{Re}\big(
G_0n_0\|u_{n,\varepsilon}(s)\|_H^{n_0-2}u_{n,\varepsilon}(s),-\mathrm iS_ne_mS_nu_{n,\varepsilon}(s)\big)_H=0.
\end{align}

\noindent

Adding the constant term $G_0'\|u_0\|_H^{2\sigma_1+2}$ to both sides of \eqref{eq-909-1}, using \eqref{eq-114-5} and collecting the preceding estimates, and recalling $u_{n,\varepsilon}(0)=P_nu_0$, whenever $\lambda=1$ or $\lambda=-1$ we obtain
\begin{align}\label{eq-114-6}
&\mathcal{E}(u_{n,\varepsilon}(t))
 +G_0\|u_{n,\varepsilon}(t)\|_H^{n_0}
 +G_0'\|u_0\|_H^{2\sigma_1+2}\nonumber\\
 &\leq G_0\|P_nu_0\|_H^{n_0}+\mathcal E(P_nu_0)+G_0'\|u_0\|_H^{2\sigma_1+2}
 +C\int_0^t\Big(1+\|\nabla u_{n,\varepsilon}(s)\|_{H}^2
+\|u_{n,\varepsilon}(s)\|_{L^{2\sigma_1+2}}^{2\sigma_1+2}\Big)\,\d s\nonumber\\
&\quad+\sum_{m=1}^{\infty}\int_0^t\operatorname{Re}\big(-\Delta u_{n,\varepsilon}(s)+\lambda f_1(u_{n,\varepsilon}(s)),-\mathrm iS_ne_mS_nu_{n,\varepsilon}(s)\big)_H\,\d\beta_m(s).
\end{align}
Here and below, $C$ may depend on $a,\sigma_1,\gamma,\eta,\alpha,K_e,M$ and $\|u_0\|_H$, and may change from line to line, but is independent of $n$ and $\varepsilon$.

We continue with the focusing case $\lambda=-1$. For notational convenience, set
$X(t)=\frac14\|\nabla u_{n,\varepsilon}(t)\|_H^2$. In this case, $\sigma_1\in(0,2/d)$. Then we can combine \eqref{eq-902-1} and \eqref{eq-114-5} with \eqref{eq-114-6} to obtain
\begin{align}\label{eq-114-7}
X(t)
 &\leq G_0\|P_nu_0\|_H^{n_0}+\mathcal E(P_nu_0)+G_0'\|u_0\|_H^{2\sigma_1+2}
 +C\int_0^t\Big(1+X(s)\Big)\,\d s\nonumber\\
&\quad+\sum_{m=1}^{\infty}\int_0^t\operatorname{Re}\big(-\Delta u_{n,\varepsilon}(s)+\lambda f_1(u_{n,\varepsilon}(s)),-\mathrm iS_ne_mS_nu_{n,\varepsilon}(s)\big)_H\,\d\beta_m(s).
\end{align}

Analogously, applying similar arguments as in \eqref{eq-706-1} and \eqref{eq-706-2} shows
\begin{align}
\left|\operatorname{Re}\big(-\Delta u_{n,\varepsilon}(s),-\mathrm iS_ne_mS_nu_{n,\varepsilon}(s)\big)_H\right|
&\leq C\Big(\|e_m\|_{L^\infty}^2+\|\nabla e_m\|_{L^\infty}^2\Big)^{1/2}\|u_{n,\varepsilon}(s)\|_{H^1}^2,\label{eq-319-1}\\
\left|\operatorname{Re}\big(\lambda f_1(u_{n,\varepsilon}(s)),-\mathrm iS_ne_mS_nu_{n,\varepsilon}(s)\big)_H\right|
&\leq C\|e_m\|_{L^\infty}\|u_{n,\varepsilon}(s)\|_{L^{2\sigma_1+2}}^{2\sigma_1+2}.\label{eq-319-2}
\end{align}

\noindent For the stochastic term, \eqref{eq-319-1}, \eqref{eq-319-2}, the Burkholder-Davis-Gundy inequality and Young's inequality yield, for every $q\geq1$ and $\delta>0$,
\begin{align}\label{eq-1116-1}
&\Big\|\sum_{m=1}^{\infty}\int_0^\cdot\operatorname{Re}\big(-\Delta u_{n,\varepsilon}(s)+\lambda f_1(u_{n,\varepsilon}(s)),-\mathrm iS_ne_mS_nu_{n,\varepsilon}(s)\big)_H\,\d\beta_m(s)\Big\|_{L^q(\Omega;L^\infty(0,t))}\\
&\leq C_q\Big\|\Big(\int_0^t(1+X(s))^2\,\d s\Big)^{1/2}\Big\|_{L^q(\Omega)}\\
&\leq\delta\|X\|_{L^q(\Omega;L^\infty(0,t))}+C_{q,\delta,T}\Big(1+\int_0^t\|X\|_{L^q(\Omega;L^\infty(0,s))}\,\d s\Big).
\end{align}
Choosing $\delta$ sufficiently small, applying Minkowski's inequality and Gronwall's lemma, we obtain
\[
\|X\|_{L^q(\Omega;L^\infty(0,T))}\leq C_{q,T}\Big(1+G_0\|P_nu_0\|_H^{n_0}
+\mathcal E(P_nu_0)+G_0'\|u_0\|_H^{2\sigma_1+2}\Big).
\]
Since $P_n$ is uniformly bounded on $H^1(M)$, the right-hand side is bounded independently of $n$ and $\varepsilon$.
Together with \eqref{eq-418-1}, this proves \eqref{eq-uni-est-707-1} in the focusing case.

\noindent We next consider the defocusing case $\lambda=1$. In this case, no restriction $d\sigma_1<2$ is needed.  We set
\begin{align*}
   X_1(t)=\mathcal{E}(u_{n,\varepsilon}(t))
=\frac12\|\nabla u_{n,\varepsilon}(t)\|_H^2+\frac{1}{2\sigma_1+2}
\|u_{n,\varepsilon}(t)\|_{L^{2\sigma_1+2}(M)}^{2\sigma_1+2}.
\end{align*}
Applying It\^o's formula to $\mathcal E$, and using \eqref{eq-1104-1}, \eqref{eq-1104-2}, \eqref{eq-326-1}, \eqref{eq-714-5} and \eqref{eq-319-3} with the mass-correction terms omitted, gives
\begin{align*}
    X_1(t)\leq&  \mathcal E(P_nu_0)+C\int_0^t\Big(1+X_1(s)\Big)\,\d s\nonumber\\
&\quad+\sum_{m=1}^{\infty}\int_0^t\operatorname{Re}\big(-\Delta u_{n,\varepsilon}(s)+\lambda f_1(u_{n,\varepsilon}(s)),-\mathrm iS_ne_mS_nu_{n,\varepsilon}(s)\big)_H\,\d\beta_m(s).
\end{align*}
Using \eqref{eq-319-1}, \eqref{eq-319-2}, and \eqref{eq-418-1},
we repeat the Burkholder--Davis--Gundy argument used to prove
\eqref{eq-1116-1} and then apply Gronwall's lemma to obtain
\eqref{eq-uni-est-707-1}.

\textbf{(ii)} Now let us prove the Aldous condition. We have
\begingroup\small
\begin{align*}
 u_{n,\varepsilon}(t) -P_nu_0  &=\int_0^t \i\Delta u_{n,\varepsilon}(s) \d s-\int_0^t \i\lambda P_n f_1( u_{n,\varepsilon}(s))\d s-a \int_0^t  u_{n,\varepsilon}(s)\d s- \int_0^t (\gamma+\i\eta)S_n g_{\varepsilon}(S_n u_{n,\varepsilon}(s))\d s\nonumber\\
&\quad\quad-\int_0^t \mu_{n} u_{n,\varepsilon}(s)\mathrm{d} s- \int_0^t \i  \sum_{m=1}^{\infty}S_n e_m S_n u_{n,\varepsilon}(s)   \d \beta_m(s),\\
& =: \sum_{i=1}^6I_i(t),
\end{align*}
\endgroup
in $H_n$ almost surely for all $t \in[0, T]$ and therefore
\begin{align*}
\left\|u_{n,\varepsilon}\left(\left(\tau_n+\theta\right) \wedge T\right)-u_{n,\varepsilon}\left(\tau_n\right)\right\|_{H^{-1}} \leq \sum_{k=1}^6\left\|I_k\left(\left(\tau_n+\theta\right) \wedge T\right)-I_k\left(\tau_n\right)\right\|_{H^{-1}}
\end{align*}
for each sequence $\left(\tau_n\right)_{n \in \mathbb{N}}$ of stopping times and $\theta>0$.
We aim to apply the Chebyshev inequality and estimate the expected value of each term in the sum. Proceeding as in the proof of part (b) in \cite[Proposition 5.7]{BHW2019}, we find
\begin{align*}
 \mathbb{E}\left\|I_1\left(\left(\tau_n+\theta\right) \wedge T\right)-I_1\left(\tau_n\right)\right\|_{H^{-1}}
 & \leq \mathbb{E} \int_{\tau_n}^{\left(\tau_n+\theta\right)  \wedge T}\left\|\Delta u_{n,\varepsilon}(s)\right\|_{H^{-1}} \mathrm{~d} s \\&\leq \mathbb{E} \int_{\tau_n}^{\left(\tau_n+\theta\right) \wedge T}\left\| \nabla u_{n,\varepsilon}(s)\right\|_H \mathrm{~d} s \\ & \lesssim \theta\mathbb{E}\Big[\sup _{s \in[0, T]}\left\|u_{n,\varepsilon}(s)\right\|_{H^{1}}\Big] \\
 &\leq \theta \mathbb{E}\Big[\sup _{s \in[0, T]}\left\|u_{n,\varepsilon}(s)\right\|_{H^1}^2\Big]^{\frac{1}{2}} \leq \theta K_1 ;
\end{align*}
Since we have the embedding $H^1(M)\subset L^{2\sigma_1+2}$ and the embedding of their dual spaces $L^{\frac{2\sigma_1+2}{2\sigma_1+1}}(M) \hookrightarrow H^{-1}(M)$, it follows that
\begin{align*}
\mathbb{E}\left\|I_2\left(\left(\tau_n+\theta\right) \wedge T\right)-I_2\left(\tau_n\right)\right\|_{H^{-1}}
& \leq \mathbb{E} \int_{\tau_n}^{\left(\tau_n+\theta\right) \wedge T}\left\|P_n f_1\left(u_{n,\varepsilon}(s)\right)\right\|_{H^{-1}} \mathrm{~d} s \\
& \leq   \mathbb{E} \int_{\tau_n}^{\left(\tau_n+\theta\right) \wedge T}\left\|f_1\left(u_{n,\varepsilon}(s)\right)\right\|_{H^{-1}} \mathrm{~d} s \\
& \lesssim  \mathbb{E} \int_{\tau_n}^{\left(\tau_n+\theta\right) \wedge T}\left\|f_1\left(u_{n,\varepsilon}(s)\right)\right\|_{L^{\frac{2\sigma_1+2}{2\sigma_1+1}}(M)} \mathrm{d} s \\
& \lesssim  \mathbb{E} \int_{\tau_n}^{\left(\tau_n+\theta\right) \wedge T}\left\|u_{n,\varepsilon}(s)\right\|_{L^{2\sigma_1+2}(M)}^{2\sigma_1+1} \mathrm{d} s \\
& \lesssim \theta \mathbb{E}\Big[\sup _{s \in[0, T]}\left\|u_{n,\varepsilon}(s)\right\|_{H^1}^{2\sigma_1+1}\Big] \leq \theta K_2.
\end{align*}
Clearly,
\begin{align*}
\mathbb{E}\left\|I_3\left(\left(\tau_n+\theta\right) \wedge T\right)-I_3\left(\tau_n\right)\right\|_{H^{-1}} & \leq a\mathbb{E} \int_{\tau_n}^{\left(\tau_n+\theta\right) \wedge T}\left\|u_{n,\varepsilon}(s)\right\|_{H^{-1}} \mathrm{~d} s \\
& \leq a \mathbb{E} \int_{\tau_n}^{\left(\tau_n+\theta\right) \wedge T}\left\|u_{n,\varepsilon}(s)\right\|_{H} \mathrm{~d} s \\
&\lesssim \theta K_3.
\end{align*}
Since $M$ is a compact manifold, by Lemma \ref{Lemma-est-f-vep-1}, we find
\begin{align*}
\mathbb{E}\left\|I_4\left(\left(\tau_n+\theta\right) \wedge T\right)-I_4\left(\tau_n\right)\right\|_{H^{-1}}
& \leq
\E \int_{\tau_n}^{\left(\tau_n+\theta\right) \wedge T} \| (\gamma+\i\eta)S_n g_{\varepsilon}(S_n u_{n,\varepsilon}(s))\|_{H^{-1}}\d s\\
&\leq \sqrt{\gamma^2+\eta^2}  \E \int_{\tau_n}^{\left(\tau_n+\theta\right) \wedge T} \|  g_{\varepsilon}(S_n u_{n,\varepsilon}(s))\|_{H}\d s\\
&\leq |M|^{\alpha/2} \sqrt{\gamma^2+\eta^2}  \E \int_{\tau_n}^{\left(\tau_n+\theta\right) \wedge T} \|u_{n,\varepsilon}(s)\|_{H}^{1-\alpha}\d s\\
&\leq \theta K_4.
\end{align*}
Moreover,
\begin{align*}
 \mathbb{E}\left\|I_5\left(\left(\tau_n+\theta\right) \wedge T\right)-I_5\left(\tau_n\right)\right\|_{H^{-1}(M)}
 & =\frac{1}{2} \mathbb{E}\Big\|\int_{\tau_n}^{\left(\tau_n+\theta\right) \wedge T} \sum_{m=1}^{\infty}\left(S_n e_m S_n\right)^2 u_{n,\vep}(s) \mathrm{d} s\Big\|_{H^{-1}(M)} \\
  & \leq \frac{1}{2} \mathbb{E} \int_{\tau_n}^{\left(\tau_n+\theta\right) \wedge T} \sum_{m=1}^{\infty}\left\|\left(S_n e_m S_n\right)^2 u_{n,\vep}(s)\right\|_{H^{-1}(M)} \mathrm{~d} s \\
  & \lesssim \mathbb{E} \int_{\tau_n}^{\left(\tau_n+\theta\right) \wedge T} \sum_{m=1}^{\infty}\left\|\left(S_n e_m S_n\right)^2 u_{n,\vep}(s)\right\|_H \mathrm{~d} s \\
  & \leq  \mathbb{E} \int_{\tau_n}^{\left(\tau_n+\theta\right) \wedge T} \sum_{m=1}^{\infty}\left\|e_m\right\|_{L^{\infty}(M)}^2\left\|u_{n,\vep}(s)\right\|_H \mathrm{~d} s \\ & \lesssim \theta \mathbb{E}\Big[\sup _{s \in[0, T]}\|u_{n,\vep}(s)\|_H\Big]=K_5 \theta .
 \end{align*}
and
\begin{align*}
 \mathbb{E}\left\|I_6\left(\left(\tau_n+\theta\right) \wedge T\right)-I_6\left(\tau_n\right)\right\|_{H^{-1}}^2
&\leq \mathbb{E}\Big[\int_{\tau_n}^{\left(\tau_n+\theta\right) \wedge T} \sum_{m=1}^{\infty}\left\|S_n e_m S_n u_{n,\vep}(s)\right\|_H^2 \mathrm{~d} s\Big] \\
& \leq  \mathbb{E}\Big[\int_{\tau_n}^{\left(\tau_n+\theta\right) \wedge T} \sum_{m=1}^{\infty}\left\|e_m\right\|_{L^{\infty}(M)}^2\left\|u_{n,\vep}(s)\right\|_H^2 \mathrm{~d} s\Big]\\
   & \lesssim \theta \mathbb{E}\Big[\sup _{s \in[0, T]}\left\|u_{n,\vep}(s)\right\|_H^2\Big] \lesssim \theta K_6 .
  \end{align*}
By the Chebyschev inequality, we obtain for any given $\eta>0$
\begin{align*}
& \mathbb{P}\left\{\left\|I_k\left(\left(\tau_n+\theta\right) \wedge T\right)-I_k\left(\tau_n\right)\right\|_{H^{-1}(M)} \geqslant \frac{\eta}{6}\right\} \\
& \quad \leqslant \frac{6}{\eta} \mathbb{E}\left\|I_k\left(\left(\tau_n+\theta\right) \wedge T\right)-I_k\left(\tau_n\right)\right\|_{H^{-1}(M)} \leqslant \frac{6 K_k \theta}{\eta} \text { for } k \in\{1,2,3,4,5\}
\end{align*}
and
\begin{align*}
& \mathbb{P}\left\{\left\|I_6\left(\left(\tau_n+\theta\right) \wedge T\right)-I_6\left(\tau_n\right)\right\|_{H^{-1}(M)} \geqslant \frac{\eta}{6}\right\} \\
& \quad \leqslant \frac{36}{\eta^2} \mathbb{E}\left\|I_6\left(\left(\tau_n+\theta\right) \wedge T\right)-I_6\left(\tau_n\right)\right\|_{H^{-1}(M)}^2 \leqslant \frac{36 K_6 \theta}{\eta^2}.
\end{align*}

\noindent Let us fix $\kappa>0$ and $\eta>0$ and choose $\delta_1, \ldots, \delta_6>0$ such that
\begin{align*}
\mathbb{P}\left\{\left\|I_k\left(\left(\tau_n+\theta\right) \wedge T\right)- I_k\left(\tau_n\right)\right\|_{H^{-1}(M)} \geqslant \frac{\eta}{6}\right\} \leqslant \frac{\kappa}{6}
\end{align*}
for $0<\theta \leqslant \delta_k$ and $k=1, \ldots, 6$. With $\delta:=\min \left\{\delta_1, \ldots, \delta_6\right\}$, we get
\begin{align*}
\mathbb{P}\left\{\left\|u_{n,\varepsilon}\left(\left(\tau_n+\theta\right) \wedge T\right)-u_{n,\varepsilon}\left(\tau_n\right)\right\|_{H^{-1}(M)} \geq \eta\right\} \leq \sum_{k=1}^6 \mathbb{P}\left\{\left\|I_k\left(\left(\tau_n+\theta\right) \wedge T\right)- I_k\left(\tau_n\right)\right\|_{H^{-1}} \geq \frac{\eta}{6}\right\} \leq \kappa,
\end{align*}
for all $n \in \mathbb{N}, k=1, \ldots, 6$ and $0<\theta \leqslant \delta$ and therefore, the Aldous condition $[A]$ holds in $H^{-1}(M)$.
\end{proof}

Having resolved the case $\sigma_2 = 0$, we now turn our attention to the superlinear damping regime, where $\sigma_2 > 0$.
\begin{proposition}\label{prop-focusing-supercritical}
Let $u_0\in H^1(M)$ and $\lambda=\pm 1$, $\sigma_2>\sigma_1>0$.
Under Assumptions \ref{ass-noise}, \ref{assum-main-b} and \ref{assu-sigma2}, the following assertions hold true.

\begin{enumerate}
\item[(i)]For all $r \in[1, \infty)$  there exists a constant $C_2>0$,
independent of $n$ and $\varepsilon$ such that
\begin{align}\label{eq-uni-est-707-2}
\sup _{n \in \mathbb{N}} \mathbb{E}\left[\sup _{t \in[0, T]}\|u_{n,\vep}(t)\|_{H^1(M)}^r\right] \leq C_2 .
\end{align}
\item[(ii)] The sequence $(u_{n,\vep})_{n \in \mathbb{N}}$ satisfies the Aldous condition $[A]$ in $H^{-1}(M)$.
\end{enumerate}

\end{proposition}

\begin{proof}

Applying the It\^o lemma  to $\|\nabla u_{n,\varepsilon}(t)\|_H^2$ and adding the mass identity \eqref{mass-ind-1} established in Lemma~\ref{lem-est-H}, we obtain, almost surely for all $t\in[0,T]$,
\begin{align}\label{Ito-lem-proof-115-1}
&\|  u_{n,\vep}(t)\|_H^2+\|\nabla u_{n,\vep}(t)\|_H^2\nonumber\\
&=\|\nabla P_nu_0\|_H^2+\|P_n u_{0}\|_H^2-2a \int_0^t \|u_{n,\vep}(s)\|_{L^{2\sigma_2+2}}^{2\sigma_2+2}\d s
-2\gamma\int_0^t \int_{M} \frac{|S_n u_{n,\vep}(s)|^2}{(|S_n u_{n,\vep}(s)|^2+\vep)^{\frac\alpha2}}\d x \d s\nonumber\\
&+2\int_0^t \Re\big(  - \Delta
u_{n,\vep}(s),\i\Delta u_{n,\vep}(s) \big)_H \d s
+2\int_0^t \Re\big( - \Delta u_{n,\vep}(s),  -\i\lambda P_n f_1(u_{n,\vep}(s)) \big)_H \d s\nonumber\\
&+2\int_0^t \Re\big( - \Delta u_{n,\vep}(s),  -a P_n f_2(u_{n,\vep}(s))  \big)_H \d s
+2\int_0^t \Re\big( - \Delta u_{n,\vep}(s),  -(\gamma+\i\eta)S_ng_{\varepsilon}(S_nu_{n,\varepsilon}(s))  \big)_H \d s\nonumber\\
&+2\int_0^t \Re\left( - \Delta u_{n,\vep}(s),- \mu_{n} u_{n,\vep}(s)\right)_H \d s
+2\int_0^t \sum_{m=1}^{\infty}\Re\big( - \Delta u_{n,\vep}(s),  -\i
S_ne_m S_n u_{n,\vep}(s) \big)_H  \mathrm{d} \beta_m(s) \nonumber\\
&+ \sum_{m=1}^{\infty}\int_0^t \left\|\nabla S_n e_m S_n
u_{n,\vep}(s)\right\|_H^2 \d s.
\end{align}
 Since $u_{n,\vep}\in H_n$, $P_n$ is self-adjoint in $H$ and commutes with $\Delta$, $0<\sigma_1<\sigma_2$ and
 \begin{align*}
\nabla f_1(u_{n,\vep})
&=|u_{n,\vep}|^{2\sigma_1}\nabla u_{n,\vep}+2\sigma_1|u_{n,\vep}|^{2\sigma_1-2}\Re(u_{n,\vep} \overline{\nabla u_{n,\vep}})u_{n,\vep},
\end{align*}
we infer
\begingroup\small
\begin{align*}
&2\Re\big(-\Delta u_{n,\vep}(s), -\i \lambda P_n f_1(u_{n,\vep}(s)) \big)_{H}\\
&=-2\lambda
\Re\big( \nabla u_{n,\vep}(s),  \i\nabla  f_1(u_{n,\vep}(s)) \big)_{H}\\
&=
-2\lambda\int_M \Big[ 2\sigma_1 |u_{n,\vep}(s)|^{2\sigma_1-2} \Re( u_{n,\vep}(s)\overline{ \nabla u_{n,\vep}(s)}\big)\cdot \Re\big(\nabla u_{n,\vep}(s)\overline{\i u_{n,\vep}(s)} \big)\Big] \d x\\
&\leq 2\left| \int_M 2\sigma_1 |u_{n,\vep}(s)|^{2\sigma_1-2} \Re(u_{n,\vep}(s) \overline{\nabla u_{n,\vep}(s)}) \cdot \Re(\nabla u_{n,\vep}(s) \overline{\i u_{n,\vep}(s)}) \, \d x \right|\\
&\leq  2\int_M 2\sigma_1\big( |u_{n,\vep}(s)|^{\sigma_1}|\nabla u_{n,\vep}(s)|\big)\cdot \big( |u_{n,\vep}(s)|^{\sigma_1-1}   |\Re(u_{n,\vep}(s) \overline{\nabla u_{n,\vep}(s)}) | \big)\, \d x \\
&\leq  2\int_M \frac{\sigma_1}{\sqrt{2\sigma_2}}\Big( |u_{n,\vep}(s)|^{2\sigma_1}|\nabla u_{n,\vep}(s)|^2+ 2\sigma_2 |u_{n,\vep}(s)|^{2\sigma_1-2}  \big| \Re(u_{n,\vep}(s) \overline{\nabla u_{n,\vep}(s)})\big|^2 \Big) \, \d x \\
&\leq a \int_M \left[ |u_{n,\vep}(s)|^{2\sigma_2}|\nabla u_{n,\vep}(s)|^2 + 2\sigma_2 |u_{n,\vep}(s)|^{2\sigma_2-2} \big|\Re(u_{n,\vep}(s) \overline{\nabla u_{n,\vep}(s)})\big|^2 \right] \d x + 2C(a, \sigma_1, \sigma_2) \|\nabla u_{n,\vep}(s)\|_{H}^2,
\end{align*}
\endgroup
where $C(a, \sigma_1, \sigma_2) = \frac{\sigma_1(1+2\sigma_2)(\sigma_2-\sigma_1)}{\sigma_2 \sqrt{2\sigma_2}} \left( \frac{\sqrt{2}\sigma_1^2}{a \sigma_2^{3/2}} \right)^{\sigma_1/(\sigma_2-\sigma_1)}$.

\noindent Similarly, we find that
\begin{align}
    &2\Re\big( - \Delta u_{n,\vep}(s),  -a P_nf_2( u_{n,\varepsilon}(s) ) \big)_H\nonumber\\
    &=-2a\Re\big(\nabla  u_{n,\vep}(s),  \nabla(|u_{n,\varepsilon}(s)|^{2\sigma_2} u_{n,\varepsilon}(s) )\big)_H\nonumber\\
    &=-2a\int_M \Big[ |u_{n,\vep}(s)|^{2\sigma_2}|\nabla
u_{n,\vep}(s)|^2+ 2\sigma_2 |u_{n,\vep}(s)|^{2\sigma_2-2} \big(\Re(u_{n,\vep}(s)\overline{ \nabla u_{n,\vep}(s)})\big)^2\Big] \d x.
\end{align}
By using \eqref{eq-302}, we infer
\begin{align*}
 2\Re\big( - \Delta u_{n,\vep}(s),  -(\gamma+\i\eta)S_ng_{\varepsilon}(S_n u_{n,\varepsilon}(s))  \big)_H &=-2\Big( \nabla S_n u_{n,\vep}(s),  \nabla (\gamma+\i\eta) g_{\varepsilon}(S_n u_{n,\varepsilon}(s)) \Big)_{H}\\
&\leq  0.
\end{align*}

\noindent  Substituting the identities and estimates established above into \eqref{Ito-lem-proof-115-1}, we obtain
\begin{align*}
\| u_{n,\vep}(t)\|_H^2+\|\nabla u_{n,\vep}(t)\|_H^2\leq &\|\nabla P_nu_0\|_H^2+\| P_nu_0\|_H^2
+2C(a,\sigma_1,\sigma_2) \int_0^t \|\nabla u_{n,\vep}(s)\|_H^2 \d s\\
&+2\int_0^t \Re\left( - \Delta u_{n,\vep}(s),- \mu_{n} u_{n,\vep}(s)\right)_H \d s\\
&+2\int_0^t \sum_{m=1}^{\infty}\Re\big( - \Delta u_{n,\vep}(s),  -\i
S_ne_m S_n u_{n,\vep}(s) \big)_H  \mathrm{d} \beta_m(s) \\
&+ \sum_{m=1}^{\infty}\int_0^t \left\|\nabla S_n e_m S_n
u_{n,\vep}(s)\right\|_H^2 \d s.
\end{align*}
Let us denote
\begin{align*}
X(t):=\| u_{n,\vep}(t)\|_H^2+\|\nabla u_{n,\vep}(t)\|_H^2.
\end{align*}
Fix $q\geq1$ and localize the process if necessary.  First observe that
\begin{align*}
    \Big\| \int_0^t \|\nabla u_{n,\vep}(s)\|_H^2 \d s\Big\|_{L^q(\Omega;L^{\infty}(0,t))}\leq \int_0^t \| X\|_{L^q(\Omega;L^{\infty}(0,s))} \d s.
\end{align*}
For the stochastic term, by using \eqref{eq-319-1} and \eqref{eq-319-2} and the Burkholder-Davis-Gundy inequality, we infer
\begin{align*}
&\Big\| 2\int_0^t \sum_{m=1}^{\infty}\Re\big( - \Delta u_{n,\vep}(s),  -\i
S_ne_m S_n u_{n,\vep}(s) \big)_H  \mathrm{d} \beta_m(s) \Big\|_{L^q(\Omega;L^{\infty}(0,t))}\\
&\lesssim 2\Big\| \Big(     \sum_{m=1}^{\infty} \big| \Re\big( - \Delta u_{n,\vep}(s),  -\i  S_ne_{m}S_n u_{n,\vep}(s)\big)_{H} \big|^{2}        \Big)^{\frac{1}2}    \Big\|_{L^{q}(\Omega;L^2(0,t))}\\
&\lesssim 2\Big\| \Big(     \sum_{m=1}^{\infty}  \|
u_{n,\vep}(\cdot)\|_{H^1}^4\big( \|e_m\|_{L^\infty(M)}^2
+\|\nabla e_m\|_{L^\infty(M)}^2\big)
   \Big)^{\frac{1}2}    \Big\|_{L^{q}(\Omega;L^2(0,t))}\\
   &\leq 2K_e^{\frac12} \|X   \|_{L^{q}(\Omega;L^2(0,t))}\\
&\leq \delta \| X\|_{L^{q}(\Omega;L^{\infty}(0,t))}+C_{q,\delta} \int_0^t  \| X\|_{L^{q}(\Omega;L^{\infty}(0,s))} \d s.
\end{align*}
By using  \eqref{eq-714-5},  we have
\begin{align*}
\Big\| \sum_{m=1}^{\infty}\int_0^{\cdot} \left\|\nabla S_n e_m S_n
u_{n,\vep}(s)\right\|_H^2 \d s\Big\|_{L^{q}(\Omega;L^\infty(0,t))} &\lesssim \Big\|  \int_0^t K_e\|u_{n,\vep}(s)\|_{H^1}^2\d s\Big\|_{L^{q}(\Omega;L^\infty(0,t))}\\
&\lesssim \int_0^t  \| X\|_{L^{q}(\Omega;L^{\infty}(0,s))} \d s.
\end{align*}
Similar to \eqref{eq-326-1}, we obtain
\begin{align}
 &\Big\| 2 \int_0^t \Re\big( - \Delta u_{n,\vep}(s),- \mu_{n} u_{n,\vep}(s)\big)_H \d s \Big\|_{L^{q}(\Omega;L^\infty(0,t))} \nonumber\\
&=\Big\|2 \int_0^t  \Re\big( \nabla u_{n,\vep}(s),-\frac12 \sum_{m=1}^{\infty}\nabla(S_n e_m S_n)^2 u_{n,\vep}(s)\big)_H \d s\Big\|_{L^{q}(\Omega;L^\infty(0,t))}\nonumber\\
&\lesssim_{K_e}  \int_0^t  \| X\|_{L^{q}(\Omega;L^{\infty}(0,s))} \d s .
\end{align}
Combining the above estimates and choosing $\delta$ small enough, we obtain
\begin{align*}
    \| X\|_{L^{q}(\Omega;L^{\infty}(0,t))} \lesssim \|u_0\|_{H^1}^2+\int_0^t  \| X\|_{L^{q}(\Omega;L^{\infty}(0,s))} \d s.
\end{align*}
Gronwall's lemma  gives the claim \eqref{eq-uni-est-707-2} for every $r\geq2$ by taking $q=r/2$.
The remaining $1\leq r<2$ follow from H\"older's inequality.

The proof of the Aldous condition [A] is analogous to that of Proposition \ref{prop-defo-subcritial}, using $\|f_2(u)\|_{H^{-1}}\lesssim\|u\|_{H^1}^{2\sigma_2+1}$ and \eqref{eq-uni-est-707-2} with $r=2\sigma_2+1$ for the additional nonlinear damping term.
\end{proof}

\section{Existence and  uniqueness of solutions to the regularized equation}\label{sec-EP}
\subsection{Existence of martingale solutions}

In this subsection we construct  a  solution of \eqref{app-main-Eq-1} on a fixed interval $[0,T]$ as a  limit of the Galerkin sequence $u_{n,\varepsilon}$ as $n\to\infty$, using the space $Z_T$ defined in \eqref{eq-ZT}.
 Based on the a priori estimates on the Galerkin approximating sequence established in Propositions \ref{prop-defo-subcritial} and \ref{prop-focusing-supercritical}, we can apply Corollary  \ref{coro-cri} to find  a subsequence $\left(u_{n_k}\right)_{k \in \mathbb{N}}$, a probability space $(\tilde{\Omega}, \tilde{\mathcal{F}}, \tilde{\mathbb{P}})$ and random variables $v_k, v: \tilde{\Omega} \rightarrow Z_T$ with $\tilde{\mathbb{P}}^{v_k}=\mathbb{P}^{u_{n_k}}$ such that
\begin{align}\label{eq-con-vk}
v_k \rightarrow v\quad \tilde{\mathbb{P}}\text{-a.s. in }Z_T\quad  \text{for }k \rightarrow \infty.
\end{align}
For simplicity, write $H_k,P_k,S_k,\mu_k$ for $H_{n_k},P_{n_k},S_{n_k},\mu_{n_k}$, respectively.

Similar arguments as in the proof of \cite[Proposition 6.1(b)]{BHW2019} we have $v_k \in C\left([0, T], H_k\right) \tilde{\mathbb{P}}$-a.s. and for all $r \in[1, \infty)$, there is $C>0$ with
\begin{align}\label{0407-3}
\sup _{k \in \mathbb{N}} \tilde{\mathbb{E}}\left[\left\|v_k\right\|_{L^{\infty}\left(0, T ; H\right)}^r\right]+\sup _{k \in \mathbb{N}} \tilde{\mathbb{E}}\left[\left\|v_k\right\|_{L^{\infty}\left(0, T ; H^1(M)\right)}^r\right] \leq C .
\end{align}
and  hence
\begin{align}\label{0407-4}
\tilde{\mathbb{E}}\left[\|v\|_{L^{\infty}\left(0, T ; H\right)}^r\right]+\tilde{\mathbb{E}}\left[\|v\|_{L^{\infty}\left(0, T ; H^1(M)\right)}^r\right] \leq C.
\end{align}

\begin{proposition}
For all $t\in[0,T]$ and $\phi\in H^1(M)$,  $\tilde{\mathbb{P}}$-a.s. as $k\rightarrow\infty$
 \begin{align*}
(v_k(t),\phi)_H & \rightarrow \langle v(t),\phi\rangle, \\
\int_0^t \big( \i \Delta v_k(s), \phi \big)_H \d s & \rightarrow \int_0^t \langle \i \Delta v(s),\phi\rangle \d s,\\
\int_0^t  \big( \i\lambda P_k f_1(v_k(s)),\phi\big )_H \d s  & \rightarrow \int_0^t \big\langle \i\lambda f_1(v(s)),\phi \big\rangle\, \d s\\
\int_0^t ( aP_k f_2( v_k(s)), \phi)_H \d s & \rightarrow \int_0^t \langle af_2( v(s)),\phi\rangle\, \d s,\\
\int_0^t \big\langle  (\gamma+\i\eta)S_k g_{\varepsilon}(S_k v_{k}(s)) , \phi \big\rangle\,\d s& \rightarrow \int_0^t \big\langle  (\gamma+\i\eta) g_{\varepsilon}( v(s)) , \phi \big\rangle\,\d s\\
\int_0^t  \Big( -\frac{1}{2}\sum_{m=1}^{\infty}\left(S_k e_m S_k\right)^2v_k(s),\phi\Big)_H \d s  & \rightarrow \int_0^t  \Big\langle - \frac{1}{2}\sum_{m=1}^{\infty}  e_m^2 v(s), \phi \Big\rangle \d s.
\end{align*}
\end{proposition}

\begin{proof} Let us fix $\phi\in H^1(M)$ and $t\in[0,T]$.
By \eqref{eq-con-vk}, $v_k \rightarrow v$ in $C([0, T], H^{-1}(M))$,
$\tilde{\mathbb{P}}$-a.s. Hence   as  $k\rightarrow \infty$
 \begin{align*}
 |(v_k(t),\phi)_H- \langle v(t), \phi \rangle |&= \left| \langle v_k(t)-v(t), \phi \rangle\right| \leq \|v_k(t)-v(t)\|_{H^{-1}(M)}\|\phi\|_{H^1} \\
 &\leq \sup _{t \in[0, T]}\left\|v_k(t)-v(t)\right\|_{H^{-1}}\|\phi\|_{H^1} \rightarrow0,
\end{align*}
 Note that  $\Delta \phi \in H^{-1}(M)$.
Since $v_k\rightarrow v$ in $C_w\left([0, T], H^1(M)\right)$,  we have for any fixed $\Phi \in H^{-1}(M)$, $\sup _{s \in[0, T]}\left|\left\langle v_k(s)-v(s), \Phi\right\rangle\right| \rightarrow 0$. Setting $\Phi=\Delta \phi$, we obtain as $k\rightarrow \infty$,
\begin{align*}
\int_0^t \Big| \big\langle \i \Delta v_k(s), \phi \big\rangle - \big\langle \i \Delta v(s), \phi \big\rangle \Big| \d s
&= \int_0^t \Big| \big\langle \i ( v_k(s) - v(s)), \Delta \phi \big\rangle \Big| \d s\\
 &\leq T \sup_{s\in[0,T]} \Big| \big\langle \i ( v_k(s) - v(s)), \Delta \phi \big\rangle \Big| \rightarrow 0.
\end{align*}
 Since  $v_k\rightarrow v$  in  $L^{2\sigma_1+2}\left(0, T ; L^{2\sigma_1+2}(M)\right) $, as $k\rightarrow \infty$, by using \eqref{eq-adjoint-pn} we obtain
\begin{align*}
 &\int_0^t \big|  \big(\i\lambda P_k f_1(v_k(s)),\phi\big )_H - \big\langle \i\lambda f_1(v(s)),\phi \big\rangle \big| \d s\\
 &\leq \int_0^t \big|  \big\langle \i\lambda f_1(v_k(s)),(P_k -I)\phi\big\rangle\big| \d s + \int_0^t \big|  \big\langle \i\lambda \big( f_1(v_k(s)) -f_1(v(s))\big),\phi \big\rangle \big|\d s\\
 &\leq \| \i\lambda f_1(v_k(s))\|_{L^1(0,T;H^{-1}(M))} \|(P_k -I)\phi  \|_{H^1} + \| \i\lambda \big( f_1(v_k(s)) -f_1(v(s))\big)\|_{L^1(0,T;H^{-1}(M))} \|\phi \|_{H^1} \\
 &\lesssim \| \i\lambda f_1(v_k(s))\|_{L^1(0,T;L^{\frac{2\sigma_1+2}{2\sigma_1+1}}(M) )} \|(P_k -I)\phi  \|_{H^1} + \| \i\lambda \big( f_1(v_k(s)) -f_1(v(s))\big)\|_{L^1(0,T;L^{\frac{2\sigma_1+2}{2\sigma_1+1}}(M))} \|\phi \|_{H^1} \\
 &\lesssim T^{\frac1{2\sigma_1+2}}\|v_k\|_{L^{2\sigma_1+2}(0,T; L^{2\sigma_1+2}(M))}^{2\sigma_1+1}\|(P_k -I)\phi  \|_{H^1} \\
 & \quad +T^{\frac1{2\sigma_1+2}}(\| v_k\|_{L^{2\sigma_1+2}(0,T; L^{2\sigma_1+2}(M))}+\| v\|_{L^{2\sigma_1+2}(0,T; L^{2\sigma_1+2}(M))})^{2\sigma_1} \|v_k-v\|_{L^{2\sigma_1+2}(0,T; L^{2\sigma_1+2}(M))} \| \phi\|_{H^1}
 \end{align*}
 where we used embedding  $L^{\frac{2\sigma_1+2}{2\sigma_1+1}}(M) \hookrightarrow H^{-1}(M)$, as $0<\sigma_1<\infty$ in the third inequality and H\"older's inequality in the last inequality. Convergence in $C_w([0,T];H^1(M))$ implies that
$\{v_k\}$ is bounded in $L^\infty(0,T;H^1(M))$ almost surely. Together with convergence in $C([0,T];H^{-1}(M))$, interpolation and Sobolev embedding in dimensions one and two yield
\[
v_k\to v\quad\text{in }
C([0,T];L^{2\sigma_2+2}(M))
\quad\text{almost surely}.
\]
The same argument therefore gives
\begin{align*}
     \int_0^t \big| ( a P_k f_2( v_k(s)), \phi)_H - \langle af_2( v(s)),\phi\rangle\big| \d s\rightarrow 0,
 \end{align*}
 as $k\rightarrow \infty$.
 \begin{align*}
     &\int_0^t \big| \big\langle  (\gamma+\i\eta)S_k g_{\varepsilon}(S_k v_{k}(s)) -  (\gamma+\i\eta) g_{\varepsilon}( v(s)) , \phi \big\rangle \big|\, \d s\\
     &\leq  \int_0^t \big| \big\langle  (\gamma+\i\eta)(S_k-I) g_{\varepsilon}(S_k v_{k}(s)) , \phi \big\rangle \big|\, \d s+ \int_0^t \big| \big\langle  (\gamma+\i\eta) \big( g_{\varepsilon}(S_k v_{k}(s)) - g_{\varepsilon}( v(s)) \big), \phi \big\rangle \big|\, \d s\\
     &\lesssim_{\gamma,\eta} \| g_{\varepsilon}(S_k v_{k}(s))  \|_{L^1(0,T;H^{-1}(M))} \|(S_k -I)\phi  \|_{H^1}+\| g_{\varepsilon}(S_k v_{k}(s))  -g_{\varepsilon}( v(s))\|_{L^1(0,T;H^{-1}(M))} \|\phi  \|_{H^1}\\
     &\lesssim \varepsilon^{-\alpha/2} \|(S_k -I)\phi  \|_{H^1(M)} \int_0^T \|S_k v_{k}(s)\|_{H}\d s+\|\phi  \|_{H^1}\int_0^t \varepsilon^{-\alpha/2}\| S_k v_{k}(s) -v(s) \|_H \ds\\
     &\rightarrow 0.
 \end{align*}
Since  $S_k$ are contractive self-adjoint operators and  $\sum_{m\in\mathbb{N}}\|e_m\|_{L^{\infty}(M)}^2\leq K_e<\infty$, by using \eqref{eq-con-vk} and the Lebesgue dominated convergence theorem, we find
\begin{align*}
 &\int_0^t \Big|   \big( -\frac{1}{2}\sum_{m=1}^{\infty}(S_k e_m S_k)^2v_k(s),\phi\big)_H -  \big( -\frac{1}{2} \sum_{m=1}^{\infty}  e_m^2 v(s), \phi \big)_H \Big| \d s\\
 &\leq \int_0^t\frac{1}{2} \sum_{m=1}^{\infty} \Big|   \big(  v_k(s),S_k e_m S_k^2 e_m (S_k -I)\phi\big)_H \Big| \d s +\int_0^t \frac{1}{2} \sum_{m=1}^{\infty} \Big|   \big(  v_k(s), S_ke_m(S_k^2-I)e_m\phi\big)_H \Big| \d s \\
 &\quad +\int_0^t \frac{1}{2}\sum_{m=1}^{\infty}\Big|   \big(  v_k(s),( S_k-I)e_m^2\phi\big)_H \Big| \d s+\int_0^t \frac{1}{2} \sum_{m=1}^{\infty} \Big|   \big(e_m^2(v_k(s)-v(s)),\phi\big)_H \Big| \d s \\
& \rightarrow 0,\quad k\rightarrow\infty.
 \end{align*}
where we used $v_k \rightarrow v$ in $C([0, T], H^{-1}(M))$, and $S_k\phi\rightarrow \phi$ in $H^1(M)$ for $\phi\in H^1(M)$ and $k\rightarrow\infty$.

\end{proof}
Since each $v_k$ has the same law as $u_{n_k}$ which is a martingale solution to equation \eqref{eqn-Ito-Galer}, one can easily prove that each process $N_k: \tilde{\Omega} \times[0, T] \rightarrow H_k$ defined by
\begin{align*}
    N_k(t)=-v_k(t)+P_k u_0+\int_0^t\Big[&\i\Delta v_k(s)-\i\lambda P_k f_1(v_k(s))-a P_k f_2(v_k(s))-( \gamma+\i\eta)S_k g_\vep(S_k v_k(s))\\
&\quad- \mu_k(v_k(s))\Big] \mathrm{d} s,
\end{align*}
for $k \in \mathbb{N}$ and $t \in[0, T]$ is an $H$-valued continuous square integrable martingale w.r.t. the filtration $\tilde{\mathscr{F}}_{k, t}:=\sigma\left(v_k(s): s \leqslant t\right)$ and its quadratic variation is given by
\begin{align}
\left\langle\left\langle N_k\right\rangle\right\rangle_t \psi= & \sum_{m=1}^{\infty} \int_0^t \i S_k e_m S_k v_k(s) \operatorname{Re}\left(\i S_k e_m S_k v_k(s), \psi\right)_H \mathrm{~d} s.
\end{align}
for all $\psi \in H$ and $t \in[0, T]$.The martingale property can be rephrased as
\begin{align}\label{eq-0407-1}
\tilde{\mathbb{E}}\left[\operatorname{Re}\left(N_k(t)-N_k(s), \psi\right)_H h(\left.v_k\right|_{[0, s]})\right]=0
\end{align}
and
\begin{align}\label{eq-0407-2}
& \tilde{\mathbb{E}}\Big[\Big(\operatorname{Re}\left(N_k(t), \psi\right)_H \operatorname{Re}\left(N_k(t), \varphi\right)_H-\operatorname{Re}\left(N_k(s), \psi\right)_H \operatorname{Re}\left(N_k(s), \varphi\right)_H \nonumber\\
& \quad-\sum_{m=1}^{\infty} \int_s^t \operatorname{Re}\left(\i S_k e_m S_k v_k(r), \psi\right)_H \operatorname{Re}\left(\i S_k e_m S_k v_k(r), \varphi\right)_H\, \mathrm{d} r \Big) h\big(\left.v_k\right|_{[0, s]}\big)\Big]=0,
\end{align}
for all $0\leq s\leq t\leq T$, $\psi,\varphi\in H^1(M)$, and bounded continuous functions $h:C([0,s];H^{-1}(M))\to\mathbb R$.

At this stage, it is useful to introduce the following notation. Let $\iota: H^1(M) \hookrightarrow H$ denote the standard continuous embedding, and let $\iota^*$ : $H \rightarrow H^1(M)$ be its corresponding Hilbert-space adjoint. This is characterized by the relation $(\iota u, v)_{H}=\left(u, \iota^* v\right)_{H^1(M)}$ for all $u \in H^1(M)$ and $v \in H$. Furthermore, we define the operator $L:=\left(\iota^*\right)^{\prime}: H^{-1}(M) \rightarrow H$ as the topological dual of $\iota^*$, formulated with respect to the standard Gelfand triple $H^1(M) \hookrightarrow H \,\overline{\sim}\,  H^* \hookrightarrow H^{-1}(M)$.

Now we define a process on $\tilde{\Omega}\times[0,T]$ by
$$
N(t)=-v(t)+ u_0+\int_0^t\Big[\i \Delta v(s)-\i\lambda  f_1(v(s))-a f_2(v(s))-(\gamma+\i\eta)g_\vep(v(s))- \mu v(s)\Big] \mathrm{d} s,
$$
which has $H^{-1}(M)$-valued  continuous paths and $N(t)\in L^2(\tilde{\Omega};H^{-1}(M))$.  By \eqref{eq-con-vk} and interpolation between $H^{-1}(M)$
and $H^1(M)$, we have $v_k\to v$ almost surely in
$C([0,T];H)$. Together with \eqref{0407-3},
\eqref{0407-4}, the strong convergence of $S_k$,
and by assumption $\sum_m\|e_m\|_{L^\infty}^2\leq K_e$, this gives
\begin{align}\label{eq-noise-coeff-conv}
    \tilde{\mathbb E}\int_0^T\sum_{m=1}^{\infty}
\|S_ke_mS_kv_k(r)-e_mv(r)\|_H^2\,\d r\longrightarrow0.
\end{align}
Moreover, Burkholder-Davis-Gundy inequality and \eqref{0407-3} yield
\begin{align}\label{eq-Nk-fourth-moment}
    \sup_k\tilde{\mathbb E}\sup_{t\leq T}\|N_k(t)\|_H^4
\leq CK_e^2T^2
\sup_k\tilde{\mathbb E}\sup_{t\leq T}\|v_k(t)\|_H^4<\infty.
\end{align}
By \eqref{eq-noise-coeff-conv}, \eqref{eq-Nk-fourth-moment}  and the definitions
of $N_k$ and $N$, we infer
for every $t\in[0,T]$
and $\psi\in H^1(M)$,
\begin{equation}\label{eq-Nk-pairing-conv}
\Re(N_k(t),\psi)_H
\longrightarrow\langle N(t),\psi\rangle\quad\tilde{\mathbb P}\text{-almost surely}.
\end{equation}
Since $h$ is bounded, \eqref{eq-Nk-fourth-moment} and \eqref{0407-3}  imply uniform integrability
of the random variables inside the expectations in
\eqref{eq-0407-1} and \eqref{eq-0407-2}.
Their convergence in probability follows from
\eqref{eq-Nk-pairing-conv},
\eqref{eq-noise-coeff-conv}, and
\eqref{eq-con-vk}, together with the continuity of $h$.
Vitali's convergence theorem therefore allows us to take
limits in the expectations in
\eqref{eq-0407-1} and \eqref{eq-0407-2}.

Let us take $\psi=\iota^*\zeta$ and $\varphi=\iota^*\xi$,
where $\zeta,\xi\in H$. Following the argument in \cite[Lemma 6.4]{BHW2019}, we can conclude that $LN$ is an $H$-valued continuous
square integrable martingale with respect to the filtration
$\tilde{\mathbb F}=(\tilde{\mathscr F}_t)_{t\in[0,T]}$,
defined as the usual augmentation of the natural filtration
$(\sigma(v(s):0\leq s\leq t))_{t\in[0,T]}$.
Its quadratic variation is given by
\begin{align*}
\langle\langle LN\rangle\rangle_t\zeta
=\sum_{m=1}^{\infty}\int_0^t
\i L(e_mv(s))
\operatorname{Re}\big(\i L(e_mv(s)),\zeta\big)_H\,ds,
\qquad \zeta\in H.
\end{align*}

By the martingale representation theorem (see \cite[Theorem 8.2]{DPG14}), there exists an auxiliary stochastic basis $\big(\tilde{\tilde{\Omega}}, \tilde{\tilde{\mathcal{F}}}, \tilde{\tilde{\mathbb{P}}},(\tilde{\tilde{\mathcal{F}}}_t)_t\big)$ such that, on the product extension $(\hat{\Omega}, \hat{\mathscr{F}}, \hat{\mathbb{P}})=(\tilde{\Omega} \times \tilde{\tilde{\Omega}}, \tilde{\mathscr{F}} \otimes \tilde{\tilde{\mathscr{F}}}, \tilde{\mathbb{P}} \otimes \tilde{\tilde{\mathbb{P}}})$  there exist independent standard real $\hat{\mathbb F}$-Brownian motions $\{\hat\beta_m\}_{m\geq1}$ satisfying
\begin{align*}
LN(t)=\sum_{m=1}^{\infty}\int_0^t
\mathrm iL(e_mv(s))\,d\hat\beta_m(s),
\qquad t\in[0,T],
\end{align*}
almost surely. Here $\hat{\mathbb F}=(\hat{\mathscr F}_t)_{t\in[0,T]}$ is the usual augmentation of the product filtration $(\tilde{\mathscr F}_t\otimes \tilde{\tilde{\mathscr F}}_t)_{t\in[0,T]}$. By Assumption~\ref{ass-noise} and the finite volume
of $M$,
\begin{align*}
    \sum_{m=1}^{\infty}\|e_m\|_{L^2(M;\mathbb R)}^2<\infty.
\end{align*}
Consequently, the series
\begin{align*}
\hat W(t)=\sum_{m=1}^{\infty}e_m\hat\beta_m(t)
\end{align*}
defines an $L^2(M;\mathbb R)$-valued
$\hat{\mathbb F}$-Wiener process.
 By \eqref{0407-4}, we find
\begin{align*}
 \hat{\mathbb{E}} \int_0^T \sum_{m=1}^{\infty}\left\|e_m v(s)\right\|_{H^{-1}}^2 \mathrm{~d} s
&\lesssim \hat{\mathbb{E}} \int_0^T \sum_{m=1}^{\infty}\left\|e_m v(s)\right\|_{H^1}^2 \mathrm{~d} s \\
& \leqslant \hat{\mathbb{E}} \int_0^T\Big(\sum_{m=1}^{\infty}\left\|e_m\right\|_{\mathcal{L}(H^1)}^2\Big)\|v(s)\|_{H^1}^2 \mathrm{~d} s \\
& \lesssim \hat{\mathbb{E}} \int_0^T\|v(s)\|_{H^1}^2 \mathrm{~d} s \lesssim\|v\|_{L^2\left(\hat{\Omega}, L^{\infty}(0, T ; H^1(M))\right)}^2<+\infty
\end{align*}
which  makes the stochastic integral with integrands $\mathrm i e_mv$ well defined in $H^{-1}(M)$. Using  the continuity of the operator
$L$, we get
\begin{align}
&\sum_{m=1}^{\infty} \int_0^t \i  L e_m v(s) \mathrm{d} \hat{\beta}_m(s)=L\Big(\sum_{m=1}^{\infty} \int_0^t \i e_m  v(s) \mathrm{d} \hat{\beta}_m(s)\Big),
\end{align}
for all $t\in[0,T]$. The definition of $N$ and the injectivity of $L$ yield the equality
\begin{align}\label{eq-v-integral}
& \sum_{m=1}^{\infty}\int_0^t \i e_m v(s) \mathrm{d} \hat{\beta}_m(s)\nonumber\\
&=-v(t)+ u_0+\int_0^t\Big[\i \Delta v(s)-\i\lambda  f_1(v(s))-a f_2(v(s))-(\gamma+\i\eta)g_\vep(v(s))-\mu v(s)\Big] \mathrm{d} s,
\end{align}
in $H^{-1}(M)$ for $t\in[0,T]$.

The mass  estimate is given by \eqref{0407-4}. Moreover, \eqref{eq-con-vk} and the definition of $Z_T$ imply that
$v\in C_w([0,T];H^1(M))$ almost surely. Since $v\in C([0,T];H^{-1}(M))$ and its paths are bounded in $H^1(M)$, interpolation yields $v\in C([0,T];H)$ almost surely.   Consequently, together with \eqref{eq-v-integral}, we conclude that the system $(\hat{\Omega}, \hat{\mathscr{F}}, \hat{\mathbb{P}}, \hat{W}, \hat{\mathbb{F}}, v)$ is a martingale solution of equation \eqref{app-main-Eq-1} with  initial data $u_0$. This naturally leads to the following theorem.

\begin{theorem}\label{TH-existence} Let  $u_0\in H^1(M)$. Under  Assumptions \ref{ass-noise}, \ref{assum-main-b} and \ref{assu-sigma2}, there exists a martingale solution  $(\tilde{\Omega}, \tilde{\mathcal{F}}, \tilde{\mathbb{P}}, \tilde{W}, \tilde{\mathbb{F}}, u_\varepsilon)$  of equation \eqref{app-main-Eq-1}  which satisfies, for every $r\in[1,\infty)$,
\begin{align}\label{mso-H-1-eq}
\tilde{\mathbb{E}}\Big[\sup _{t \in[0, T]} \|u_\vep(t)\|_{H^1(M)}^r\Big]\leq C_{r,T}<\infty.
\end{align}
The constant $C_{r,T}$ may depend on $r,T,\sigma_1,\sigma_2$, $\eta,\gamma$, $K_e$, $M$, and $\|u_0\|_{H^1}$, but is independent of
$\varepsilon\in(0,1)$.  Moreover,
\begin{align}\label{bounded-mass-eq1}
    \|u_\vep(t)\|_H\leq \|u_0\|_H,\quad \tilde{\mathbb{P}}\text{-a.s.}
\end{align}

\end{theorem}

\begin{proposition}\label{prop-idenentiy-mass} Let  $(\tilde{\Omega}, \tilde{\mathcal{F}}, \tilde{\mathbb{P}}, \tilde{W}, \tilde{\mathbb{F}}, u_\varepsilon)$  be a martingale solution of equation \eqref{app-main-Eq-1} . Then $\tilde{\mathbb P}$-almost surely, we have  for all $t\in[0,T]$
\begin{align}\label{eq-909-1-1}
  &  \left\|u_\varepsilon(t)\right\|_H^2 =\left\|u_0\right\|_H^2-2 \gamma \int_0^t \int_M \frac{\left|u_\vep(s)\right|^2}{(|u_{\vep}(s)|^2+\vep)^{\alpha / 2}} \d x \d s
   - 2a \int_0^t\|u_{\vep}(s)\|_{L^{2\sigma_2+2}(M)}^{2\sigma_2+2} \d s.
\end{align}
Moreover, there  exists  $\kappa>0$, independent of $\varepsilon\in(0,1)$,  such that $\tilde{\mathbb{P}}$-a.s.
\begin{align}\label{exp-dec-L2-vep}
    \left\|u_\varepsilon(t)\right\|_H^2 \leq  e^{-\kappa t}\left\|u_0\right\|_H^2.
\end{align}
\end{proposition}
\begin{proof}
For $\rho>0$, let $J_\rho=\rho(\rho-\Delta)^{-1}$.
For every $s\in\mathbb R$, $J_\rho$ is a contraction on $H^s(M)$,
\begin{equation}\label{eq:R_lambda_prop}
J_\rho v\to v\quad\text{in }H^s(M)
\quad\text{as }\rho\to\infty,\qquad v\in H^s(M),
\end{equation}
and
\begin{equation}\label{eq-R-lambda-2}
\|J_\rho\|_{\mathcal{L}(H^s(M)}\leq1,\quad\quad\|J_\rho\|_{H^s(M)\to H^{s+2}(M)}
\leq\max\{1,\rho\}.
\end{equation}

Applying $J_\rho$ to \eqref{app-main-Eq-1} and then applying
the It\^o lemma,  shows
\begin{align}\label{eq-Ito-mu-1}
\|J_\rho u_\vep(t)\|_H^2
={}&\|J_\rho u_0\|_H^2
-2\Re\int_0^t\big( J_\rho u_\vep(s),
J_\rho[\mathrm i\lambda f_1(u_\vep(s))+af_2(u_\vep(s))
+(\gamma+\mathrm i\eta)g_\vep(u_\vep(s))]\big)_H\,\ds\nonumber\\
&+\sum_{m=1}^{\infty}\int_0^t\left(\|J_\rho(e_mu_\vep(s))\|_H^2
-\Re\big( J_\rho u_\vep(s),J_\rho(e_m^2u_\vep(s))\big)_H\right)\,\ds\nonumber\\
&-2\sum_{m=1}^{\infty}\int_0^t
\Re\big( J_\rho u_\vep(s),\mathrm iJ_\rho(e_mu_\vep(s))\big)_H
\,\d\widetilde\beta_m(s).
\end{align}
Here we used the fact that   $J_\rho$ commutes with $\Delta$ and
\begin{equation}\label{eq-909-6}
\Re\big( J_\rho u_\vep,\mathrm iJ_\rho\Delta u_\vep\big)_H
=\Re\big( J_\rho u_\vep,\mathrm i\Delta J_\rho u_\vep\big)_H=0.
\end{equation}

 We now justify taking the limit in each term of \eqref{eq-Ito-mu-1} as $\rho\to\infty$. Since $s\in[0,T]$, by \eqref{eq:R_lambda_prop},
 \begin{align*}
  &   \Re\big( J_\rho u_\vep(s),\i\lambda J_\rho f_1(u_\vep(s))\big)_H
\to\Re\big( u_\vep(s),i\lambda f_1(u_\vep(s))\big)_H=0\\
  &   \Re\big( J_\rho u_\vep(s),a J_\rho f_2(u_\vep(s))\big)_H
\to\Re\big( u_\vep(s),a f_2(u_\vep(s))\big)_H=a\|u_\vep(s) \|_{L^{2\sigma_2+2}}^{2\sigma_2+2}\\
  &  \Re\big( J_\rho u_\vep(s),(\gamma+\i\eta)J_\rho g_{\vep}(u_\vep(s))\big)_H
\to \Re\big( u_\vep(s),(\gamma+\i\eta)g_{\vep}(u_\vep(s))\big)_H=\gamma \int_M\frac{|u_\vep|^2}{(|u_\vep|^2+\vep)^{\alpha/2}}\d x\\
&\sum_{m=1}^{\infty} \Re\big( J_\rho u_\vep(s),J_\rho(e_m^2u_\vep(s))\big)_H \to \sum_m\|e_m u_{\vep}(s)\|_H^2
 \end{align*}
Since $J_\rho$ is a contraction on both $H^1(M)$ and
$H^{-1}(M)$, Sobolev embedding $
H^1(M)\hookrightarrow L^{2\sigma_j+2}(M)$, $j=1,2$ and  $L^{{(2\sigma_j+2)}/{(2\sigma_j+1)}}(M) \hookrightarrow H^{-1}(M)$ give, for $j=1,2$,
\begin{align*}
\big|\langle J_\rho u_\vep(s),
J_\rho f_j(u_\vep(s))\rangle_H\big|
&\leq\|J_\rho u_\vep(s)\|_{H^1}
\|J_\rho f_j(u_\vep(s))\|_{H^{-1}}\\
&\leq\|u_\vep(s)\|_{H^1}
\|f_j(u_\vep(s))\|_{H^{-1}}\\
&\leq C\|u_\vep(s)\|_{H^1}
\|u_\vep(s)\|_{L^{2\sigma_j+2}}^{2\sigma_j+1}\\
&\leq C\|u_\vep(s)\|_{H^1}^{2\sigma_j+2}.
\end{align*}
Since $u_\vep\in C_w([0,T];H^1(M))$ almost surely, Lebesgue Dominated Convergence Theorem(DCT) therefore yields almost surely, for all $t\in[0,T]$
\begin{align}
&\int_0^t
\Re \big( J_\rho u_\vep(s),\i\lambda J_\rho f_1(u_\vep(s))\big)_H
\,ds \rightarrow 0\label{eq-1105-1}\\
& \int_0^t \big( J_\rho u_\vep(s),aJ_\rho f_2(u_\vep(s))\big)_H\d s
\to \int_0^t  a\|u_\vep(s) \|_{L^{2\sigma_2+2}}^{2\sigma_2+2}
\,ds,\quad\text{as }\rho\to\infty.\label{eq-1105-2}
\end{align}
For the sublinear damping, since
$|g_\vep(z)|\leq|z|^{1-\alpha}$ and $M$ has finite volume,
H\"older's inequality gives
\begin{align*}
    \|g_\vep(u_\vep(s))\|_H
\leq|M|^{\alpha/2}\|u_\vep(s)\|_H^{1-\alpha}.
\end{align*}
By \eqref{eq-R-lambda-2}, we obtain
\begin{align*}
    \big|\Re\big( J_\rho u_\vep(s),
J_\rho[(\gamma+\mathrm i\eta)g_\vep(u_\vep(s))]\big)_H\big|
\leq\sqrt{\gamma^2+\eta^2}\,
|M|^{\alpha/2}\|u_\vep(s)\|_H^{2-\alpha}.
\end{align*}
Since $u_\vep\in C([0,T];H)$ almost surely, again  the Lebesgue DCT shows almost surely for all $t\in[0,T]$
\begin{align}
    \int_0^t \Re\big( J_\rho u_\vep(s),(\gamma+\i\eta)J_\rho g_{\vep}(u_\vep(s))\big)_H\,\d s\to \gamma\int_0^t  \int_M\frac{|u_\vep|^2}{(|u_\vep|^2+\vep)^{\alpha/2}}\d x \,\d s.\label{eq-1105-3}
\end{align}
Moreover, observe that
\begin{align*}
\|J_\rho(e_mu_\vep)\|_H^2
+\big|\Re\big( J_\rho u_\vep,J_\rho(e_m^2u_\vep)\big)_H\big|
\leq2\|e_m\|_{L^\infty}^2\|u_\vep\|_H^2.
\end{align*}
Since $\sum_{m=1}^{\infty}\|e_m\|_{L^\infty}^2\leq K_e$ and $e_m$ is real-valued,
Lebesgue DCT gives, uniformly in $t\in[0,T]$ almost surely,
\begin{equation}\label{eq-909-4}
\sum_{m=1}^{\infty}\int_0^t\left(\|J_\rho(e_mu_\vep)\|_H^2
-\Re\big( J_\rho u_\vep,J_\rho(e_m^2u_\vep)\big)_H\right)\,\ds
\longrightarrow0,\quad\rho\rightarrow \infty.
\end{equation}
For each integer $K>\|u_0\|_H$, define the stopping time
$
\tau_K:=\inf\{t\in[0,T]:\|u_\vep(t)\|_H\geq K\}\wedge T.
$
Since $u_\vep$ is adapted and has continuous $H$-valued paths,
$\tau_K$ is a stopping time and
$\|u_\vep(s)\|_H\leq K$ for $0\leq s\leq\tau_K$,
almost surely.

For each $m$, almost everywhere in $(s,\omega)$,
\begin{align*}
   \Re\big( J_\rho u_\vep,\mathrm iJ_\rho(e_mu_\vep)\big)_H
\longrightarrow\Re\big( u_\vep,\mathrm i e_mu_\vep\big)_H=0, \quad \rho\rightarrow \infty
\end{align*}
and
\begin{align*}
\big|\Re\big( J_\rho u_\vep,\mathrm iJ_\rho(e_mu_\vep)\big)_H\big|^2
\leq\|e_m\|_{L^\infty}^2\|u_\vep\|_H^4.
\end{align*}
The contraction property \eqref{eq-R-lambda-2} of $J_\rho$ and
Assumption~\ref{ass-noise} give
\begin{align*}
&\sum_m \mathbf{1}_{[0,\tau_K]}(s)
\big|\Re\big(J_\rho u_\vep(s),
\mathrm iJ_\rho(e_mu_\vep(s))\big)_H\big|^2\leq\sum_m
\mathbf{1}_{[0,\tau_K]}(s)
\|e_m\|_{L^\infty}^2\|u_\vep(s)\|_H^4
\leq K^4K_e.
\end{align*}
Thus the Lebesgue DCT gives
\begin{align*}
    \widetilde{\mathbb E}\int_0^{\tau_K}
\sum_{m=1}^{\infty}
\big|\Re\big(J_\rho u_\vep(s),
\mathrm iJ_\rho(e_mu_\vep(s))\big)_H\big|^2\,\ds\to 0,\quad \rho\rightarrow\infty.
\end{align*}
By the It\^o isometry and Doob's maximal inequality,
\begin{align}\label{eq-909-5}
&\widetilde{\mathbb E}\sup_{t\in[0,T\wedge\tau_K]}
\Big|\sum_{m=1}^{\infty}\int_0^{t}
\Re\big(J_\rho u_\vep(s),
\mathrm iJ_\rho(e_mu_\vep(s))\big)_H
\,d\widetilde\beta_m(s)\Big|^2\to 0,\quad \rho\rightarrow\infty.
\end{align}
By passing along a subsequence almost surely for every such $K$,
\begin{align}\label{eq-115-2}
\sum_{m=1}^{\infty}\int_0^{t}
\Re\big(J_\rho u_\vep(s),
\mathrm iJ_\rho(e_mu_\vep(s))\big)_H
\,d\widetilde\beta_m(s)
\rightarrow0,\quad,\rho\to \infty,
\end{align}
 almost surely in $t\leq \tau_K$.
Since each continuous $H$-valued path is bounded on $[0,T]$,
$$\widetilde{\mathbb P}\Big(
\bigcup_{K\in\mathbb N,\;K>\|u_0\|_H}
\{\tau_K=T\}\Big)=1.$$
Consequently, along the same subsequence, \eqref{eq-115-2} holds almost surely on $[0,T]$.

For almost every path, \eqref{eq:R_lambda_prop} also gives $\|J_\rho u_\vep(t)\|_H^2\to\|u_\vep(t)\|_H^2$ for every $t\in[0,T]$, and $\|J_\rho u_0\|_H^2\to\|u_0\|_H^2$.
 Passing to the limit in \eqref{eq-Ito-mu-1} and using \eqref{eq-1105-1}, \eqref{eq-1105-2}, \eqref{eq-1105-3}, \eqref{eq-909-4} and \eqref{eq-115-2},
we obtain \eqref{eq-909-1-1} on a full probability event for all $t\in[0,T]$.

Applying the product rule to $e^{\kappa t}\|u_\varepsilon(t)\|_H^2$ gives
\begin{align}\label{eq-910-21}
   e^{\kappa t}\|u_\varepsilon(t)\|_H^2 & =\left\|u_0\right\|_H^2+ \kappa \int_0^t e^{\kappa s}\left\|u_\varepsilon(s)\right\|_H^2\d s -2 \gamma \int_0^te^{\kappa s}\int_M \frac{\left|u_\vep(s)\right|^2}{(|u_{\vep}(s)|^2+\vep)^{\alpha / 2}} \d x \d s\nonumber\\
  &\quad
   - 2a \int_0^te^{\kappa s}\|u_{\vep}(s)\|_{L^{2\sigma_2+2}(M)}^{2\sigma_2+2} \d s.
\end{align}
Choose $\kappa>0$ such that $\kappa  \leq  \frac12\min\left\{ a, \gamma 2^{-\frac{\alpha}{2}} \right\}$. Then for any $\sigma_2\geq0$,
\begin{align}\label{eq-910-4}
    \kappa \|u_\vep(s)\|_H^2
    &=\kappa \int_{\{x\in M: |u_\vep(s)|>1\}}|u_\vep(s)|^2 \d x+\kappa \int_{\{x\in M: |u_\vep(s)|\leq 1\}}|u_\vep(s)|^2 \d x\nonumber\\
&\leq \kappa \int_{\{x\in M: |u_\vep(s)|>1\}}|u_\vep(s)|^{2\sigma_2+2} \d x+\kappa 2^{\frac{\alpha}2} \int_{\{x\in M: |u_\vep(s)|\leq 1\}}\frac{|u_{\vep}(s)|^2}{(|u_{\vep}(s)|^2+\vep)^{\frac\alpha2}} \d x\nonumber\\
    &\leq \frac{a}2\|u_{\vep}(s)\|_{L^{2\sigma_2+2}(M)}^{2\sigma_2+2}+\frac{\gamma}2\int_{M} \frac{|u_{\vep}(s)|^2}{(|u_{\vep}(s)|^2+\vep)^{\frac\alpha2}}\d x.
\end{align}
Hence, we obtain
\begin{align*}
    \left\|u_\varepsilon(t)\right\|_H^2 \leq  e^{-\kappa t}\left\|u_0\right\|_H^2.
\end{align*}
\end{proof}

\subsection{Pathwise uniqueness}
Having established the existence of a martingale solution, we now proceed to prove pathwise uniqueness.
We call $(q,p)$ admissible if
\[
  \frac{2}{q}+\frac{d}{p}=\frac d2,\qquad q,p\ge2,
\]
excluding $(q,p,d)=(2,\infty,2)$.
For the two-dimensional estimates below we use $2<q<\infty$
and $p=2q/(q-2)$.

\begin{lemma}\label{lem-est-f-1}
Let $d=2$, $\sigma>0$ and $s \in(0,1)$. Then, we have $f(u)=|u|^{2\sigma}u: H^1(M) \rightarrow H^{s}(M)$ and
$$
\left\|f(u)\right\|_{H^{s}} \lesssim\|u\|_{H^1}^{2\sigma+1}, \quad u \in H^1(M) .
$$
\end{lemma}
\begin{proof}
Take $q \in[2, \infty)$ and $r \in(1, 2)$ with
$$
q \geq \max\left\{\frac{4\sigma}{1-s},\,2(2\sigma+1)\right\}, \quad \frac{1}{r}=\frac{1}{2}+\frac{2\sigma}{q} .
$$
which gives
$$
s-1 \leq-\frac{4\sigma}{q}=1-\frac{2}{r}
$$
hence we have the Sobolev embedding  $H^{1, r}(M) \hookrightarrow H^{s}(M)$. Meanwhile, due to $d=2$, we have $H^1(M) \hookrightarrow L^q(M)$, hence we can apply  \cite[Lemma, III. 1.4(d)]{Bolleyer2015} to get
$$
\left\|f(u)\right\|_{H^{s}}\lesssim  \left\|f(u)\right\|_{H^{1, r}} \lesssim\|u\|_{H^1}^{2\sigma+1}, \quad u \in H^1(M) .
$$

\end{proof}

\begin{proposition}
Let $\alpha\in(0,1)$, and let $g:\mathbb C\to\mathbb C$ be
globally $(1-\alpha)$-H\"older continuous with $g(0)=0$.
Let $1<r\leq2$ and $\nu\in(0,1-\alpha)$. Then
\begin{align}\label{eq-est-603-1}
\|g(u)\|_{H^{1-\alpha-\nu,r}(M)}
\leq C_\nu\|u\|_{H^1(M)}^{1-\alpha},
\qquad u\in H^1(M),
\end{align}
where $C_\nu$ depends only on $M$, $\alpha$, $r$, $\nu$,
and the global H\"older constant of $g$.
\end{proposition}

\begin{proof}
Set $s=1-\alpha-\nu$. We first prove the estimate for $r=2$.
Let $d_g(x,y)$ be the geodesic distance on $M$.
By the H\"older continuity of $g$ and H\"older's inequality with exponents $1/(1-\alpha)$ and $1/\alpha$, we have
\begin{align}\label{eq-603-1}
[g(u)]_{W^{s,2}(M)}^2
&=\iint_{M\times M} \frac{|g(u(x))-g(u(y))|^2}{d_g(x,y)^{d+2s}} \,dx\,\d y\\
&\leq C\iint_{M\times M} \frac{|u(x)-u(y)|^{2(1-\alpha)}}{d_g(x,y)^{d+2s}}\,\dx\,\d y\nonumber\\
&\leq C\Big(\iint_{M\times M} \frac{|u(x)-u(y)|^2}{d_g(x,y)^{d+2-\nu/(1-\alpha)}}\,\dx\,\d y\Big)^{1-\alpha}\Big(\iint_{M\times M} d_g(x,y)^{-d+\nu/\alpha}\,\dx\,\d y\Big)^\alpha.\nonumber
\end{align}
Since $M$ is compact and $\nu/\alpha>0$,
\begin{align*}
    \iint_{M\times M}d_g(x,y)^{-d+\nu/\alpha}\,\dx\,\d y
\leq C\Big(1+\int_0^1\rho^{\nu/\alpha-1}\,\d\rho\Big)<\infty.
\end{align*}
Moreover, $0<1-\nu/(2(1-\alpha))<1$, so
\[
H^1(M)\hookrightarrow W^{1-\nu/(2(1-\alpha)),2}(M).
\]
Consequently, \eqref{eq-603-1} gives
\begin{align}\label{eq-603-2}
[g(u)]_{W^{s,2}(M)}
\leq C_\nu\|u\|_{H^1(M)}^{1-\alpha}.
\end{align}
Since $g(0)=0$, H\"older's inequality also yields
\begin{align}\label{eq-603-3}
\|g(u)\|_{L^2(M)}^2
&\leq C\int_M|u|^{2(1-\alpha)}\,\dx \leq C\operatorname{vol}(M)^\alpha\|u\|_{L^2(M)}^{2(1-\alpha)}.
\end{align}
Combining \eqref{eq-603-2} and \eqref{eq-603-3}, and using $H^s(M)=W^{s,2}(M)$ with equivalent norms, proves
\eqref{eq-est-603-1} for $r=2$.
Finally, the compactness of $M$ gives $H^s(M)\hookrightarrow H^{s,r}(M)$ for $1<r\leq2$, which proves the general case.
\end{proof}

\begin{remark}
If $g_\varepsilon(0)=0$ and the H\"older constants of $g_\varepsilon$ are bounded independently of $\varepsilon$, the same proof yields
\[
 \|g_\varepsilon(u)\|_{H^{1-\alpha-\nu,r}(M)} \le C_\nu\|u\|_{H^1(M)}^{1-\alpha},
\]
with $C_\nu$ independent of $\varepsilon$.

\end{remark}

The homogeneous Strichartz estimate below is due to Burq, G\'erard, and Tzvetkov \cite[Theorem 1]{BGT04}. See also \cite[Theorem 5]{BGT03}. The deterministic inhomogeneous
Strichartz inequalities and the stochastic Strichartz estimates were established by Brze{\'z}niak and Millet \cite{BM14}. The time dependence of the homogeneous estimate can be made explicit as follows. For an admissible pair $(q,p)$ with $p,q<\infty$, the estimate in \cite[Theorem 1]{BGT04} with $I=[0,1]$, time translation, and unitarity on $H^{1/q}(M)$ give
\begin{align*}
\|e^{\mathrm it\Delta}x\|_{L^q(0,T;L^p(M))}^q&\leq\sum_{j=0}^{\lceil T\rceil-1} \|e^{\mathrm it\Delta}x\|_{L^q(j,j+1;L^p(M))}^q
\leq C^q\lceil T\rceil\|x\|_{H^{1/q}(M)}^q.
\end{align*}
Taking $q$th roots and using $\lceil T\rceil^{1/q}\leq1+T^{1/q}$ gives
\[
\|e^{\mathrm it\Delta}x\|_{L^q(0,T;L^p(M))}
\leq C(1+T^{1/q})\|x\|_{H^{1/q}(M)},
\]
with $C$ independent of $T$. Commuting
$(I-\Delta)^{(s-1/q)/2}$ with the group gives the same
time dependence in \eqref{de-SE-eq1}.
The case $(q,p)=(\infty,2)$ follows directly from unitarity.

\begin{lemma}\label{lem-Str-est}
Let $(q,p)$ be an admissible pair with $p<\infty$, and let
$s\in(1/q,1]$. We have the deterministic homogeneous Strichartz estimate
\begin{align}
&\|e^{\i\cdot\Delta}x\|_{L^q(0,T;L^p(M))}
\leq C(1+T^{1/q})\|x\|_{H^{1/q}(M)},
\label{de-SE-eq-601-1}\\
&\|e^{\i\cdot\Delta}x\|_{L^q(0,T;H^{s-1/q,p}(M))}
\leq C(1+T^{1/q})\|x\|_{H^s(M)}.
\label{de-SE-eq1}
\end{align}
For $f\in L^1(0,T;H^s(M))$, we have the following inhomogeneous Strichartz inequalities
\begin{align}
&\Big\|\int_0^\cdot e^{\i(\cdot-\tau)\Delta}f(\tau)\,d\tau\Big\|
_{L^q(0,T;H^{s-1/q,p}(M))}
\leq C(1+T^{1/q})\|f\|_{L^1(0,T;H^s(M))},
\label{de-SE-eq2}\\
&\Big\|\int_0^\cdot e^{\i(\cdot-\tau)\Delta}f(\tau)\,d\tau\Big\|
_{C([0,T];H^s(M))}
\leq\|f\|_{L^1(0,T;H^s(M))}.
\label{de-SE-eq3}
\end{align}
For the stochastic estimates, let $2\leq q\leq r<\infty$,
let $K$ be a separable real Hilbert space, and let $W$ here
denote a cylindrical Wiener process on $K$. For every progressively measurable process
$B\in L^r(\Omega;L^2(0,T;\operatorname{HS}(K,H^s(M))))$,
    \begingroup\small
\begin{align}
&\Big\|\int_0^\cdot e^{\i(\cdot-\tau)\Delta}B(\tau)\,dW(\tau)\Big\|
_{L^r(\Omega;L^q(0,T;H^{s-1/q,p}(M)))}
\leq C_{r,q}(1+T^{1/q})
\|B\|_{L^r(\Omega;L^2(0,T;\operatorname{HS}(K,H^s(M))))},
\label{SSE-eq1}\\
&\Big\|\int_0^\cdot e^{\i(\cdot-\tau)\Delta}B(\tau)\,dW(\tau)\Big\|
_{L^r(\Omega;C([0,T];H^s(M)))}
\leq C_r\|B\|_{L^r(\Omega;L^2(0,T;\operatorname{HS}(K,H^s(M))))}.
\label{SSE-eq2}
\end{align}
\endgroup
All  constants are independent of $T$.
\end{lemma}

By rewriting equation \eqref{app-main-Eq-1} in its mild form, the subsequent proposition deduces additional regularity properties for the corresponding solutions.

\begin{proposition}\label{prop-mild-sol} Let $d=2$, $\alpha\in(0,1)$ and $\nu \in(0,1-\alpha)$. Suppose that Assumptions \ref{ass-noise}, \ref{assum-main-b} and \ref{assu-sigma2} hold.
Assume that   $\max\{2, \frac{1}{1-\alpha-\nu}\}<q<\infty$ and $(q,p)$ is an admissible pair.

Let $u_\varepsilon$ be the martingale solution constructed in Theorem~\ref{TH-existence}. Let $r\geq 1$.
Then there exists a constant $C>0$, independent of
$\vep\in(0,1)$, such that
\begin{align}\label{reg-u-var}
&\|u_\vep\|_{L^r(\tilde{\Omega};
L^\infty(0,T;H^{1-\alpha-\nu}(M)))}+
\|u_\vep\|_{L^r(\tilde{\Omega};
L^q(0,T;H^{1-\alpha-\nu-\frac1q,p}(M)))}
\leq C.
\end{align} 
Moreover, 
$\tilde{\mathbb P}$-almost surely, the following identity holds  in $H^{1-\alpha-\nu}(M)$ simultaneously for all $t\in[0,T]$:
\begin{align}\label{mild-form}
u_\vep (t)=& e^{\i\Delta t}u_0-\int_0^te^{(t-\tau)\i\Delta}\i\lambda f_1(u_\vep(\tau)) \d \tau-\int_0^te^{(t-\tau)\i\Delta}a f_2(u_\vep(\tau)) \d \tau -\int_0^te^{(t-\tau)\i\Delta}(\gamma+\i\eta)g_\vep(u_\vep(\tau)) \d \tau\nonumber\\
&- \int_0^t e^{(t-\tau)\i \Delta} \mu u_\vep (\tau) \mathrm{d} \tau-\i\sum_{m=1}^{\infty} \int_0^t e^{(t-\tau) \i \Delta} e_m u_\vep (\tau) \mathrm{d} \tilde{\beta}_m(\tau).
\end{align}

\end{proposition}

\begin{proof}
 It is known that the operator $\i \Delta$ is $m$-dissipative on $H^{-1}(M)$ with dense domain $H^1(M)$ and generates a strongly continuous group of isometries $\left(e^{\i t \Delta}\right)_{t \in \mathbb{R}}$. This group can be extended to a strongly continuous group of isometries on $H^{-3}(M)$,  denoted by the same notation.  Its generator on $H^{-3}(M)$ is $\i\Delta$ with domain $H^{-1}(M)$.

 For each fixed $t\in[0,T]$, define $\Phi\in C^{1,2}([0,t]\times H^{-1}(M);H^{-3}(M))$ by
\begin{align*}
   \Phi(s,x):=e^{\i(t-s)\Delta}x,
\qquad s\in[0,t],\quad x\in H^{-1}(M).
\end{align*}
Applying It\^o's formula to the function $\Phi$ and the process $u_\vep$ on $[0,t]$
therefore gives \eqref{mild-form}  in $H^{-3}(M)$,
$\tilde{\mathbb P}$-almost surely   for all $t\in[0,T]$.

We first establish \eqref{reg-u-var} for
$r\geq\max\{q,2\}$. The result for  $1\leq r<\max\{q,2\}$ then follows from Jensen's inequality.
By \eqref{de-SE-eq-601-1} and \eqref{de-SE-eq1}, we find
\begin{align*}
&\|e^{\i\cdot\Delta}u_0\|_{L^q(0,T;H^{1-\alpha-\nu-1/q,p}(M))}
\lesssim (1+T^{1/q})\|u_0\|_{H^1(M)},\\
&\|e^{\i\cdot\Delta}u_0\|_{C([0,T];H^{1-\alpha-\nu}(M))}
\leq\|u_0\|_{H^1(M)}.
\end{align*}
Note that $g_\vep$ is globally H\"older continuous with exponent $1-\alpha$, uniformly in $\vep$, see Lemma \ref{Lemma-est-f-vep-1}.  By applying \eqref{de-SE-eq2} and  \eqref{eq-est-603-1}, we obtain
\begin{align*}
\Big\|\int_0^{\cdot} e^{\mathrm{i}(\cdot-\tau) \Delta} g_\vep(u_\vep(\tau)) \mathrm{d} \tau\Big\|_{L^r(\tilde{\Omega}, L^q(0, T ; H^{1-\alpha-\nu-\frac{1}{q}, p}(M)))}
&\lesssim (1+T
^{\frac1q})\|g_\vep(u_\vep)\|_{L^r(\tilde{\Omega},L^{1}(0, T ; H^{1-\alpha-\nu}(M)))}\\
&\lesssim (1+T
^{\frac1q})  \Big( \tilde{\E} \Big( \int_0^T\|u_\vep(s)\|_{H^1}^{1-\alpha} \d s\Big)^{r}\Big)^{\frac1r},\\
&\leq C_{r,q,T},
\end{align*}
where we used \eqref{mso-H-1-eq} again in the last step.

An application of \eqref{de-SE-eq3}, \eqref{eq-est-603-1} and \eqref{mso-H-1-eq} yields
\begin{align*}
    \Big\|\int_0^{\cdot} e^{\mathrm{i}(\cdot-\tau) \Delta} g_\vep(u_\vep(\tau)) \mathrm{d} \tau\Big\|_{L^r(\tilde{\Omega},L^{\infty}(0, T ; H^{1-\alpha-\nu}(M)))} &\lesssim \|g_\vep(u_\vep(\cdot)) \|_{L^r(\tilde{\Omega},L^1(0, T ; H^{1-\alpha-\nu}(M)))}\\
    &\leq C_{r,T}.
\end{align*}
Moreover, by Lemma \ref{lem-est-f-1} and \eqref{de-SE-eq2}--\eqref{de-SE-eq3},
\begin{align*}
\Big\|\i\lambda\int_0^{\cdot} e^{(\cdot-\tau) \i \Delta } f_1(u_\vep(\tau) )\mathrm{d} \tau \Big\|_{L^r(\tilde{\Omega}, L^q(0, T ; H^{1-\alpha-\nu-\frac{1}{q}, p}(M)))}
&\lesssim (1+T
^{\frac1q}) \|f_1(u_\vep)\|_{L^r(\tilde{\Omega},L^1(0, T ; H^{1-\alpha-\nu}(M)))} \\
&\lesssim (1+T
^{\frac1q}) \Big( \tilde{\E} \Big( \int_0^T \|u_\vep(s)\|_{H^{1}(M)}^{2\sigma_1+1} \d s\Big)^r \Big)^{\frac1{r}}\\
&\leq C_{\sigma_1,T,r,q} ,
\end{align*}
and
\begin{align*}
    \Big\|\i\lambda \int_0^{\cdot} e^{\mathrm{i}(\cdot-\tau) \Delta} f_1(u_\vep(\tau)) \mathrm{d} \tau\Big\|_{L^r(\tilde{\Omega},L^{\infty}(0, T ; H^{1-\alpha}(M)))} &\lesssim \|f_1(u_\vep(\cdot)) \|_{L^r(\tilde{\Omega},L^1(0, T ; H^{1-\alpha}(M)))}\\
    &\leq C_{r,T},
\end{align*}
where we used \eqref{mso-H-1-eq}.
Similarly, we can deduce that
\begin{align*}
\Big\|a\int_0^{\cdot} e^{(\cdot-\tau) \i \Delta } f_2(u_\vep(\tau) )\mathrm{d} \tau \Big\|_{L^r(\tilde{\Omega}, L^q(0, T ; H^{1-\alpha-\nu-\frac{1}{q}, p}(M)))}
&\lesssim_a (1+T
^{\frac1q}) \|f_2(u_\vep)\|_{L^r(\tilde{\Omega},L^1(0, T ; H^{1-\alpha-\nu}(M)))} \\
&\lesssim (1+T
^{\frac1q}) \Big( \tilde{\E} \Big( \int_0^T \|u_\vep(s)\|_{H^{1}(M)}^{2\sigma_2+1} \d s\Big)^r \Big)^{\frac1{r}}\\
&\leq C_{\sigma_2,r,q,T} ,
\end{align*}
and
\begin{align*}
    \Big\|a \int_0^{\cdot} e^{\mathrm{i}(\cdot-\tau) \Delta} f_2(u_\vep(\tau)) \mathrm{d} \tau\Big\|_{L^r(\tilde{\Omega},L^{\infty}(0, T ; H^{1-\alpha}(M)))} &\lesssim_a \|f_2(u_\vep(\cdot)) \|_{L^r(\tilde{\Omega},L^1(0, T ; H^{1-\alpha}(M)))}\\
    &\leq C_{r,T}.
\end{align*}
Recall that $\mu u =\frac12\sum_{m=1}^{\infty} e_m^2 u$.
Therefore, again by Lemma \ref{lem-Str-est}, we obtain
\begin{align*}
\Big\|\int_0^{\cdot} e^{(\cdot-\tau)\i\Delta } \mu u_\vep(\tau) \mathrm{d} \tau\Big\|_{L^r(\tilde{\Omega}, L^q(0, T ; H^{1-\alpha-\nu-\frac1q, p}(M)))}
& \lesssim (1+T
^{\frac1q})\|\mu u_\vep \|_{L^r(\tilde{\Omega},L^1(0, T ; H^{1-\alpha}(M)))} \\
&\lesssim_{K_e} (1+T
^{\frac1q}) \|u_\vep\|_{L^r(\tilde{\Omega}, L^1(0, T ; H^{1}(M)))} \\
& \leq C_{q,r,T},
\end{align*}
and
\begin{align*}
\Big\|\int_0^{\cdot} e^{(\cdot-\tau) \i\Delta } \mu u_\vep(\tau) \mathrm{d} \tau\Big\|_{L^r(\tilde{\Omega}, L^{\infty}(0,T; H^{1-\alpha-\nu}(M)))}&  \lesssim \|\mu u_\vep\|_{L^r(\tilde{\Omega},L^1(0, T ; H^{1-\alpha-\nu}(M)))}\\
&\leq C_{r,T}.
\end{align*}
For the stochastic term, we obtain
\begin{align*}
 \Big\|\i \sum_{m=1}^{\infty} \int_0^{\cdot} e^{(\cdot-\tau) \i \Delta}e_m u_\vep (\tau) \mathrm{d} \tilde{\beta}_m(\tau)\Big\|_{L^r(\tilde{\Omega}, L^q(0, T ; H^{1-\alpha-\nu-\frac1q, p}(M)))} &\lesssim_{K_e,r} (1+T
^{\frac1q})\|u_\vep\|_{L^r\left(\tilde{\Omega}, L^2(0, T ; H^{1-\alpha-\nu}(M))\right)}  \\
&\lesssim (1+T
^{\frac1q})  \Big( \tilde{\E} \Big( \int_0^T \|u_\vep(s)\|_{H^{1}(M)}^{2} \d s\Big)^{\frac{r}2} \Big)^{\frac1{r}} \\
&\leq C_{r,T},
\end{align*}
and
\begin{align*}
\Big\|\i \sum_{m=1}^{\infty} \int_0^t e^{(t-\tau) \i \Delta}e_m u_\vep (\tau) \mathrm{d} \tilde{\beta}_m(\tau)\Big\|_{L^r(\tilde{\Omega}, L^{\infty}(0, T ; H^{1-\alpha-\nu}(M)))}
&  \lesssim_r \|u_\vep\|_{L^r\left(\tilde{\Omega}, L^2(0, T ; H^{1-\alpha-\nu}(M))\right)}\\
&\leq C_{r,T}.
\end{align*}
Hence, all terms on the right-hand side of   \eqref{mild-form}   have continuous paths in $H^{1-\alpha-\nu}(M)$. Since this identity already holds in $H^{-3}(M)$, it follows that $u_\vep$ has continuous paths in $H^{1-\alpha-\nu}(M)$ and that the  mild Eq. \eqref{mild-form}
 holds in $H^{1-\alpha-\nu}(M)$,  for all $t\in[0,T]$, $\tilde{\mathbb P}$-almost surely, and the preceding uniform estimates yield \eqref{reg-u-var}.

\end{proof}

\begin{proposition}\label{prop-L-infty-est}
      Let $M$ be a compact $d$-dimensional Riemannian manifold, $d=1,2$, $\alpha\in(0,1)$ and $u(0)\in H^1(M)$.  When $d=2$, assume further that $\alpha\in(0,\frac12)$ when $\sigma_1\in(0,1]$ and $\alpha\in(0,\frac1{2\sigma_1})$ when $\sigma_1\in(1,\infty)$.   Suppose that Assumptions \ref{ass-noise}, \ref{assum-main-b} and \ref{assu-sigma2} hold.   Then there exists a constant $C'_{\sigma_1,T}.$ independent of $\vep$ such that
    we have
\begin{align}\label{est-L-infty-mani}
    \tilde{\E}  \int_0^T\|u_\vep(t)\|^{2\sigma_1}_{L^{\infty}(M)}\d t\leq C'_{\sigma_1,T}.
\end{align}

\end{proposition}

\begin{proof}
      When $d=1$, since  $H^1(M)\hookrightarrow L^\infty(M)$ and \eqref{mso-H-1-eq} gives all finite moments of $\|u_\vep\|_{L^\infty(0,T;H^1(M))}$ , \eqref{est-L-infty-mani} follows immediately.

     Now we consider $d=2$.  First we deal with $\sigma_1\in (0,1]$. Take $\nu>0$ small enough such that $0<\alpha+\nu<\frac12$ and  an admissible pair $(q,p)$ such that $\max\{2,\frac{1}{1-\alpha-\nu}\}< q<\frac1{\nu+\alpha}$ and $ p=\frac{2q}{q-2}$. Then we have
     $$ 1-\alpha-\nu-\frac1q>\frac2p.$$
This allows us to apply  Proposition \ref{lem-Sob-embedding} (i) to yield $H^{1-\alpha-\nu-\frac1q, p}(M) \hookrightarrow L^{\infty}(M)$.  Hence by the H\"older inequality and Proposition \ref{prop-mild-sol}, we infer
\begin{align}\label{eq-620-2}
\tilde\E \int_0^t  \|u_{\varepsilon}(s)\|^{2\sigma_1}_{L^{\infty}(M)}\d s \lesssim_T \tilde{\E}\| u_{\varepsilon}\|^{2\sigma_1}_{L^q(0,T;H^{1-\alpha-\nu-\frac1q,p}(M))}\leq C_{\sigma_1,T}<\infty.
\end{align}
Let $\sigma_1\in (1,\infty)$. Since $\alpha<\frac1{2\sigma_1}$, choose $\nu>0$ small enough such that  $0<\alpha+\nu<\frac1{2\sigma_1}$.
Let $q=2\sigma_1$ and $p=\frac{2q}{q-2}=\frac{2\sigma_1}{\sigma_1-1}$. Then $1-\alpha-\nu-\frac1q$ and $p$ satisfies
$$ 1-\alpha-\nu-\frac1q>\frac2p,$$
which yields again the embedding $H^{1-\alpha-\nu-\frac1q, p}(M) \hookrightarrow L^{\infty}(M)$. Hence, we find
\begin{align}\label{eq-915-2}
\tilde\E \int_0^t  \|u_{\varepsilon}(s)\|^{2\sigma_1}_{L^{\infty}(M)} \d s \lesssim \tilde{\E}\| u_{\varepsilon}\|^{q}_{L^q(0,T;H^{1-\alpha-\nu-\frac1q,p}(M))}<\infty.
\end{align}

\end{proof}

\begin{corollary}\label{cor-L-infty-sol}
Under the assumptions of Proposition~\ref{prop-L-infty-est}, let $u$ be any solution of \eqref{eqn-Ito} in the sense of Definition~\ref{defi-solu-weak}. Then, for every $T>0$
on which the solution is defined,
\begin{equation}\label{est-L-infty-sol}
\int_0^T\|u(t)\|_{L^\infty(M)}^{2\sigma_1}\,\d t<\infty
\quad\text{almost surely}.
\end{equation}
The same conclusion holds for any solution of \eqref{app-main-Eq-1} in the analogous solution class, for each fixed $0<\vep<1$.
\end{corollary}
 \begin{proof}
For $d=1$, \eqref{est-L-infty-sol} follows from $H^1(M)\hookrightarrow L^\infty(M)$ and the path regularity $u\in C_w([0,T];H^1(M))$ required by Definition~\ref{defi-solu-weak}, which implies $\sup_{t\in[0,T]}\|u(t)\|_{H^1(M)}<\infty$
almost surely.

For $d=2$, the assumptions $\alpha\in(0,1/2)$ when $0<\sigma_1\leq1$ and $\alpha\in(0,1/(2\sigma_1))$ when $\sigma_1>1$  allow us to choose $\nu>0$ such that $ \alpha+\nu<\min\big\{\frac12,\frac1{2\sigma_1}\big\}$.
Choose $\max\{2,2\sigma_1\}<q<\frac1{\alpha+\nu}$, $ p=\frac{2q}{q-2}$.  Then $(q,p)$ is admissible and $1-\alpha-\nu>1/q$.

By Definition~{\ref{defi-solu-weak}},
\begin{align*}
\sup_{t\in[0,T]}\|u(t)\|_{H^1(M)}<\infty \quad\mathbb P\text{-almost surely}.
\end{align*}

Following  the argument based on the It\^o lemma  at the beginning of the proof of Proposition~{\ref{prop-mild-sol}}, we obtain the mild formulation \eqref{mild-form} for $u$ in $H^{-3}(M)$, $\mathbb P$-almost surely for all $t\in[0,T]$
\begin{align}\label{eq-mild-form-u}
u(t)={}&e^{\i t\Delta}u_0-\int_0^t e^{\i(t-s)\Delta}\big[\i\lambda f_1(u(s))+af_2(u(s))\nonumber+(\gamma+\i\eta)g(u(s))+\mu u(s)\big]\,\d s\\
&\qquad-\i\sum_{m=1}^{\infty}\int_0^te^{\i(t-s)\Delta}e_mu(s)\,\d\beta_m(s).
\end{align}

We next estimate all terms on the right-hand side of \eqref{eq-mild-form-u} separately.
By Lemma~{\ref{lem-est-f-1}}, {\eqref{eq-est-603-1}}, and Assumption~{\ref{ass-noise}},
\begin{align*}
\|f_j(u(s))\|_{H^{1-\alpha-\nu}} &\lesssim \|u(s)\|_{H^1}^{2\sigma_j+1},\qquad j=1,2,\\
\|g(u(s))\|_{H^{1-\alpha-\nu}}&\lesssim_{\nu} \|u(s)\|_{H^1}^{1-\alpha},\\
\|\mu u(s)\|_{H^{1-\alpha-\nu}}&\lesssim_{K_e} \|u(s)\|_{H^1}.
\end{align*}
For $\sigma_2=0$, the first estimate follows directly from $f_2(u)=u$. Since the paths of $u$ are bounded in $H^1(M)$ on $[0,T]$, these estimates imply
\begin{align*}
f_1(u),\,f_2(u),\,g(u),\,\mu u \in L^1(0,T;H^{1-\alpha-\nu}(M)) \quad\mathbb P\text{-almost surely}.
\end{align*}
Since $u_0\in H^1(M)$,  {\eqref{de-SE-eq1}} and {\eqref{de-SE-eq2}} show that the the first term and all deterministic convolution terms on the right-hand side of \eqref{eq-mild-form-u}  belong to $L^q(0,T;H^{1-\alpha-\nu-1/q,p}(M))$ almost surely.

We next estimate the stochastic convolution in \eqref{eq-mild-form-u}. Since \eqref{SSE-eq1} requires a probability exponent at least as large as $q>2$, we localize the stochastic integrand to obtain the required moment bound.

For $K\in\mathbb N$, define
\begin{align}
\tau_K:= \inf\Big\{t\in[0,T]: \int_0^t\|u(s)\|_{H^1}^2\,\d s\geq K\Big\}\wedge T.
\end{align}
Note that $\tau_K$ is a stopping time and $\int_0^{\tau_K}\|u(s)\|_{H^1}^2\,ds\leq K$, $\P$-a.s. By Assumption~\ref{ass-noise},
\begin{align}
\sum_{m=1}^{\infty}\|e_mu(s)\|_{H^{1-\alpha-\nu}}^2
&\lesssim \sum_{m=1}^{\infty}\|e_mu(s)\|_{H^1}^2
\lesssim \sum_{m=1}^{\infty}
\left(\|e_m\|_{L^\infty}^2+
\|\nabla e_m\|_{L^\infty}^2\right)\|u(s)\|_{H^1}^2
\lesssim_{K_e}\|u(s)\|_{H^1}^2.
\end{align}
Consequently,
\begin{align}
\mathbb E\Big( \int_0^T\sum_{m=1}^{\infty} \|\mathbf1_{[0,\tau_K]}(s)e_mu(s)\|_{H^{1-\alpha-\nu}}^2 \,\d s\Big)^{q/2}
\lesssim (K_eK)^{q/2}<\infty.
\end{align}
Applying \eqref{SSE-eq1}, we obtain
\begin{align}
&\mathbb E\Big\|\sum_{m=1}^{\infty}\int_0^\cdot e^{\i(\cdot-s)\Delta}
\mathbf1_{[0,\tau_K]}(s)e_mu(s)\,\d\beta_m(s)
\Big\|_{L^q(0,T;H^{1-\alpha-\nu-1/q,p}(M))}^{q}\nonumber\\
&\qquad\lesssim_{q,T}\mathbb E\Big( \int_0^{\tau_K}\sum_{m=1}^{\infty}
\|e_mu(s)\|_{H^{1-\alpha-\nu}}^2\,\d s \Big)^{q/2}\lesssim (K_eK)^{q/2}<\infty.
\end{align}
Hence the localized stochastic convolution belongs to $L^q(0,T;H^{1-\alpha-\nu-1/q,p}(M))$ almost surely. To remove the localization, observe that
\begin{align}\label{eq-stopped-convolution}
&\sum_{m=1}^{\infty}\int_0^t e^{\i(t-s)\Delta}\mathbf1_{[0,\tau_K]}(s)
e_mu(s)\,\d\beta_m(s)= e^{\i t\Delta}\sum_{m=1}^{\infty} \int_0^{t\wedge\tau_K}e^{-\i s\Delta}e_mu(s)\,\d\beta_m(s).
\end{align}
By the stopping property of stochastic integrals,
this agrees with the stochastic convolution in
\eqref{eq-mild-form-u} for all $t\leq\tau_K$,
almost surely.
Since $\int_0^T\|u(s)\|_{H^1}^2\,\ds<\infty$ almost surely,
\begin{align}
1= \P\Big( \int_0^T\|u(s)\|_{H^1}^2\,\ds<\infty  \Big)\leq \P\Big(\bigcup_{K\in\mathbb N}\{\tau_K=T\}\Big)=1.
\end{align}
Since $K\in\mathbb N$, we may choose a full probability event on which, for every $K$, the stochastic convolution on the left-hand side of \eqref{eq-stopped-convolution}
belongs to $L^q(0,T;H^{1-\alpha-\nu-1/q,p}(M))$
and \eqref{eq-stopped-convolution} holds for all $t\in[0,T]$. Together with the deterministic estimates, \eqref{eq-mild-form-u} therefore yields
\begin{align}
u\in L^q(0,T;H^{1-\alpha-\nu-1/q,p}(M)) \quad\mathbb P\text{-almost surely}.
\end{align}
Finally, since $1-\alpha-\nu-\frac1q-\frac2p =\frac1q-\alpha-\nu>0$, Sobolev embedding gives
\begin{align}
H^{1-\alpha-\nu-1/q,p}(M)\hookrightarrow L^\infty(M).
\end{align}
Since $q>2\sigma_1$, H\"older's inequality implies
\begin{align}
\int_0^T\|u(t)\|_{L^\infty(M)}^{2\sigma_1}\,dt
&\leq T^{1-2\sigma_1/q}
\|u\|_{L^q(0,T;L^\infty(M))}^{2\sigma_1}\lesssim T^{1-2\sigma_1/q}
\|u\|_{L^q(0,T;H^{1-\alpha-\nu-1/q,p}(M))}^{2\sigma_1}
<\infty
\end{align}
almost surely, proving \eqref{est-L-infty-sol}.

For the regularized equation \eqref{app-main-Eq-1}, Lemma~\ref{Lemma-est-f-vep-1} gives a global $(1-\alpha)$-H\"older bound for $g_\vep$ with a constant independent of $\vep$. Since $g_\vep(0)=0$, \eqref{eq-est-603-1} also applies to $g_\vep$.
Repeating the preceding estimates with $g_\vep$ in place of $g$ proves the same conclusion for solutions of \eqref{app-main-Eq-1}.

\end{proof}

Then we obtain the following pathwise uniqueness result.
\begin{theorem}  Let $M$ be a compact $d$-dimensional Riemannian manifold, $d=1,2$ and $u(0)\in H^1(M)$. Suppose that  Assumptions \ref{ass-noise}, \ref{assum-main-b} and \ref{assu-sigma2}  hold.  When $d=2$, assume further that $\alpha\in(0,\frac12)$ when $\sigma_1\in(0,1]$ and $\alpha\in(0,\frac1{2\sigma_1})$ when $\sigma_1\in(1,\infty)$.
    Then, the pathwise uniqueness holds for equation \eqref{app-main-Eq-1}, i.e. given any $T>0$, if $(\tilde{\Omega}, \tilde{\mathscr{F}}, \tilde{\mathbb{P}}, \tilde{W}, \tilde{\mathbb{F}}, u_i)$, $i=1,2$ are two martingale solutions to \eqref{app-main-Eq-1} on the time interval $[0, T]$,  with the same initial data $u(0)$ in $H^1$, then
$$
\tilde{\mathbb{P}}\left(u_2(t)=u_1(t), \quad \forall t \in[0, T]\right)=1 .
$$
\end{theorem}

\begin{proof}
Let $(\tilde{\Omega}, \tilde{\mathscr{F}}, \tilde{\mathbb{P}}, \tilde{W}, \tilde{\mathbb{F}}, u_i)$, $i=1,2$ be two martingale solutions to \eqref{app-main-Eq-1} with the same initial data $u_0$  and the same driving Brownian motions, in the solution class specified above. Take $w:=u_1-u_2$. Applying the It\^o lemma, we  obtain for all $t\in[0,T]$, $\tilde{\P}$-a.s.
\begin{align*}
 \frac12 \left\| w(t)\right\|_{H}^2  =&-\int_0^t  \Re\big( w(s) , \i\lambda( f_1(u_1(s)) -f_1(u_2(s) ))\big)_{H} \d s-a\int_0^t  \Re\big( w(s) , f_2(u_1(s)) -f_2(u_2(s) )\big)_{H} \d s\\
 &-\int_0^t  \Re\big( w(s) , (\gamma+\i\eta)( g_\vep(u_1(s)) -g_\vep(u_2(s) ))\big)_{H} \d s.
\end{align*}
We note that this formal application of the  It\^o lemma can be made rigorous via a standard Yosida approximation.
Observe that for all $u_1, u_2 \in \mathbb{C}$:
$$\operatorname{Re} \Big( (u_1 - u_2) \overline{(|u_1|^{2\sigma} u_1 - |u_2|^{2\sigma} u_2)} \Big) \ge 0.$$
Hence
\begin{align*}
    -a\int_0^t  \Re\big( w(s) , f_2(u_1(s)) -f_2(u_2(s) )\big)_{H} \d s\leq 0.
\end{align*}
Also, by \eqref{eq-314}, we have
\begin{align*}
-\int_0^t  \Re\big( w(s) , (\gamma+\i\eta)( g_\vep(u_1(s)) -g_\vep(u_2(s) ))\big)_{H} \d s\leq 0.
\end{align*}
    By using the inequality
    \begin{align}\label{eq-f1-pointwise-difference}
        |f_1(u_1(s)) -f_1(u_2(s) ) |\lesssim (|u_1(s)|^{2\sigma_1} +|u_2(s)|^{2\sigma_1})|u_1(s)-u_2(s)|,
    \end{align}
    we find
\begin{align*}
 \frac12 \left\| w(t)\right\|_{H}^2  \lesssim &\int_0^t  \|  w(s)\|_{H}^2\Big( \|u_1(s)\|_{L^\infty(M)}^{2\sigma_1} +\|u_2(s)\|_{L^\infty(M)}^{2\sigma_1}   \Big)  \d s.
\end{align*}
In view of  Corollary~\ref{cor-L-infty-sol}, Gronwall's lemma  shows
\begin{align*}
    u_2(t)=u_1(t), \text{a.s. in } L^2(M),\quad \forall t \in[0, T].
\end{align*}
Since both processes $u_1$ and $u_2$  are $H$-valued continuous, we deduce that
$$
\tilde{\mathbb{P}}\left(u_1(t)=u_2(t) \text { for all } t \in[0, T]\right)=1
$$
and this concludes the proof.
    \end{proof}

    Combining the uniqueness result above with the existence results \ref{TH-existence}, the Yamada--Watanabe theorem (see e.g. \cite{Kun-13}) yields the existence of a probabilistically strong solution.

\begin{corollary}\label{coro-strong-sol}
     Let $M$ be a compact $d$-dimensional Riemannian manifold, $d=1,2$ and $u(0)\in H^1(M)$. Suppose that  Assumptions \ref{ass-noise}, \ref{assum-main-b} and \ref{assu-sigma2}  hold.  When $d=2$, assume further that $\alpha\in(0,\frac12)$ when $\sigma_1\in(0,1]$ and $\alpha\in(0,\frac1{2\sigma_1})$ when $\sigma_1\in(1,\infty)$.
     Then, for each $0<\varepsilon<1$, equation
\eqref{app-main-Eq-1} admits a unique stochastically strong and
analytically weak solution $u_\varepsilon$ with initial value $u_0$.
For every $T>0$, we have
$u_\varepsilon\in C_w([0,T];H^1(M))$ almost surely, and
for every $r\in[1,\infty)$,
\begin{align}\label{eq-720-1}
\sup_{0<\varepsilon<1}\mathbb E\sup_{t\in[0,T]}
\|u_\varepsilon(t)\|_{H^1(M)}^r\leq C_{r,T},
\end{align}
where $C_{r,T}$ is independent of $\varepsilon$. Moreover,
\begin{align}\label{eq-mass-dec}
\sup_{t\in[0,T]}\|u_\varepsilon(t)\|_H
\leq\|u_0\|_H\quad\mathbb P\text{-almost surely}.
\end{align}
\end{corollary}

\subsection{Exponential decay}
This subsection is devoted to improving the previously established $T$-dependent bounds by making their  dependence on $T$ explicit. More precisely, we  establish the exponential decay of $\E\|u_\vep(t)\|_{H^1}^2$ for all $t\geq0$ and  obtain bounds on  the higher  moments $\E\sup_{t\in[0,T]}\|u_\vep(t)\|_{H^1}^r$ with explicit polynomial growth in $T$. 

\begin{lemma}
Let $M$ be a compact $d$-dimensional Riemannian manifold, $d=1,2$ and $u(0)\in H^1(M)$. Suppose that Assumptions \ref{ass-noise}, \ref{assum-main-b} and \ref{assu-sigma2}  hold. Let $u_\varepsilon$ be the martingale solution constructed
in Theorem~\ref{TH-existence}, and write $\mathbb E$ for
expectation on its stochastic basis.  There exist constants $\kappa>0$ and $C_1<\infty$, independent of $t\geq0$ and $0<\varepsilon<1$, such that
\begin{align}\label{expo-decay-H1}
        \E \|\nabla u_{\varepsilon}(t)\|_{H}^{2}\leq C_1 e^{-\kappa t}.
    \end{align}
Moreover, for every $r\geq1$ , there exists  $C_2<\infty$,  independent of $\varepsilon$  and $T$,  such that
    \begin{align}\label{uni-est-1}
        \E \sup_{t\in[0,T]}\|\nabla u_{\varepsilon}(t)\|_{H}^{2r}\leq C_2(1+ T^{r}).
    \end{align}
The constants may depend on  $\alpha,a,\eta,\gamma,\sigma_1,\sigma_2$, $K_e$, $M$ and $\|u_0\|_{H^1}$  but are independent of $\varepsilon$.  The constant $C_2$ may also depend on $r$.

 \end{lemma}

\begin{proof}
We define the functional $F_0(u)$ as:
$$F_0(u) := K\|u\|_H^2 + \frac{1}{2}\|\nabla u\|_H^2 + \frac{\lambda}{2\sigma_1+2}\|u\|_{L^{2\sigma_1+2}}^{2\sigma_1+2},$$
where $K$ will be determined later.
Depending on the specific values of $\sigma_1, \sigma_2$, we introduce the following augmented functionals:
\begin{align*}
    F_k(u) &:= F_0(u) + \frac{k}{2\sigma_2+2}\|u\|_{L^{2\sigma_2+2}}^{2\sigma_2+2},\\
    F_G(u) &:= F_0(u) + G \|u\|_H^{n_0},
\end{align*}
The exponent $n_0=2+4\sigma_1/(2-d\sigma_1)$ is used only
in the focusing mass-subcritical cases. The parameters $k$ and $K$ will be specified later. We consider the following four cases.

\textbf{(i)} When $\lambda=1$, $\sigma_1\in(0,\infty)$ and $\sigma_2\geq 0$, we consider the energy functional $F_0(u)$. Applying the It\^o lemma  yields
    \begingroup\small
\begin{align}
        e^{\kappa t}F_0(u_\vep(t))=&F_0(u_0) +\int_0^t \kappa e^{\kappa s} F_0(u_\vep(s))\d s+\int_0^te^{\kappa s} F_0'(u_{\vep}(s))[\i\Delta u_\vep(s)-\i\lambda f_1(u_\vep(s)) -a f_2(u_\vep(s))] \d s\nonumber\\
&+ \int_0^t e^{\kappa s} F_0'(u_{\vep}(s))[- (\gamma+\i\eta)g_{\varepsilon}(u_{\varepsilon}(s))] \d s\nonumber\\
&+\sum_{m=1}^{\infty}\int_0^t e^{\kappa s}  F_0^{\prime}(u_{\vep}(s))\big[-\frac{1}{2} e_m^2 u_{\vep}(s)\big] \d s
+ \int_0^t e^{\kappa s} \frac{1}{2} \sum_{m=1}^{\infty} F_0^{\prime \prime}(u_{\vep}(s))\left[-\i e_m u_{\vep}(s), -\i e_m u_{\vep}(s)\right] \d s\nonumber \\
&+\sum_{m=1}^{\infty}\int_0^t e^{\kappa s} F_0^{\prime}(u_{\vep}(s))[-\i e_m u_\vep(s)] \d {\beta}_m(s).\label{eq-Ito-F0-eps}
    \end{align}
\endgroup

For a fixed $\vep>0$, we only give a brief proof of \eqref{eq-Ito-F0-eps}, as it follows by applying the Yosida approximation $J_\rho = \rho(\rho-\Delta)^{-1}$ and the localization argument similar to that in  the proof of Proposition~\ref{prop-idenentiy-mass}. It suffices to verify the  integrability of the nonlinear terms so that we can pass the limit as $\rho\to \infty$. In dimension two, choose a finite $q>\max\{2,2\sigma_1,2\sigma_2\}$, $p=2q/(q-2)$, and $0<\nu<1/q$. Repeating the argument in the proof of Proposition~\ref{prop-mild-sol} with spatial regularity
$1-\nu$, using $\|g_\vep(v)\|_{H^1}\leq C_\vep\|v\|_{H^1}$ (which follows from Lemma~\ref{Lemma-est-f-vep-1}(ii)) and  \eqref{mso-H-1-eq}, we obtain
$u_\vep\in L^q(0,T;H^{1-\nu-1/q,p}(M))$ almost surely.   
 Since $1-\nu-\frac1q-\frac2p=\frac1q-\nu>0$, the Sobolev embedding $H^{1-\nu-1/q,p}(M)\hookrightarrow L^\infty(M)$ therefore yields \ $u_\vep\in L^q(0,T;L^\infty(M))$ almost surely. For $\sigma_j>0$, the Sobolev chain rule, H\"older's inequality and \eqref{mso-H-1-eq} yield
    \begingroup\small
\begin{align*}
\int_0^T\|f_j(u_\vep(s))\|_{H^1}\,\mathrm ds
&\lesssim
\|u_\vep\|_{L^\infty(0,T;H^1)}
\int_0^T\|u_\vep(s)\|_{L^\infty}^{2\sigma_j}\,
\mathrm ds\lesssim T^{1-2\sigma_j/q}
\|u_\vep\|_{L^\infty(0,T;H^1)}
\|u_\vep\|_{L^q(0,T;L^\infty)}^{2\sigma_j}
<\infty
\end{align*}
\endgroup
almost surely, since $q>2\sigma_j$.
The case $\sigma_j=0$ follows directly from $f_j(u)=u$.
Hence $f_j(u_\vep)\in L^1(0,T;H^1(M))$
almost surely for $j=1,2$.
In dimension one, the same conclusion follows directly from
$H^1(M)\hookrightarrow L^\infty(M)$. Finally, after localization, we pass to the limit as $\rho\to\infty$ in the nonlinear terms $f_j(u_\vep)$. Specifically, the strong convergence $J_\rho \to I$ in $H^1(M)$ ensures the pointwise convergence of the approximated nonlinearities (e.g., $f_j(J_\rho u_\vep) \to f_j(u_\vep)$ and $J_\rho f_j(u_\vep) \to f_j(u_\vep)$ in $H^1(M)$ for a.e. $s\in[0,T]$), while the $L^\infty$-contraction property $\|J_\rho\|_{L^\infty\to L^\infty}\leq 1$ together with the uniform $H^1$-bound \eqref{mso-H-1-eq} and the preceding integrability estimates  allow us to conclude by the Lebesgue DCT.

We now estimate the terms in \eqref{eq-Ito-F0-eps}, with constants independent of $0<\varepsilon<1$. Note that
 \begin{align*}
     F_0'(u)[v] &= 2K ( u, v )_H + ( \nabla u, \nabla v )_H + \big(\lambda f_1(u) ,v\big)_H.
 \end{align*}
 Observe that
\begin{align*}
&\Re( - \Delta u_{\vep}(s), \i  \Delta u_{\vep}(s) )_{H}=0\\
&\Re( \lambda f_1(u_{\vep}(s)), -\i \lambda  f_1(u_{\vep}(s)) )_{H}
=0.\\
&\Re( \lambda f_1(u_{\vep}(s)),  \i  \Delta u_{\vep}(s) )_{H} +\Re\big(-\Delta u_{\vep}(s), -\i \lambda  f_1(u_{\vep}(s)) \big)_{H}\nonumber\\
&=-\lambda
 \Re\big( \nabla f_1(u_{\vep}(s)), \i\nabla u_{\vep}(s) \big)_{H}-\lambda
\Re\big( \nabla u_{\vep}(s),  \i\nabla f_1(u_{\vep}(s)) \big)_{H} =0.
\end{align*}
 It follows that
\begingroup\small
\begin{align}\label{eq-909-8}
    &F_0'(u_{\vep}(s))[\i\Delta u_\vep(s)-\i\lambda f_1(u_\vep(s)) -a f_2(u_\vep(s))]\\
    &=2K ( u_{\vep}(s), \i\Delta u_\vep(s)-\i\lambda f_1(u_\vep(s)) -a f_2(u_\vep(s)) )_H
    + \Big( \nabla u_\vep(s), \nabla\big( \i\Delta u_\vep(s)-\i\lambda f_1(u_\vep(s)) -a f_2(u_\vep(s)) \big) \Big)_H\nonumber\\
    &\quad\quad + \Big(\lambda f_1(u_\vep(s)), \i\Delta u_\vep(s)-\i\lambda f_1(u_\vep(s)) -a f_2(u_\vep(s)) \Big)_H \nonumber\\
    &= \int_M -2Ka |u_\vep(s)|^{2\sigma_2+2}  \d x
    -a \int_M \Big( |u_{\vep}|^{2\sigma_2}|\nabla u_{\vep}|^2 + 2\sigma_2 |u_{\vep}|^{2\sigma_2-2} |\Re(u_{\vep}\overline{\nabla u_{\vep}})|^2 \Big) \d x
      -\lambda a \int_M |u_{\vep} |^{2\sigma_1+2\sigma_2+2} \d x.\nonumber
\end{align}
\endgroup
Meanwhile, we find
\begin{align}\label{eq-909-10}
   & F_0'(u_\vep)[-\frac12 \sum_{m=1}^{\infty}e_m^2 u_\vep]\nonumber\\ &= -\frac12 \sum_{m=1}^{\infty} \Big(\Re \int_M (2K u_\vep+\lambda |u_\vep|^{2\sigma_1}u_\vep )\overline{(  e_m^2 u_\vep)} dx+\Re \int_M \nabla u_\vep \cdot \overline{\nabla( e_m^2 u_\vep)} \d x\Big)\nonumber\\
&= -\frac12\sum_{m=1}^{\infty}  \int_M 2Ke_m^2|u_\vep|^2+ \lambda |u_\vep|^{2\sigma_1+2} e_m^2 +|\nabla u_\vep|^2e_m^2+2e_m\Re(\nabla u_\vep \overline{u_\vep} \cdot \nabla(e_m))   \d x,
\end{align}
and
 \begin{align}\label{eq-909-11}
& \frac{1}{2} \sum_{m=1}^{\infty} F_0^{\prime \prime}(u_\vep)\left[-\i e_m u_\vep, -\i e_m u_\vep\right]\\
    &= \frac{1}{2} \sum_{m=1}^\infty \int_M \Big(2Ke_m^2|u_\vep|^2+  |\nabla(\i e_m u_\vep)|^2 + \lambda |u_\vep|^{2\sigma_1} |\i e_m u_\vep|^2  \Big) \d x\nonumber\\
    &=\frac{1}{2}\sum_{m=1}^\infty \int_M\Big(2Ke_m^2|u_\vep|^2
   +  e_m^2|\nabla u_\vep|^2+2 e_m \operatorname{Re}\left(\overline{u_\vep} \nabla u_\vep \cdot \nabla e_m\right)+|u_\vep|^2\left|\nabla e_m\right|^2+ \lambda |u_\vep|^{2\sigma_1+2} e_m^2  \Big) \d x.\nonumber
\end{align}
In view of \eqref{eq-909-10} and \eqref{eq-909-11}, we infer
\begin{align}\label{eq-909-7}
    & \frac{1}{2} \sum_{m=1}^{\infty} F_0^{\prime \prime}(u_\vep)\left[-\i e_m u_\vep, -\i e_m u_\vep\right]+ F_0^{\prime}(u_\vep)\Big[-\frac{1}{2}\sum_{m=1}^{\infty} e_m^2 u_\vep\Big]
    =\frac{1}{2}  \int_M \sum_{m=1}^\infty |\nabla e_m(x)|^2 |u_\vep|^2 \d x.
\end{align}
  On the other hand, in light of \eqref{eq-sub-inq-826}, the sublinear term can be estimated as follows
\begin{align}\label{eq-831-1}
&\Re\Big(-(\gamma+\i \eta) \int_{M} g_{\varepsilon}(u) \overline{\Delta u} \mathrm{~d} x\Big)\geq \big(\gamma-\frac{|\eta|\alpha}{2\sqrt{1-\alpha}}  \big)(1-\alpha)\int_M \frac{ |\nabla u|^2}{(|u|^2+\vep)^{\frac{\alpha}2}} \mathrm{~d} x.
\end{align}
Thus, we deduce that
\begin{align}\label{eq-909-9}
     & F_0'(u_{\vep}(s))[ -(\gamma+\i\eta)g_{\varepsilon}(u_{\varepsilon}(s))]\nonumber\\
     &=\Re\big(2K u_{\vep}(s) - \Delta u_{\vep}(s)+\lambda f_1(u_{\vep}(s)),  -(\gamma+\i\eta)g_{\varepsilon}(u_{\varepsilon}(s))  \big)_H \nonumber\\
     &\leq -2K\gamma\int_{M} \frac{|u_{\vep}(s)|^2}{(|u_{\vep}(s)|^2+\vep)^{\frac\alpha2}}\d x -\lambda \gamma \int_M \frac{ |u_{\vep}(s)|^{2\sigma_1+2}}{(|u_{\vep}(s)|^2+\vep)^{\frac\alpha2}} \d x\\
     &\quad-\big(\gamma-\frac{|\eta|\alpha}{2\sqrt{1-\alpha}}  \big)(1-\alpha)\int_M \frac{ |\nabla u_\vep(s)|^2}{(|u_\vep(s)|^2+\vep)^{\frac{\alpha}2}} \mathrm{~d} x.\nonumber
\end{align}
Therefore, by using \eqref{eq-909-8}, \eqref{eq-909-7} and \eqref{eq-909-9}, we obtain
   \begin{align}\label{eq-909-12}
        e^{\kappa t}F_0(u_\vep(t))
&\leq F_0(u_0) +\int_0^t \kappa e^{\kappa s} \Big[ K\|u_{\varepsilon}(s)\|_H^2+\frac12\|\nabla u_{\varepsilon}(s)\|_H^2+\frac{1}{2\sigma_1+2}\|u_{\varepsilon}(s)\|_{L^{2\sigma_1+2}}^{2\sigma_1+2}\Big]\d s\nonumber\\
&\quad +\int_0^t e^{\kappa s} \int_M -2Ka |u_\vep(s)|^{2\sigma_2+2}  \d x\, \d s \nonumber\\
   &\quad +\int_0^t e^{\kappa s}\Big[  -a \int_M \Big( |u_{\vep}(s)|^{2\sigma_2}|\nabla u_{\vep}|^2 + 2\sigma_2 |u_{\vep}(s)|^{2\sigma_2-2} |\Re(u_{\vep}(s)\overline{\nabla u_{\vep}(s)})|^2 \Big) \d x \Big]\d s\nonumber\\
     &\quad+\int_0^t e^{\kappa s}\Big[  -\lambda a \int_M |u_{\vep} (s)|^{2\sigma_1+2\sigma_2+2} \d x\Big] \d s\nonumber\\
     &\quad +\int_0^t e^{\kappa s} \Big[-\big(\gamma-\frac{|\eta|\alpha}{2\sqrt{1-\alpha}}  \big)(1-\alpha)\int_M \frac{ |\nabla u_{\vep}(s)|^2}{(|u_{\vep}(s)|^2+\vep)^{\frac{\alpha}2}} \mathrm{~d} x -2K\gamma\int_{M} \frac{|u_{\vep}(s)|^2}{(|u_{\vep}(s)|^2+\vep)^{\frac\alpha2}}\d x \Big]\d s\nonumber\\
       &\quad +\int_0^t e^{\kappa s} \Big[ - \lambda\gamma \int_M \frac{ |u_{\vep}(s)|^{2\sigma_1+2}}{(|u_{\vep}(s)|^2+\vep)^{\frac\alpha2}} \d x \Big]\d s\nonumber\\
     &\quad  +\frac12\sum_{m=1}^{\infty}\int_0^t e^{\kappa s}  \int_M  |\nabla e_m(x)|^2 |u_{\vep}(s)|^2 \dx \d s\nonumber\\
     &\quad -\sum_{m=1}^{\infty}\int_0^t e^{\kappa s}  \text{Im} \int_M (\overline{u_\vep(s)} \nabla u_\vep(s) \cdot \nabla e_m) \d x\, \d {\beta}_m(s).
    \end{align}

Observe that
\begin{align}
  \sum_{m=1}^{\infty}\int_M
|\nabla e_m|^2|u_\varepsilon(s)|^2\,dx
 &\le\sum_{m=1}^{\infty}\|\nabla e_m\|_{L^\infty(M)}^2
                         \|u_\vep(s)\|_{H}^2
 \leq  K_e\|u_\vep(s)\|_H^2.  \label{est-noise-eq1}
\end{align}
     Note that taking
    \begin{align}\label{cho-kappa-delta}
    0<\kappa < \frac12 \min\Big\{ a,  \big(\gamma-\frac{|\eta|\alpha}{2\sqrt{1-\alpha}}   \big)(1-\alpha)2^{-\frac{\alpha}2}\Big\}
    \end{align}
    yields the following estimate  for any $\sigma_2\geq 0$,
    \begin{align}\label{eq-909-13}
    &a\int_M  |u_{\vep}(s)|^{2\sigma_2}|\nabla u_{\vep}|^2 \d x +\big(\gamma-\frac{|\eta|\alpha}{2\sqrt{1-\alpha}}  \big)(1-\alpha)\int_M \frac{ |\nabla u_{\vep}(s)|^2}{(|u_{\vep}(s)|^2+\vep)^{\frac{\alpha}2}} \mathrm{~d} x\nonumber\\
    &\geq a \int_M  |u_{\vep}(s)|^{2\sigma_2}|\nabla u_{\vep}|^2 \d x +\big(\gamma-\frac{|\eta|\alpha}{2\sqrt{1-\alpha}}  \big)(1-\alpha)\int_M \frac{ |\nabla u_{\vep}(s)|^2}{(|u_{\vep}(s)|^2+1)^{\frac{\alpha}2}} \mathrm{~d} x\nonumber\\
    &= \int_M \Big( a|u_{\vep}(s)|^{2\sigma_2}+ \big(\gamma-\frac{|\eta|\alpha}{2\sqrt{1-\alpha}}   \big)(1-\alpha)\frac1{(|u_{\vep}(s)|^2+1)^{\frac{\alpha}2}}  \Big)|\nabla u_{\vep}(s)|^2 \d x\nonumber\\
    &\geq \min\Big\{ a,  \big(\gamma-\frac{|\eta|\alpha}{2\sqrt{1-\alpha}}   \big)(1-\alpha)2^{-\frac{\alpha}2}\Big\}\|\nabla u_\vep(s)\|_H^2\nonumber\\
    &\geq \frac{\kappa}2 \|\nabla u_\vep(s)\|_H^2.
\end{align}
By the above choice of $\kappa$, we have $0<\kappa \leq (2\sigma_1+2) \min\left\{ a, \gamma 2^{-\frac{\alpha}{2}} \right\}$ which ensures that
\begin{align}\label{eq-909-14}
     &a \int_M |u_{\vep} (s)|^{2\sigma_1+2\sigma_2+2} \d x+  \gamma \int_M \frac{ |u_{\vep}(s)|^{2\sigma_1+2}}{(|u_{\vep}(s)|^2+\vep)^{\frac\alpha2}} \d x\nonumber \\
    &\geq  a \int_M |u_{\vep} (s)|^{2\sigma_1+2\sigma_2+2} \d x+  \gamma \int_M \frac{ |u_{\vep}(s)|^{2\sigma_1+2}}{(|u_{\vep}(s)|^2+1)^{\frac\alpha2}} \d x \nonumber\\
     &\geq  a \int_{\{x\in M:|u_\vep(s,x)|\geq1\} } |u_{\vep} (s)|^{2\sigma_1+2} \d x+  \gamma 2^{-\frac{\alpha}2} \int_{\{x\in M:|u_\vep(s,x)|<1\}}  |u_{\vep}(s)|^{2\sigma_1+2} \d x \nonumber\\
    &\geq \kappa \frac{1}{2\sigma_1+2}\|u_{\vep}(s)\|_{L^{2\sigma_1+2}}^{2\sigma_1+2}.
\end{align}
Finally, imposing
\begin{align}\label{cho-K-1}
K \geq  \frac{K_e}{\min\left\{ a, \gamma 2^{-\frac{\alpha}{2}} \right\}}
\end{align}
and substituting \eqref{est-noise-eq1}, we infer
\begin{align}\label{eq-909-15}
&\kappa K\|u_\vep(s)\|_H^2+ \frac12\sum_{m=1}^{\infty}  \int_M  |\nabla e_m(x)|^2 |u_{\vep}(s)|^2 \dx \\
    &\leq (\kappa K+\frac{K_e}2) \|u_\vep(s)\|_H^2\nonumber\\
    &\leq \int_M 2Ka |u_\vep(s)|^{2\sigma_2+2}  \d x+2K\gamma\int_{M} \frac{|u_{\vep}(s)|^2}{(|u_{\vep}(s)|^2+\vep)^{\frac\alpha2}}\d x.\nonumber
\end{align}
Substituting \eqref{eq-909-13}, \eqref{eq-909-14}, and \eqref{eq-909-15} into \eqref{eq-909-12}, we find that the positive drift terms are absorbed by the damping terms, and hence obtain
\begin{align}\label{eq-9-10-est-1}
     e^{\kappa t}F_0(u_\vep(t)) \leq F_0(u_0)-\sum_{m=1}^{\infty}\int_0^t e^{\kappa s}  \text{Im} \int_M (\overline{u_\vep(s)} \nabla u_\vep(s) \cdot \nabla e_m) \d x\, \d {\beta}_m(s).
\end{align}

\noindent
\textbf{(ii)} We consider the focusing case $\lambda=-1$ with $0<\sigma_1<\min\{1,2/d\}$ and $\sigma_2\geq0$, subject to
Assumption \ref{assu-sigma2}. We use the energy functional
\[
F_G(u)
=
K\|u\|_H^2+\frac12\|\nabla u\|_H^2
-\frac{1}{2\sigma_1+2}
 \|u\|_{L^{2\sigma_1+2}(M)}^{2\sigma_1+2}
+G\|u\|_H^{n_0},
\qquad
n_0=2+\frac{4\sigma_1}{2-d\sigma_1}.
\]
The constants $K$ and $G$ will be chosen sufficiently
large below.

 Clearly,
 \begin{align*}
     F_G'(u)[v] &= F_0'(u)[v] + G n_0 \|u\|_H^{n_0-2} ( u, v )_H.
 \end{align*}
 Applying the It\^o lemma  yields
    \begingroup\small
\begin{align}\label{eq-910-5}
        e^{\kappa t}F_G(u_\vep(t))=&F_G(u_0) +\int_0^t  e^{\kappa s} \big(\kappa K\|u_\vep(s)\|_H^2 + \frac{1}{2}\kappa\|\nabla u_\vep(s)\|_H^2 - \frac{\kappa}{2\sigma_1+2}\|u_\vep(s)\|_{L^{2\sigma_1+2}}^{2\sigma_1+2}+\kappa G \|u_\vep(s)\|_H^{n_0} \big)\d s\nonumber\\
        &+\int_0^te^{\kappa s} F_G'(u_{\vep}(s))[\i\Delta u_\vep(s)-\i\lambda f_1(u_\vep(s)) -a f_2(u_\vep(s))] \d s
+ \int_0^t e^{\kappa s} F_G'(u_{\vep}(s))[ -(\gamma+\i\eta)g_{\varepsilon}(u_{\varepsilon}(s))] \d s\nonumber\\
&+\sum_{m=1}^{\infty}\int_0^t e^{\kappa s}  F_G^{\prime}(u_{\vep}(s))\big[-\frac{1}{2} e_m^2 u_{\vep}(s)\big] \d s
+ \int_0^t e^{\kappa s} \frac{1}{2} \sum_{m=1}^{\infty} F_G^{\prime \prime}(u_{\vep}(s))\left[-\i e_m u_{\vep}(s), -\i e_m u_{\vep}(s)\right] \d s \nonumber\\
&+\sum_{m=1}^{\infty}\int_0^t e^{\kappa s} F_G^{\prime}(u_{\vep}(s))[-\i e_m u_\vep(s)] \d {\beta}_m(s).
    \end{align}
\endgroup

Let us first observe that
\begingroup\small
\begin{align}\label{eq-909-18}
    &F_G'(u_{\vep}(s))[\i\Delta u_\vep(s)-\i\lambda f_1(u_\vep(s)) -a f_2(u_\vep(s))]\nonumber\\
   &=F_0'(u_{\vep}(s))[\i\Delta u_\vep(s)-\i\lambda f_1(u_\vep(s)) -a f_2(u_\vep(s))] + G n_0 \|u_\vep(s)\|_H^{n_0-2} \Big( u_\vep(s), \i\Delta u_\vep(s)-\i\lambda f_1(u_\vep(s)) -a f_2(u_\vep(s)) \Big)_H\nonumber\\
      &= -2Ka\int_M  |u_\vep(s)|^{2\sigma_2+2}  \d x
    -a \int_M \Big( |u_{\vep}|^{2\sigma_2}|\nabla u_{\vep}|^2 + 2\sigma_2 |u_{\vep}|^{2\sigma_2-2} |\Re(u_{\vep}\overline{\nabla u_{\vep}})|^2 \Big) \d x\nonumber\\
     &\quad + a \int_M |u_{\vep}(s) |^{2\sigma_1+2\sigma_2+2} \d x-a G n_0\|u_\vep(s)\|_H^{n_0-2}\|u_\vep(s)\|_{L^{2\sigma_2+2}(M)}^{2\sigma_2+2},
\end{align}
\endgroup
and
\begingroup\small
\begin{align*}
    F_G'(u_\vep)[-\frac12 \sum_{m=1}^{\infty}e_m^2 u_{\vep}(s)]
    &=F_0'(u_\vep)[-\frac12 \sum_{m=1}^{\infty}e_m^2 u_\vep]-\frac12\sum_{m=1}^{\infty}  \int_M G n_0 \|u_\vep\|_H^{n_0-2}e_m^2|u_\vep|^2  \d x.
\end{align*}
\endgroup
Moreover, we find
 \begin{align*}
&  \frac{1}{2} \sum_{m=1}^{\infty} F_G^{\prime \prime}(u_\vep)\left[-\i e_m u_\vep, -\i e_m u_\vep\right]\\
    &=\frac{1}{2} \sum_{m=1}^{\infty} F_0^{\prime \prime}(u_\vep)\left[-\i e_m u_\vep, -\i e_m u_\vep\right]+ \frac{1}{2} \sum_{m=1}^\infty \int_M G n_0 \|u_\vep\|_H^{n_0-2}e_m^2|u_\vep|^2 \d x.
\end{align*}
The additional terms cancel, so \eqref{eq-909-7} gives
\begin{align}\label{eq-910-8}
    &  \frac{1}{2} \sum_{m=1}^{\infty} F_G^{\prime \prime}(u_\vep)\left[-\i e_m u_\vep, -\i e_m u_\vep\right]+\sum_{m=1}^{\infty} F_G^{\prime}(u_\vep)\Big[-\frac{1}{2} e_m^2 u_\vep\Big]
    = \frac12  \int_M \sum_{m=1}^\infty |\nabla e_m(x)|^2 |u_\vep|^2 \d x.
\end{align}
Proceeding analogously to \eqref{eq-909-9},  and invoking \eqref{eq-831-1}, it follows that
\begingroup\small
\begin{align}\label{eq-910-3}
     & F_G'(u_{\vep}(s))[ -(\gamma+\i\eta)g_{\varepsilon}(u_{\varepsilon}(s))]\nonumber\\
     &\leq -2K\gamma\int_{M} \frac{|u_{\vep}(s)|^2}{(|u_{\vep}(s)|^2+\vep)^{\frac\alpha2}}\d x + \gamma \int_M \frac{ |u_{\vep}(s)|^{2\sigma_1+2}}{(|u_{\vep}(s)|^2+\vep)^{\frac\alpha2}} \d x- G n_0 \gamma\|u_\vep(s)\|_H^{n_0-2} \int_M \frac{ |u_{\vep}(s)|^{2}}{(|u_{\vep}(s)|^2+\vep)^{\frac\alpha2}} \d x\nonumber\\
     &\quad -\big(\gamma-\frac{|\eta|\alpha}{2\sqrt{1-\alpha}}  \big)(1-\alpha)\int_M \frac{ |\nabla u_\vep(s)|^2}{(|u_\vep(s)|^2+\vep)^{\frac{\alpha}2}} \mathrm{~d} x.
\end{align}
\endgroup

\noindent We next estimate the third term on the right-hand side of \eqref{eq-909-18}. In this case, we assume
$0<\sigma_1<\min\{1,2/d\}$, so we have
$0<\sigma_1<1$ and $d\sigma_1<2$. By H\"older's inequality and the inhomogeneous
Gagliardo--Nirenberg inequality,
\begin{align*}
\int_M |u_\vep(s)|^{2\sigma_1+2\sigma_2+2}\,dx
&\leq\|u_\vep(s)\|_H^{2\sigma_1}\bigl\||u_\vep(s)|^{\sigma_2+1}\bigr\|_{L^{2/(1-\sigma_1)}(M)}^2
\\
&\leq
C_{GN}\|u_\vep(s)\|_H^{2\sigma_1}\left(\bigl\|\nabla(|u_\vep(s)|^{\sigma_2+1})\bigr\|_H^{d\sigma_1}\bigl\||u_\vep(s)|^{\sigma_2+1}\bigr\|_H^{2-d\sigma_1}
+\bigl\||u_\vep(s)|^{\sigma_2+1}\bigr\|_H^2\right).
\end{align*}
where $C_{GN}$ is the constant from the Gagliardo--Nirenberg inequality
$$
\|v\|_{L^{2/(1-\sigma_1)}(M)}^2
\leq C_{GN}\big(
\|\nabla v\|_H^{d\sigma_1}
\|v\|_H^{2-d\sigma_1}
+\|v\|_H^2
\big).
$$

\noindent By Young's inequality, for any $\delta>0$, we have
\begin{align*}
&C_{GN}\|u\|_H^{2\sigma_1}
\|\nabla v\|_H^{d\sigma_1}\|v\|_H^{2-d\sigma_1}\leq \delta\|\nabla v\|_H^2
+C_{\delta}
\|u\|_H^{n_0-2}\|v\|_H^2,
\end{align*}
where $n_0-2=4\sigma_1/(2-d\sigma_1)>2\sigma_1$ and $C_{\delta}=\frac{2-d\sigma_1}{2}
C_{GN}^{\frac{2}{2-d\sigma_1}}
\left(\frac{d\sigma_1}{2\delta}\right)^{
\frac{d\sigma_1}{2-d\sigma_1}}$.
For complex-valued $u$, the chain rule gives
\begin{align*}
\bigl|\nabla(|u_\vep(s)|^{\sigma_2+1})\bigr|\leq(\sigma_2+1)|u_\vep(s)|^{\sigma_2}|\nabla u_\vep(s)|.
\end{align*}
By choosing $\delta_1=\frac{1}{2(\sigma_2+1)^2}$,  we obtain
\begin{align}\label{eq-910-1}
&a\int_M |u_\vep(s)|^{2\sigma_1+2\sigma_2+2}\,dx\nonumber\\
&\leq\frac a2\int_M |u_\vep(s)|^{2\sigma_2}|\nabla u_\vep(s)|^2\,dx+
a\left(C_{GN}\|u_\vep(s)\|_H^{2\sigma_1}+C_{\delta_1}\|u_\vep(s)\|_H^{n_0-2}\right)\int_M |u_\vep(s)|^{2\sigma_2+2}\,dx.
\end{align}

\noindent For the second  term on the right-hand side of \eqref{eq-910-3}, H\"older's inequality,
the inhomogeneous Gagliardo--Nirenberg inequality,
and Young's inequality give,
\begingroup\small
\begin{align*}
&\int_M \frac{|u_\vep(s)|^{2\sigma_1+2}}  {(|u_\vep(s)|^2+\varepsilon)^{\alpha/2}}\,dx \\
&\leq
\|u_\vep(s)\|_H^{2\sigma_1} \Big\|\frac{u_\vep(s)}{(|u_\vep(s)|^2+\varepsilon)^{\alpha/4}}\Big\|_{L^{2/(1-\sigma_1)}(M)}^2
\\
&\leq C_{GN}\|u_\vep(s)\|_H^{2\sigma_1}
\Bigg[ \Big\| \nabla\Big( \frac{u_\vep(s)}     {(|u_\vep(s)|^2+\varepsilon)^{\alpha/4}}\Big)\Big\|_H^{d\sigma_1}
\Big\|\frac{u_\vep(s)}{(|u_\vep(s)|^2+\varepsilon)^{\alpha/4}}
\Big\|_H^{2-d\sigma_1}
+
\Big\| \frac{u_\vep(s)}    {(|u_\vep(s)|^2+\varepsilon)^{\alpha/4}} \Big\|_H^2 \Bigg] \\
&\leq \delta_2 \Big\| \nabla\Big( \frac{u_\vep(s)}     {(|u_\vep(s)|^2+\varepsilon)^{\alpha/4}} \Big)\Big\|_H^2+
\Big(
C_{\delta_2}\|u_\vep(s)\|_H^{  n_0-2} +C_{GN}\|u_\vep(s)\|_H^{2\sigma_1}
\Big) \Big\| \frac{u_\vep(s)} {(|u_\vep(s)|^2+\varepsilon)^{\alpha/4}} \Big\|_H^2 .
\end{align*}
\endgroup

\noindent Using
\[
\left| \nabla\Big( \frac{u_\vep(s)}{(|u_\vep(s)|^2+\varepsilon)^{\alpha/4}} \Big) \right|^2
\leq\Big(1+\frac{\alpha}{2}\Big)^2 \frac{|\nabla u_\vep(s)|^2} {(|u_\vep(s)|^2+\varepsilon)^{\alpha/2}},
\]
and choosing $\delta_2=\frac{1}{2\gamma(1+\alpha/2)^2}\left(
\gamma-\frac{|\eta|\alpha}{2\sqrt{1-\alpha}}\right)(1-\alpha) >0$,  we obtain
\begin{align}\label{eq-910-2}
\gamma\int_M \frac{|u_\vep(s)|^{2\sigma_1+2}} {(|u_\vep(s)|^2+\varepsilon)^{\alpha/2}}\,dx
&\leq
\frac{1}{2}\left(
\gamma-\frac{|\eta|\alpha}{2\sqrt{1-\alpha}}
\right)(1-\alpha)\int_M \frac{|\nabla u_\vep(s)|^2} {(|u_\vep(s)|^2+\varepsilon)^{\alpha/2}}\,dx\\
&\quad+
\gamma \left(C_{GN}\|u_\vep(s)\|_H^{2\sigma_1}+C_{\delta_2}\|u_\vep(s)\|_H^{n_0-2}\right) \int_M \frac{|u_\vep(s)|^2}{(|u_\vep(s)|^2+\varepsilon)^{\alpha/2}}\,dx.\nonumber
\end{align}
The constants in \eqref{eq-910-1} and \eqref{eq-910-2} are independent of $\varepsilon$.

\noindent Choose $\kappa>0$ such that
\begin{align*}
0<\kappa\leq\min\left\{\frac a2,\ \Big(\gamma-\frac{|\eta|\alpha}{2\sqrt{1-\alpha}}\Big)(1-\alpha)2^{-\alpha/2},\ \gamma\,2^{-1-\alpha/2}\right\}.
\end{align*}
By \eqref{est-noise-eq1},
\begin{align*}
\frac12\sum_{m=1}^{\infty}\int_M|\nabla e_m|^2|u|^2\,dx\leq\frac{K_e}{2}\|u\|_H^2.
\end{align*}
We choose
\begin{align*}
G\geq\max\left\{2(G_0+G_0'),\frac{2}{n_0}\big(C_{GN}+\max\{C_{\delta_1},C_{\delta_2}\}\big)\right\},
\qquad
K\geq\max\left\{2G_0',C_{GN}+\frac{K_e}{2\min\{a,\gamma\,2^{-\alpha/2}\}}\right\}.
\end{align*}
Since $n_0-2>2\sigma_1$, for $j=1,2$ we have
\begin{align*}
C_{GN}\|u_\vep(s)\|_H^{2\sigma_1}+C_{\delta_j}\|u_\vep(s)\|_H^{n_0-2}
\leq C_{GN} +(C_{GN}+C_{\delta_j})
\|u_\vep(s)\|_H^{n_0-2}\leq C_{GN}+\frac{Gn_0}{2}\|u_\vep(s)\|_H^{n_0-2}.
\end{align*}

\noindent For $0<\varepsilon\leq1$,
\begin{align*}
a\int_M|u|^{2\sigma_2+2}\,dx
+\gamma\int_M\frac{|u|^2}{(|u|^2+\varepsilon)^{\alpha/2}}\,dx
\geq\min\{a,\gamma\,2^{-\alpha/2}\}\|u\|_H^2.
\end{align*}
Consequently,
\begin{align*}
(\kappa K+K_e/2)\|u\|_H^2
&\leq(2K-C_{GN})\Big(
a\int_M|u|^{2\sigma_2+2}\,dx
+\gamma\int_M\frac{|u|^2}{(|u|^2+\varepsilon)^{\alpha/2}}\,dx\Big),\\
\kappa G\|u\|_H^{n_0}
&\leq\frac{Gn_0}{2}\|u\|_H^{n_0-2}\Big(
a\int_M|u|^{2\sigma_2+2}\,dx
+\gamma\int_M\frac{|u|^2}{(|u|^2+\varepsilon)^{\alpha/2}}\,dx\Big).
\end{align*}
Moreover,
\begin{align*}
&\frac a2\int_M|u|^{2\sigma_2}|\nabla u|^2\,dx
+\frac{1}{2}\Big(
\gamma-\frac{|\eta|\alpha}{2\sqrt{1-\alpha}}
\Big)(1-\alpha)\int_M\frac{|\nabla u|^2}{(|u|^2+\varepsilon)^{\alpha/2}}\,dx\\
& \geq\frac12\min\{a,\Big(\gamma-\frac{|\eta|\alpha}{2\sqrt{1-\alpha}}\Big)(1-\alpha)2^{-\alpha/2}\}\|\nabla u\|_H^2
\geq\frac{\kappa}{2}\|\nabla u\|_H^2.
\end{align*}
Substituting \eqref{eq-910-1} into \eqref{eq-909-18}
and \eqref{eq-910-2} into \eqref{eq-910-3}, and using
the preceding estimates together with \eqref{eq-910-8},
we obtain, with $u=u_\vep(s)$,
\begin{align*}
&\kappa F_G(u)
+F_G'(u)[\i\Delta u-\i\lambda f_1(u)-af_2(u)]
+F_G'(u)[-(\gamma+\i\eta)g_\varepsilon(u)]\\
&\quad+\sum_{m=1}^{\infty}F_G'(u)[-\tfrac12e_m^2u]
+\frac12\sum_{m=1}^{\infty}F_G''(u)[-\i e_mu,-\i e_mu]
\leq0.
\end{align*}
Thus, \eqref{eq-910-5} yields
\begin{align}
e^{\kappa t}F_G(u_\vep(t))
&\leq F_G(u_0)-\sum_{m=1}^{\infty}\int_0^t e^{\kappa s}
\operatorname{Im}\int_M
\overline{u_\vep(s)}\nabla u_\vep(s)\cdot\nabla e_m\,dx\,d\beta_m(s).
\end{align}
Recall from \eqref{eq-902-1} that
\begin{align}\label{est-910-1}
\frac{1}{2\sigma_1+2}\|u\|_{L^{2\sigma_1+2}(M)}^{2\sigma_1+2}
&\leq\frac{1}{4+\sigma_1}\|\nabla u\|_H^2
+G_0\|u\|_H^{n_0}+G_0'\|u\|_H^{2\sigma_1+2}\nonumber\\
&\leq\frac{1}{4+\sigma_1}\|\nabla u\|_H^2
+(G_0+G_0')\|u\|_H^{n_0}+G_0'\|u\|_H^2,
\end{align}
where $G_0,G_0'$ are the constants in \eqref{eq-902-1}.
Here we used $2<2\sigma_1+2<n_0$ and
$\|u\|_H^{2\sigma_1+2}\leq\|u\|_H^2+\|u\|_H^{n_0}$.
By the choices of $K$ and $G$,
\begin{align}\label{eq-1110-3}
    F_G(u)\geq\frac K2\|u\|_H^2
+\frac14\|\nabla u\|_H^2+\frac G2\|u\|_H^{n_0}.
\end{align}
Hence, we obtain
\begin{align}\label{eq-910-est-2}
     \frac14e^{\kappa t} \|\nabla u_\vep(t)\|_H^2 \leq F_G(u_0)-\sum_{m=1}^{\infty}\int_0^t e^{\kappa s}  \text{Im} \int_M (\overline{u_\vep(s)} \nabla u_\vep(s) \cdot \nabla e_m) \d x\, \d {\beta}_m(s).
\end{align}

 \medskip
\noindent
\textbf{(ii$'$)}
We now consider the remaining one-dimensional focusing regime
\begin{align*}
    d=1,\qquad\lambda=-1,\qquad\sigma_2=0,\qquad1\leq\sigma_1<2.
\end{align*}

\noindent We use the same functional $F_G$, with $n_0=2+\frac{4\sigma_1}{2-\sigma_1}$.
The constants $K$ and $G$ will be chosen below.

By the one-dimensional inhomogeneous Gagliardo--Nirenberg inequality and Young's inequality, the third term on the right-hand side of \eqref{eq-909-18} with $\sigma_2=0$ can be estimated as
\begin{align}\label{eq-1109-1}
a\|u\|_{L^{2\sigma_1+2}(M)}^{2\sigma_1+2}
&\leq C\|\nabla u\|_H^{\sigma_1} \|u\|_H^{\sigma_1+2}+C\|u\|_H^{2\sigma_1+2}\nonumber
\\
&\leq \frac a4\|\nabla u\|_H^2 +C\left(\|u\|_H^2+\|u\|_H^{n_0}\right).
\end{align}
Here we used $\sigma_1<2$ and
$2<2\sigma_1+2<n_0$. Retaining the term $-a\|\nabla u_\varepsilon(s)\|_H^2$ in \eqref{eq-909-18} and writing $u=u_\varepsilon(s)$, we obtain
\begin{align}\label{eq-119-3}
    &F_G'(u_{\vep}(s))[\i\Delta u_\vep(s)-\i\lambda f_1(u_\vep(s)) -a f_2(u_\vep(s))]\nonumber\\
      &\leq  -2Ka\|u_\vep(s)\|^{2}_{H} -\frac{3a}{4}\|\nabla u\|_H^2 +C\left(\|u\|_H^2+\|u\|_H^{n_0}\right) -a G n_0\|u_\vep(s)\|_H^{n_0}.
\end{align}

Similarly, since $0\leq\sigma_1-\frac{\alpha}{2}<2$, $2\leq 2\sigma_1+2-\alpha\leq n_0$ and  $2\leq \frac{2(2\sigma_1+4-\alpha)}{4-2\sigma_1+\alpha} \leq n_0$,  applying again Gagliardo--Nirenberg inequality and Young's inequality to  the second  term on the right-hand side of \eqref{eq-910-3} with $\sigma_2=0$  shows
\begin{align}\label{eq-1109-2}
\gamma\int_M \frac{|u|^{2\sigma_1+2}} {(|u|^2+\varepsilon)^{\alpha/2}}\,dx
&\leq \gamma\int_M |u|^{2\sigma_1+2-\alpha}\,dx\nonumber
\\
&\leq
C\|\nabla u\|_H^{\sigma_1-\alpha/2} \|u\|_H^{\sigma_1+2-\alpha/2}+C\|u\|_H^{2\sigma_1+2-\alpha}\nonumber
\\
&\leq \frac a4\|\nabla u\|_H^2 +C\|u\|_H^{
  \frac{2(2\sigma_1+4-\alpha)}{4-2\sigma_1+\alpha}}+C\|u\|_H^{2\sigma_1+2-\alpha}\nonumber
\\
&\leq
\frac a4\|\nabla u\|_H^2+C\left(\|u\|_H^2+\|u\|_H^{n_0}\right).
\end{align}
Hence \eqref{eq-910-3} can be estimated as
\begin{align}
     & F_G'(u_{\vep}(s))[ -(\gamma+\i\eta)g_{\varepsilon}(u_{\varepsilon}(s))]
     \leq  \frac a4\|\nabla u\|_H^2+C\left(\|u\|_H^2+\|u\|_H^{n_0}\right).
\end{align}
Note that all constants in these estimates are independent of $\varepsilon$. Substituting the preceding estimates and \eqref{eq-910-8}
into the It\^o identity \eqref{eq-910-5}, and using
\eqref{est-noise-eq1}, we obtain, after increasing $C$
if necessary, 
\begin{align*}
e^{\kappa t}F_G(u_\varepsilon(t))
&\leq F_G(u_0)+
\int_0^t e^{\kappa s}
\Big[
\left(\frac{\kappa}{2}-\frac a2\right)
\|\nabla u_\varepsilon(s)\|_H^2+
\bigl(2C-(2a-\kappa)K\bigr)
\|u_\varepsilon(s)\|_H^2
\\
&\qquad\qquad\qquad+
\bigl(2C-(an_0-\kappa)G\bigr)
\|u_\varepsilon(s)\|_H^{n_0}
\Big]\,\d s
\\
&\quad-
\sum_{m=1}^{\infty}\int_0^t e^{\kappa s}
\operatorname{Im}\int_M
\overline{u_\varepsilon(s)}
\nabla u_\varepsilon(s)\cdot\nabla e_m\,\d x\,
\d\beta_m(s).
\end{align*}
Choose $0<\kappa\leq a$, and then choose
\begin{align*}
K\geq
\max\left\{2G_0',\frac{2C}{2a-\kappa}\right\},
\qquad
G\geq
\max\left\{2(G_0+G_0'),
          \frac{2C}{an_0-\kappa}\right\}.
\end{align*}

Moreover, \eqref{est-910-1} implies
\begin{align*}
F_G(u)\geq \frac14\|\nabla u\|_H^2.
\end{align*}
Consequently,
\begin{align}\label{eq-1019-2}
\frac14 e^{\kappa t}
\|\nabla u_\varepsilon(t)\|_H^2
&\leq F_G(u_0)-
\sum_{m=1}^{\infty}\int_0^t e^{\kappa s}
\operatorname{Im}\int_M
\overline{u_\varepsilon(s)}
\nabla u_\varepsilon(s)\cdot\nabla e_m\,\d x\,
\d\beta_m(s).
\end{align}
This is the same weighted gradient estimate as \eqref{eq-910-est-2}, and the subsequent argument therefore applies to this regime as well.

 \textbf{(iii)}We now turn to the regime where $\lambda = -1$ and $1\le \sigma_1 < \sigma_2 < \infty$.

\noindent Observe that if $\sigma_1<\sigma_2$ by using Young's inequality, we have
\begin{align}
    \frac{1}{2\sigma_1+2}\|u\|_{L^{2\sigma_1+2}}^{2\sigma_1+2} &\leq \frac{k}{2\sigma_2+2} \|u\|_{L^{2\sigma_2+2}}^{2\sigma_2+2} + C_1\|u\|_{L^2}^2\label{est-910-2}\\
    |u|^{2\sigma_1}&\leq\frac{k}{2}|u|^{2\sigma_2}+C_2,\label{eq-1019-1}
\end{align}
where $C_1=\frac{\sigma_2 - \sigma_1}{2\sigma_2(\sigma_1+1)} \left( \frac{\sigma_1(\sigma_2+1)}{k\sigma_2(\sigma_1+1)} \right)^{\sigma_1/(\sigma_2 - \sigma_1)} $
and
$C_2=\frac{\sigma_2-\sigma_1}{\sigma_2}
\left(\frac{2\sigma_1}{k\sigma_2}\right)^{\sigma_1/(\sigma_2-\sigma_1)}$.
We proceed by applying the It\^o lemma  to $F_k(u)$. Recall that
 \begin{align*}
    F_k(u)
    &=K\|u\|_H^2 + \frac{1}{2}\|\nabla u\|_H^2 + \frac{\lambda}{2\sigma_1+2}\|u\|_{L^{2\sigma_1+2}}^{2\sigma_1+2}  + \frac{k}{2\sigma_2+2}\|u\|_{L^{2\sigma_2+2}}^{2\sigma_2+2},
\end{align*}
 where  we choose $0<k<a/(2\sigma_2)$ and
$
K\geq\max\left\{C_1,C_2,
\frac{K_e}{\min\{a,\gamma2^{-\alpha/2}\}}\right\}$.

\noindent Hence, for $\lambda=\pm 1$, we always have
\begin{align}\label{eq-1110-4}
     \frac12\|\nabla u\|_H^2 \leq F_k(u),\quad u\in H^1(M).
\end{align}
Also observe that
\begin{align*}
   & \Re\big(  - \Delta
u_{\vep}(s)+\lambda  f_1(u_{\vep}(s))+kf_2(u_{\vep}(s)),\i\Delta u_{\vep}(s) \big)_H \\
&+ \Re\big( - \Delta u_{\vep}(s)+\lambda f_1(u_{\vep}(s))+kf_2(u_{\vep}(s)),  -\i\lambda  f_1(u_{\vep}(s) )\big)_H\\
&=\Re\big(  kf_2(u_{\vep}(s)),\i\Delta u_{\vep}(s) \big)_H\\
&=\int_M -2k\sigma_2 |u_\vep(s)|^{2\sigma_2-2} \Re(u_\vep(s)\overline{\nabla u_\vep(s)})\Im(u_\vep(s)\overline{\nabla u_\vep(s)}) \d x,
\end{align*}
and
\begin{align*}
     &\Re\big( - \Delta u_{\vep}(s)+\lambda  f_1(u_{\vep}(s))+kf_2(u_{\vep}(s)),  -a f_2(u_{\vep}(s) ) \big)_H\\
     &=-a \int_M \Big( |u_{\vep}(s)|^{2\sigma_2}|\nabla u_{\vep}(s)|^2 + 2\sigma_2 |u_{\vep}(s)|^{2\sigma_2-2} |\Re(u_{\vep}(s)\overline{\nabla u_{\vep}(s)})|^2 \Big) \d x\\
     &\quad-\lambda a \int_M |u_{\vep}(s) |^{2\sigma_1+2\sigma_2+2} \d x-k a \int_M |u_{\vep}(s) |^{4\sigma_2+2} \d x.
\end{align*}
It follows that
\begin{align*}
    &F_k'(u_{\vep}(s))[\i\Delta u_\vep(s)-\i\lambda f_1(u_\vep(s)) -a f_2(u_\vep(s))]\\
    &=F_0'(u_{\vep}(s))[\i\Delta u_\vep(s)-\i\lambda f_1(u_\vep(s)) -a f_2(u_\vep(s))]+k\langle f_2(u_\vep(s)), \i\Delta u_\vep(s)-\i\lambda f_1(u_\vep(s)) -a f_2(u_\vep(s))\rangle\\
    &= \int_M -2Ka |u_\vep(s)|^{2\sigma_2+2}  \d x +\int_M -2k\sigma_2 |u_\vep(s)|^{2\sigma_2-2} \Re(u_\vep(s)\overline{\nabla u_{\vep}(s)})\Im(u_\vep(s)\overline{\nabla u_{\vep}(s)}) \d x\\
   &\quad -a \int_M \Big( |u_{\vep}(s)|^{2\sigma_2}|\nabla u_{\vep}(s)|^2 + 2\sigma_2 |u_{\vep}(s)|^{2\sigma_2-2} |\Re(u_{\vep}(s)\overline{\nabla u_{\vep}(s)})|^2 \Big) \d x\\
     &\quad -\lambda a \int_M |u_{\vep}(s) |^{2\sigma_1+2\sigma_2+2} \d x-k a \int_M |u_{\vep}(s) |^{4\sigma_2+2} \d x\\
     &\leq  -2Ka \|u_\vep(s) \|_{L^{2\sigma_2+2}(M)}^{2\sigma_2+2}-(a-2k\sigma_2)\int_M |u_\vep(s)|^{2\sigma_2}|\nabla u_\vep(s)|^2 \d x\\
     &\quad  -2a \sigma_2  \int_M   |u_{\vep}(s)|^{2\sigma_2-2} |\Re(u_{\vep}(s)\overline{\nabla u_{\vep}(s)})|^2  \d x
     -\lambda a \int_M |u_{\vep}(s) |^{2\sigma_1+2\sigma_2+2} \d x-k a \int_M |u_{\vep}(s) |^{4\sigma_2+2} \d x.
\end{align*}
By using \eqref{eq-sub-inq-826} and \eqref{eq-909-9}, we find
\begin{align*}
     & F_k'(u_{\vep}(s))[ -(\gamma+\i\eta)g_{\varepsilon}(u_{\varepsilon}(s))]\\
     &=F_0'(u_{\vep}(s))[- (\gamma+\i\eta)g_{\varepsilon}(u_{\varepsilon}(s))]+k\langle f_2(u_\vep(s)), -(\gamma+\i\eta)g_{\varepsilon}(u_{\varepsilon}(s))\rangle\\
     &\leq-2K\gamma\int_{M} \frac{|u_{\vep}(s)|^2}{(|u_{\vep}(s)|^2+\vep)^{\frac\alpha2}}\d x -\lambda \gamma \int_M \frac{ |u_{\vep}(s)|^{2\sigma_1+2}}{(|u_{\vep}(s)|^2+\vep)^{\frac\alpha2}} \d x-k \gamma \int_M \frac{ |u_{\vep}(s)|^{2\sigma_2+2}}{(|u_{\vep}(s)|^2+\vep)^{\frac\alpha2}} \d x\\
     &\quad -\big(\gamma-\frac{|\eta|\alpha}{2\sqrt{1-\alpha}}  \big)(1-\alpha)\int_M \frac{ |\nabla u_\vep(s)|^2}{(|u_\vep(s)|^2+\vep)^{\frac{\alpha}2}} \mathrm{~d} x.
\end{align*}

\noindent  Multiplying the inequality \eqref{eq-1019-1} by $a|u_\vep|^{2\sigma_2+2}$
and by $\gamma|u_\vep|^2/(|u_\vep|^2+\varepsilon)^{\alpha/2}$,
respectively, yields
\begin{align}
a\int_M|u_\vep|^{2\sigma_1+2\sigma_2+2}\,\d x
&\leq\frac{ak}{2}\int_M|u_\vep|^{4\sigma_2+2}\,\d x
+aC_2\int_M|u_\vep|^{2\sigma_2+2}\,dx,\label{eq-823-1}\\
\gamma\int_M\frac{|u_\vep|^{2\sigma_1+2}}{(|u_\vep|^2+\varepsilon)^{\alpha/2}}\,\d x
&\leq\frac{k\gamma}{2}\int_M\frac{|u_\vep|^{2\sigma_2+2}}{(|u_\vep|^2+\varepsilon)^{\alpha/2}}\d x
+C_2\gamma\int_M\frac{|u_\vep|^2}{(|u_\vep|^2+\varepsilon)^{\alpha/2}}\,\d x.\label{eq-823-2}
\end{align}

\noindent Similar as in \eqref{eq-909-10}, \eqref{eq-909-11} and \eqref{eq-909-7},  we have
\begin{align*}
    &\frac{1}{2} \sum_{m=1}^{\infty} F_k^{\prime \prime}(u)\left[-\i e_m u, -\i e_m u\right]+\sum_{m=1}^{\infty} F_k^{\prime}(u)\Big[-\frac{1}{2} e_m^2 u\Big]
    = \frac12 \int_M \sum_{m=1}^\infty |\nabla e_m(x)|^2 |u|^2 \d x.
\end{align*}
 Moreover, we have
\begin{align*}
    F_k'(u)[-\i e_m u] &= \Re \int_M \nabla u \cdot \overline{\nabla(-\i e_m u)} \d x
=- \text{Im} \int_M (\overline{u} \nabla u \cdot \nabla e_m) \d x.
\end{align*}
Choose $\kappa>0$ such that
\begin{align*}
0<\kappa\leq\frac12\min\Big\{ a-2k\sigma_2,\; 2^{-\alpha/2}
\Big(\gamma-\frac{|\eta|\alpha}{2\sqrt{1-\alpha}}\Big)(1-\alpha),\;
\frac{K\min\{a,\gamma2^{-\alpha/2}\}}{K+\frac1{2\sigma_1+2}+\frac{k}{2\sigma_2+2}}
\Big\}.
\end{align*}
Since $ K\geq\max\left\{C_1,C_2,
\frac{K_e}{\min\{a,\gamma2^{-\alpha/2}\}}\right\}$, we infer
\begin{align*}
&-\frac{Ka}{2}\|u_\vep(s)\|_{L^{2\sigma_2+2}(M)}^{2\sigma_2+2}
-\frac{K\gamma}{2}\int_M
\frac{|u_\vep(s)|^2}{(|u_\vep(s)|^2+\vep)^{\alpha/2}}\,\d x
+\frac12\int_M\sum_{m=1}^\infty|\nabla e_m|^2|u_\vep(s)|^2\,\d x\\
&\leq-\frac{Ka}{2}\int_{\{|u_\vep(s)|\geq1\}}
|u_\vep(s)|^{2\sigma_2+2}\,\d x
-\frac{K\gamma}{2}\int_{\{|u_\vep(s)|<1\}}
\frac{|u_\vep(s)|^2}{(|u_\vep(s)|^2+1)^{\alpha/2}}\,\d x
+\frac{K_e}{2}\|u_\vep(s)\|_H^2\\
&\leq-\frac{Ka}{2}\int_{\{|u_\vep(s)|\geq1\}}|u_\vep(s)|^2\,\d x
-\frac{K\gamma2^{-\alpha/2}}{2}
\int_{\{|u_\vep(s)|<1\}}|u_\vep(s)|^2\,\d x
+\frac{K_e}{2}\|u_\vep(s)\|_H^2
\leq0.
\end{align*}
By the above choice of $\kappa$, we find
\begin{align*}
&(a-2k\sigma_2)\int_M |u_\vep(s)|^{2\sigma_2}|\nabla u_\vep(s)|^2\,\d x
+\Big(\gamma-\frac{|\eta|\alpha}{2\sqrt{1-\alpha}}\Big)(1-\alpha) \int_M\frac{|\nabla u_\vep(s)|^2} {(|u_\vep(s)|^2+\vep)^{\alpha/2}}\,\d x\\
&\geq\int_M\Big[(a-2k\sigma_2)|u_\vep(s)|^{2\sigma_2}+\Big(\gamma-\frac{|\eta|\alpha}{2\sqrt{1-\alpha}}\Big)
\frac{1-\alpha}{(|u_\vep(s)|^2+1)^{\alpha/2}}\Big]|\nabla u_\vep(s)|^2\,\d x\\
&\geq\min\Big\{a-2k\sigma_2, \Big(\gamma-\frac{|\eta|\alpha}{2\sqrt{1-\alpha}}\Big)
(1-\alpha)2^{-\alpha/2}\Big\}\|\nabla u_\vep(s)\|_H^2\\
&\geq\frac{\kappa}{2}\|\nabla u_\vep(s)\|_H^2.
\end{align*}
Since $\sigma_1<\sigma_2$ and $\lambda=-1$, we obtain
\begin{align*}
&\kappa\Big[K\|u_\vep(s)\|_H^2+\frac{\lambda}{2\sigma_1+2}\|u_\vep(s)\|_{L^{2\sigma_1+2}(M)}^{2\sigma_1+2}+\frac{k}{2\sigma_2+2}\|u_\vep(s)\|_{L^{2\sigma_2+2}(M)}^{2\sigma_2+2}\Big]\\
&\leq\kappa\Big(K+\frac1{2\sigma_1+2}+\frac{k}{2\sigma_2+2}\Big)\Big[\int_{\{|u_\vep(s)|<1\}}|u_\vep(s)|^2\,\d x
+\int_{\{|u_\vep(s)|\geq1\}}|u_\vep(s)|^{2\sigma_2+2}\,\d x\Big]\\
&\leq\frac{K\gamma2^{-\alpha/2}}{2}\int_{\{|u_\vep(s)|<1\}}|u_\vep(s)|^2\,\d x+\frac{Ka}{2}\int_{\{|u_\vep(s)|\geq1\}}|u_\vep(s)|^{2\sigma_2+2}\,\d x\\
&\leq\frac{K\gamma}{2}\int_M\frac{|u_\vep(s)|^2}{(|u_\vep(s)|^2+\vep)^{\alpha/2}}\d x+\frac{Ka}{2}\|u_\vep(s)\|_{L^{2\sigma_2+2}(M)}^{2\sigma_2+2}.
\end{align*}
Combining the above estimate and an application of the It\^o lemma  to $F_k(u_\vep)$ leads to
\begin{align}\label{eq-910-est-3}
     \frac12e^{\kappa t} \|\nabla u_\vep(t)\|_H^2 \leq F_k(u_0)-\sum_{m=1}^{\infty}\int_0^t e^{\kappa s}  \text{Im} \int_M (\overline{u_\vep(s) }\nabla u_\vep(s) \cdot \nabla e_m) \d x\, \d {\beta}_m(s).
\end{align}
By Sobolev embedding \eqref{emb-101}, for $d=1,2$, $H^1(M)\hookrightarrow L^p(M)$ continuously for every finite $p\geq2$. Therefore, in each case, we have
\begin{align}\label{eq-1110-5}
|F_0(u_0)|
&\leq C\left( \|u_0\|_{H^1}^2+\|u_0\|_{H^1}^{2\sigma_1+2} \right),\nonumber\\
|F_G(u_0)|
&\leq C\left( \|u_0\|_{H^1}^2+\|u_0\|_{H^1}^{2\sigma_1+2} +\|u_0\|_{H^1}^{n_0} \right),\nonumber\\
|F_k(u_0)|
&\leq C\left( \|u_0\|_{H^1}^2+\|u_0\|_{H^1}^{2\sigma_1+2} +\|u_0\|_{H^1}^{2\sigma_2+2}
\right).
\end{align}
Here the constants depend on $M$, the fixed equation parameters, and the chosen coefficients $K,G,k$, but are independent of $\varepsilon$ and $T$.
Fix $T>0$. By the Cauchy--Schwarz inequality,
Assumption~\ref{ass-noise}, and \eqref{bounded-mass-eq1},
\begin{align}\label{eq-1110-1}
\sum_{m=1}^{\infty}
\left|\operatorname{Im}\int_M
\overline{u_\varepsilon(s)}
\nabla u_\varepsilon(s)\cdot\nabla e_m\,\d x\right|^2
&\leq
\sum_{m=1}^{\infty}\|\nabla e_m\|_{L^\infty}^2
\|u_\varepsilon(s)\|_H^2
\|\nabla u_\varepsilon(s)\|_H^2\nonumber\\
&\leq
K_e\|u_0\|_H^2\|\nabla u_\varepsilon(s)\|_H^2.
\end{align}
The stochastic terms on the right-hand sides of \eqref{eq-9-10-est-1}, \eqref{eq-910-est-2}, and \eqref{eq-1019-2} have the same form as that in \eqref{eq-910-est-3}.
Consequently, by the It\^o isometry, \eqref{eq-1110-1} and  \eqref{mso-H-1-eq}, the stochastic integral in each case is a continuous square-integrable martingale starting from zero, and hence has zero expectation for every $t\in[0,T]$.
 Taking expectations in  \eqref{eq-9-10-est-1}, \eqref{eq-910-est-2}, \eqref{eq-1019-2} and \eqref{eq-910-est-3}  therefore shows that, in each of the four cases, there exists some $\kappa>0$ such that
  \begin{align}
      \E\|\nabla u_\vep(t)\|_H^2 \leq C e^{-\kappa t},
\end{align}
where the constant $C$ may depend on $\|u_0\|_{H^1},\alpha,a,\gamma,\eta,\sigma_1,\sigma_2,K_e,M$ but is independent of $\vep$ and $T$.

 \textbf{Uniform Estimation:} To obtain the uniform moment estimate, we keep the previously chosen $\kappa>0$ and apply the It\^o lemma to the energy functional used in each case, namely $F_0$, $F_G$, or $F_k$, without the exponential factor $e^{\kappa t}$.  By the definition of $F_0$ in case~(i),
\eqref{eq-1110-3} in cases~(ii) and~(ii$'$), and \eqref{eq-1110-4} in case~(iii), together with the choices of $K$ and $G$, each of the energy functionals $F_0$, $F_G$, or $F_k$ is bounded below by $\frac14\|\nabla u\|_H^2$ in its respective case.

Tracing the estimates leading to  \eqref{eq-9-10-est-1}, \eqref{eq-910-est-2}, \eqref{eq-1019-2}, and \eqref{eq-910-est-3}, we find that, with the same choices of $K,G,k,\kappa$, the total drift remains non-positive when $e^{\kappa t}$ is omitted. Together with the energy lower bounds  $\frac14\|\nabla u\|_H^2$ for  $F_0$, $F_G$, and $F_k$ in their respective cases and the initial-energy estimates \eqref{eq-1110-5}, we obtain
\begin{align*}
&\frac14\|\nabla u_\vep(t)\|_H^2\leq C_1(\|u_0\|_{H^1})
-\sum_{m=1}^{\infty}\int_0^t\Im \int_M (\overline{u_\vep(s)} \nabla u_\vep(s) \cdot \nabla e_m) \d x\,\mathrm{d}\beta_m(s).
\end{align*}
Again the constant $C_1(\|u_0\|_{H^1})$  may depend on $\|u_0\|_{H^1},\alpha,a,\eta,\gamma,\sigma_1,\sigma_2$, $K_e$ and $M$,  but is independent of  $\varepsilon$  and $T$.
We only need to handle the stochastic term. For every $\theta>0$, Burkholder's inequality, Young's inequality and \eqref{est-noise-eq1}  give
\begin{align*}
    &\E\sup_{t\in[0,T]}\Big| \int_0^t \sum_{m=1}^{\infty}\Im \int_M (\overline{u_\vep(s)} \nabla u_\vep(s) \cdot \nabla e_m) \d x  \mathrm{d} {\beta}_m(s) \Big|^r\\
    &\lesssim  {\E} \Big(\int_0^T \sum_{m=1}^{\infty}\|\nabla e_m\|_{L^{\infty}(M)}^2 \|u_\vep(s)\|_H^2\|\nabla u_\vep(s)\|_H^2 \d s\Big)^{\frac{r}2}\\
    &\leq  {\E} \Big(  K_e \|u_0\|_H^2 \int_0^T \|\nabla u_\vep(s)\|_H^2 \d s \Big)^{\frac{r}2}\\
    &\leq \theta {\E}\sup_{t\in[0,T]}\|\nabla u_\vep(t)\|_H^{2r}+  C_{r,\theta}K_e^r\|u_0\|_H^{2r} T^{r}.
\end{align*}
It follows that
\begin{align*}
\mathbb E\sup_{t\in[0,T]}
\|\nabla u_\vep(t)\|_H^{2r}
&\leq 2^{3r-1}\bigl[C_1(\|u_0\|_{H^1})\bigr]^r
+2^{3r-1}\theta\mathbb E\sup_{t\in[0,T]}
\|\nabla u_\vep(t)\|_H^{2r}+2^{3r-1}C_{r,\theta}
K_e^r\|u_0\|_H^{2r}T^r.
\end{align*}
Choosing $\theta$ sufficiently small depending on $r$ proves \eqref{uni-est-1}.
\end{proof}

\begin{corollary}\label{coro-uni-bou-H-int}Let $M$ be a compact $d$-dimensional Riemannian manifold, $d=1,2$ and $u(0)\in H^1(M)$. Suppose that Assumptions \ref{ass-noise}, \ref{assum-main-b} and \ref{assu-sigma2}  hold.
    For any $r\geq 1$ and $m>0$, we have
    \begin{align}\label{eq-uni-bou-H-int}
         {\E}\Big[ \Big( \int_0^T \|u_\vep(s)\|_{H^1(M)}^{m}\d s \Big)^r \Big] \leq C',
    \end{align}
    where $C'$ 
    is independent of $\vep$ and $T$.
\end{corollary}

    \begin{proof} Choose $\kappa>0$ no larger than either of the decay rates obtained in \eqref{exp-dec-L2-vep} and \eqref{expo-decay-H1}. Both estimates then hold with
the same positive decay rate $\kappa$.  First consider the case $r=1$.
   If  $0<m<2$, then by H\"older's inequality we obtain
    \begin{align*}
         {\E}\Big(\int_0^T\| u_\vep(s)\|_{H^1(M)}^{m}\ds\Big)
        &\leq  \int_0^T\big(  {\E} \| u_\vep(s)\|_{H^1(M)}^{2}\big)^{\frac{m}2}\ds
        \leq C \int_0^T e^{-\kappa m \frac{s}2} \ds <\infty.
     \end{align*}
     When $m\geq 2$, an application of the Cauchy-Schwarz inequality leads to
     \begin{align*}
        {\E}\Big(\int_0^T\| u_\vep(s)\|_{H^1(M)}^{m}\ds\Big) &\leq \int_0^T \big( {\E} \| u_\vep(s)\|_{H^1(M)}^2\big)^{\frac12}\big( {\E} \sup_{r\in[0,s]}\| u_\vep(r)\|_{H^1(M)}^{2(m-1)}\big)^{\frac12} \d s\\
       &\lesssim \int_0^T \big( {\E} \| u_\vep(s)\|_{H^1(M)}^2\big)^{\frac12}\big( {\E} \sup_{r\in[0,s]} \| u_\vep(r)\|_{H^1(M)}^{2m}\big)^{\frac{m-1}{2m}}\d s\\
        &\lesssim \int_0^T e^{-\frac12\kappa s} \big( C(1+s^{m})\big)^{\frac{m-1}{2m}} \d s\\
        &\lesssim \int_0^\infty e^{-\frac12\kappa s}(1+s^{\frac{m-1}2}) \ds =\frac{2}{\kappa} + \frac{\Gamma(\frac{m+1}2)}{(\frac{\kappa}{2})^{\frac{m+1}2}}<\infty,
    \end{align*}
    which leads to
\begin{align*}
         {\E}\Big(\int_0^T\|u_\vep(s)\|_{H^1(M)}^{m}\ds\Big)\leq C,
        \end{align*}
    where $C$ is independent of $T$.

\noindent        Now let $r>1$.  We introduce a free parameter $\zeta > 0$ (which we will fix later) and write
        $$\int_0^T \| u_\vep (s)\|_{H^1(M)}^m \d s = \int_0^T \Big( e^{\zeta s} \|  u_\vep(s)\|_{H^1(M)}^m \Big) e^{-\zeta s} \d s.$$
        Since $r>1$, we apply H\"older's inequality over the time interval $[0, T]$ to get
\begin{align*}
            \int_0^T \|u_\vep(s)\|_{H^1(M)}^m \d s &\leq \Big( \int_0^T e^{\zeta r s} \| u_\vep(s)\|_{H^1(M)}^{mr} \d s \Big)^{\frac{1}{r}} \Big( \int_0^T e^{-\frac{\zeta r}{r-1} s} \d s \Big)^{\frac{r-1}{r}}\\
            &\leq \Big( \int_0^T e^{\zeta r s} \| u_\vep(s)\|_{H^1(M)}^{mr} \d s \Big)^{\frac{1}{r}}  \Big( \frac{r-1}{\zeta r}\Big)^{\frac{r-1}r}.
        \end{align*}
        It follows that
        $$\E\Big( \int_0^T \|u_\vep(s)\|_{H^1}^m \d s \Big)^r \leq C_{\zeta, r} \int_0^T e^{\zeta r s} \E\|u_\vep(s)\|_{H^1}^{mr} \d s,$$
        where $C_{\zeta, r} = \left( \frac{r-1}{\zeta r} \right)^{r-1}$.
       We now bound the expectation inside the integral.

\noindent        If $0<mr<2$, using the H\"older's inequality, we have
      \begin{align*}
       {\E} \Big[ \|u_\vep(s)\|_{H^1}^{mr} \Big]\leq \left(  {\E} \big[\|u_\vep(s)\|_{H^1}^2\big] \right)^{\frac{mr}{2}} \leq (C_1 e^{-\kappa s})^{\frac{mr}{2}}\lesssim e^{-\frac{mr}{2}\kappa s}.
      \end{align*}
       Now choose $0 < \zeta < \frac{m \kappa}2$ which guarantees that $\delta = \frac{m \kappa}{2}r - \zeta r > 0$. It follows that
  \begin{align*}
{\E}\Big( \int_0^T \|u_\vep(s)\|_{H^1}^m \d s \Big)^r \leq C C_{\zeta, r} \int_0^T e^{-\delta s}\d s,
\end{align*}
where $C$ is independent of $\varepsilon$ and $T$.

\noindent If $mr\geq 2$, then apply the Cauchy-Schwarz inequality, \eqref{exp-dec-L2-vep}, \eqref{expo-decay-H1} and \eqref{uni-est-1} yields
        \begin{align*}
       {\E}\Big[ \|u_\vep(s)\|_{H^1}^{mr} \Big] &\leq \left(  {\E} \big[\|u_\vep(s)\|_{H^1}^2\big] \right)^{\frac{1}{2}} \Big(  {\E} \Big[ \sup_{t\in[0,s]}\|u_\vep(t)\|_{H^1}^{2(mr-1)} \Big] \Big)^{\frac{1}{2}}\\
        & \leq \Big( C_1 e^{-\kappa s} \Big)^{\frac{1}{2}} \Big( C_2 (1 + s^{mr-1}) \Big)^{\frac{1}{2}}\\
        &\lesssim e^{-\frac{1}{2}\kappa s}\big(1 + s^{\frac{mr-1}2}\big),
          \end{align*}
          where we used the inequality $(1+x)^{1/2} \leq 1 + x^{1/2}$ for $x \geq 0$.
          Substituting this bound back into the integral, we obtain
          \begin{align*} {\E}\Big[ \Big( \int_0^T \|u_\vep(s)\|_{H^1}^m \d s \Big)^r \Big]
          &\lesssim_{\zeta, r} \int_0^T e^{-(\frac{1}{2}\kappa - \zeta r) s} (1 + s^{\frac{mr-1}2}) \d s.
          \end{align*}
          Now choose $0 < \zeta < \frac{\kappa}{2r}$ which guarantees that $\delta = \frac{1}{2}\kappa - \zeta r > 0$. Hence
          $$\int_0^T e^{-\delta s} (1 + s^{\frac{mr-1}2}) \d s \leq \int_0^\infty e^{-\delta s} (1 + s^{\frac{mr-1}2}) \d s=\frac{1}{\delta} + \frac{\Gamma(\frac{mr+1}2)}{\delta^{\frac{mr+1}2}}<\infty.$$
          Combining these estimates gives that there exists  $C'$, which is independent of $\vep$ and $T$, such that
          \begin{align*}
          {\E} \Big[ \Big( \int_0^T \|u_\vep(s)\|_{H^1(M)}^{m} \d s \Big)^r \Big] \leq C'.
          \end{align*}
          Note that since the upper limit $T$ was extended to $\infty$ to evaluate the integral, $C'$ is strictly independent of $T$.
    \end{proof}

\begin{corollary}
Under the assumptions of Proposition~\ref{prop-mild-sol}, with the same $\nu$, admissible pair $(q,p)$ and $r\geq1$, there exists a constant $C>0$, independent of
$0<\varepsilon<1$ and $T>0$, such that
\begin{align}\label{est-LqLp}
    \|u_\vep \|_{L^r(\Omega, L^q(0, T ; H^{1-\alpha-\nu-\frac{1}{q}, p}(M)))} \leq C(1+T^{\frac1q}).
\end{align}
\end{corollary}
\begin{proof}
 We first consider $r\geq\max\{q,2\}$. The assumptions of Proposition~\ref{prop-mild-sol}
ensure that $1-\alpha-\nu>1/q$, so Lemma~\ref{lem-Str-est} applies with spatial regularity
$1-\alpha-\nu$. All constants appearing in the following estimates
are independent of $\varepsilon$ and $T$.

We estimate the terms in the mild formulation \eqref{mild-form} separately. For the initial-data term, \eqref{de-SE-eq1} gives
\begin{align*}
\|e^{\i\cdot\Delta}u_0\|_
{L^q(0,T;H^{1-\alpha-\nu-1/q,p}(M))}
&\leq C(1+T^{1/q})\|u_0\|_{H^{1-\alpha-\nu}}\leq C(1+T^{1/q})\|u_0\|_{H^1}.
\end{align*}
For the nonlinear  terms, Lemma~\ref{lem-est-f-1} gives
\begin{align*}
\|f_j(u_\vep(s))\|_{H^{1-\alpha-\nu}} \leq C\|u_\vep(s)\|_{H^1}^{2\sigma_j+1}, \qquad j=1,2.
\end{align*}
When $\sigma_2=0$, the estimate for $f_2$ follows directly from $f_2(u)=u$.
Moreover, $g_\vep(0)=0$ and its global $(1-\alpha)$-H\"older constant is independent of $\vep$ by Lemma~\ref{Lemma-est-f-vep-1}. Thus \eqref{eq-est-603-1}, with $r=2$, implies
\begin{align*}
\|g_\vep(u_\vep(s))\|_{H^{1-\alpha-\nu}} \leq C_\nu\|u_\vep(s)\|_{H^1}^{1-\alpha}.
\end{align*}
Assumption~\ref{ass-noise} also gives
\begin{align*}
\|\mu u_\vep(s)\|_{H^{1-\alpha-\nu}} \leq C\|\mu u_\vep(s)\|_{H^1} \leq CK_e\|u_\vep(s)\|_{H^1}.
\end{align*}
Applying \eqref{eq-uni-bou-H-int} from Corollary~\ref{coro-uni-bou-H-int}, we obtain
\begin{align}\label{eq-uniform-forcing-bound}
\|f_j(u_\vep)\|_{L^r(\Omega;L^1(0,T;H^{1-\alpha-\nu}(M)))}
&\leq C\Big[\mathbb E\Big(\int_0^T\|u_\vep(s)\|_{H^1}^{2\sigma_j+1}\,\ds
\Big)^r\Big]^{1/r}
\leq C,\qquad j=1,2,\nonumber\\
\|g_\vep(u_\vep)\|_{L^r(\Omega;L^1(0,T;H^{1-\alpha-\nu}(M)))}
&\leq C_\nu\Big[
\mathbb E\Big(
\int_0^T\|u_\vep(s)\|_{H^1}^{1-\alpha}\,\ds
\Big)^r\Big]^{1/r}
\leq C,\nonumber\\
\|\mu u_\vep\|_{L^r(\Omega;L^1(0,T;H^{1-\alpha-\nu}(M)))}
&\leq CK_e\Big[
\mathbb E\Big(
\int_0^T\|u_\vep(s)\|_{H^1}\,\ds
\Big)^r\Big]^{1/r}
\leq C.
\end{align}
Consequently, \eqref{de-SE-eq2} and \eqref{eq-uniform-forcing-bound} show that each of the
second through fifth terms on the right-hand side of \eqref{mild-form}  has its
$L^r(\Omega;L^q(0,T;H^{1-\alpha-\nu-1/q,p}(M)))$ norm bounded by $C(1+T^{1/q})$.

For the stochastic convolution, since $r\geq\max\{q,2\}$, we apply \eqref{SSE-eq1}, the embedding $H^1(M)\hookrightarrow H^{1-\alpha-\nu}(M)$, Assumption~\ref{ass-noise}, and \eqref{eq-uni-bou-H-int} to obtain
\begin{align}
&\Big\|
\sum_{m=1}^{\infty}\int_0^\cdot
e^{\i(\cdot-s)\Delta}e_mu_\vep(s)\,\d\beta_m(s)
\Big\|_
{L^r(\Omega;L^q(0,T;H^{1-\alpha-\nu-1/q,p}(M)))}\nonumber\\
&\quad\leq C_{r,q}(1+T^{1/q})
\Big[
\mathbb E\Big(
\int_0^T\sum_{m=1}^{\infty}
\|e_mu_\vep(s)\|_{H^{1-\alpha-\nu}}^2\,\ds
\Big)^{r/2}
\Big]^{1/r}\nonumber\\
&\quad\leq C(1+T^{1/q})
\Big[
\mathbb E\Big(
\int_0^T\sum_{m=1}^{\infty}
\Big(\|e_m\|_{L^\infty}^2+
\|\nabla e_m\|_{L^\infty}^2\Big)
\|u_\vep(s)\|_{H^1}^2\,\ds
\Big)^{r/2}
\Big]^{1/r}\nonumber\\
&\quad\leq CK_e^{1/2}(1+T^{1/q})
\Big[
\mathbb E\Big(
\int_0^T\|u_\vep(s)\|_{H^1}^2\,\ds
\Big)^{r/2}
\Big]^{1/r}\nonumber\\
&\quad\leq C(1+T^{1/q}),
\end{align}
where $C$ is independent of $\vep$ and $T$. Combining these estimates with \eqref{mild-form} proves \eqref{est-LqLp} for $r\geq\max\{q,2\}$. For $1\leq r<\max\{q,2\}$, the conclusion follows immediately from  Jensen's inequality.

\end{proof}

\section{Proof of Theorem \ref{Th-main}}\label{sec-proof}

\subsection{Proof of the existence of a solution }

The remainder of this section is devoted to the proof of the main theorem. The argument proceeds in seven  steps.

\noindent
\textbf{Step 1.} We claim that $\{u_\varepsilon\}_{0<\varepsilon<1}$ is Cauchy in $L^2(\Omega;C([0,T];H))$. Fix the prescribed stochastic basis and the Brownian
motions $\{\beta_m\}_{m\geq1}$. By Corollary~\ref{coro-strong-sol}, for every
$0<\varepsilon<1$, equation~\eqref{app-main-Eq-1} admits a unique probabilistically strong solution $u_\varepsilon$ on this basis, driven by these Brownian
motions and with initial value $u_0$.

For each fixed $\varepsilon$, uniqueness in law implies that $u_\varepsilon$ has the same law as the martingale solution constructed in Theorem~\ref{TH-existence}.
Consequently, the estimates established for those martingale solutions, including \eqref{est-L-infty-mani}, hold for $u_\varepsilon$ with the same constants and
with $\mathbb E$ in place of $\tilde{\mathbb E}$.

For $\varepsilon,\delta\in(0,1)$, set $w=u_\varepsilon-u_\delta$.
Subtracting the two  It\^o  equations gives, in $H^{-1}(M)$,
\begin{align*}
w(t)
&=\int_0^t\Big[\mathrm i\Delta w(s)
-\mathrm i\lambda\big(f_1(u_\varepsilon(s))-f_1(u_\delta(s))\big)
-a\big(f_2(u_\varepsilon(s))-f_2(u_\delta(s))\big)\\
&\qquad
-(\gamma+\mathrm i\eta)\big(g_\varepsilon(u_\varepsilon(s))-g_\delta(u_\delta(s))\big)
-\mu w(s)\Big]\,\d s
-\mathrm i\sum_{m=1}^{\infty}\int_0^t e_mw(s)\,\d\beta_m(s).
\end{align*}
As in the proof of Proposition~\ref{prop-idenentiy-mass},
we apply the It\^o lemma to $\frac12\|J_\rho(u_\varepsilon(t)-u_\delta(t))\|_H^2$,
using the Yosida approximation $J_\rho$, and then let $\rho\to\infty$ to obtain
almost surely for every $t\in[0,T]$,
\begin{align*}
\frac12\|w(t)\|_H^2
&=-\int_0^t\big(\mathrm i\lambda[f_1(u_\varepsilon)-f_1(u_\delta)],w\big)_H\,\d s
-a\int_0^t\big(f_2(u_\varepsilon)-f_2(u_\delta),w\big)_H\,\d s\\
&\quad-\int_0^t\big((\gamma+\mathrm i\eta)
[g_\varepsilon(u_\varepsilon)-g_\delta(u_\delta)],w\big)_H\,\d s,
\end{align*}
where we have used the identities
\begin{align*}
\Re\langle \i\Delta w,w\rangle_{H^{-1},H^1}
&=-\Re\big(\i\|\nabla w\|_H^2\big)=0,\\
(-\mathrm i e_mw,w)_H&=0,\\
(-\mu w,w)_H+\frac12\sum_{m=1}^{\infty}\|e_mw\|_H^2&=0,
\end{align*}
which follow from integration by parts, the real-valuedness
of $e_m$, and $\mu=\frac12\sum_{m=1}^{\infty}e_m^2$.
Observe that
\begin{equation}\label{eq-913-1}
-a\big(f_2(u_\varepsilon(s))-f_2(u_\delta(s)),w(s)\big)_H\leq0.
\end{equation}
For $f_1$, we find
\begin{align}\label{eq-1110-12}
  \left|\big(\mathrm i\lambda[f_1(u_\varepsilon)-f_1(u_\delta)],w\big)_H\right|
\leq C_{\sigma_1,\lambda}\big(\|u_\varepsilon\|_{L^\infty}^{2\sigma_1}+\|u_\delta\|_{L^\infty}^{2\sigma_1}\big)\|w\|_H^2 .
\end{align}

Splitting the sublinear difference and using
\eqref{eq-314}, \eqref{eq-311}, H\"older's inequality on $M$,
and \eqref{eq-mass-dec}, we obtain, for $t\in[0,T]$,
\begin{align*}
&-\int_0^t\big((\gamma+\mathrm i\eta)
[g_\varepsilon(u_\varepsilon)-g_\delta(u_\delta)],w\big)_H\,\d s\\
&=-\int_0^t\big((\gamma+\mathrm i\eta)
[g_\varepsilon(u_\varepsilon)-g_\varepsilon(u_\delta)],w\big)_H\,\d s
-\int_0^t\big((\gamma+\mathrm i\eta)
[g_\varepsilon(u_\delta)-g_\delta(u_\delta)],w\big)_H\,\d s\\
&\leq\Big|\int_0^t\big((\gamma+\mathrm i\eta)
[g_\varepsilon(u_\delta)-g_\delta(u_\delta)],w\big)_H\,ds\Big|\\
&\leq CT\Big[
\|u_0\|_H^{2-2\alpha}
(\varepsilon^{\alpha/2}+\delta^{\alpha/2})
\mathbf1_{\{0<\alpha<1/2\}}
+\|u_0\|_H
(\varepsilon^{(1-\alpha)/2}+\delta^{(1-\alpha)/2})
\mathbf1_{\{1/2\leq\alpha<1\}}
\Big],
\end{align*}
where $C$ depends only on $\alpha,M,\gamma$, and $|\eta|$.

Applying \eqref{eq-f1-pointwise-difference} with
$u_1=u_\varepsilon$ and $u_2=u_\delta$, and integrating
over $M$, we obtain
\begin{align*}
\left|\big(\mathrm i\lambda
[f_1(u_\varepsilon)-f_1(u_\delta)],w\big)_H\right|
&\leq C_{\sigma_1,\lambda}\int_M
\big(|u_\varepsilon|^{2\sigma_1}
+|u_\delta|^{2\sigma_1}\big)|w|^2\,\d x\\
&\leq C_{\sigma_1,\lambda}
\big(\|u_\varepsilon\|_{L^\infty(M)}^{2\sigma_1}
+\|u_\delta\|_{L^\infty(M)}^{2\sigma_1}\big)\|w\|_H^2.
\end{align*}
By \eqref{est-L-infty-mani},
\begin{align*}
\int_0^T\big(\|u_\varepsilon(s)\|_{L^\infty(M)}^{2\sigma_1}+\|u_\delta(s)\|_{L^\infty(M)}^{2\sigma_1}\big)\,ds<\infty\quad\text{almost surely}.
\end{align*}
Combining the preceding estimates and applying Gronwall's
inequality, we obtain, almost surely,
\begin{align}\label{eq-1110-6}
&\sup_{t\in[0,T]}\|u_\vep(t)-u_\delta(t)\|_H^2\nonumber\\
&\lesssim_{\alpha,M,\gamma,|\eta|,T,\|u_0\|_H} \Big[\|u_0\|_H^{2-2\alpha}(\varepsilon^{\alpha/2}+\delta^{\alpha/2})1_{(0,\frac12)}(\alpha)
+\|u_0\|_H(\varepsilon^{(1-\alpha)/2}+\delta^{(1-\alpha)/2})1_{[\frac12,1]}(\alpha)\Big]\nonumber\\
&\quad\times\exp\Big(C_{\sigma_1,\lambda}\int_0^T \big(\|u_\vep(s)\|_{L^\infty(M)}^{2\sigma_1}
+\|u_\delta(s)\|_{L^\infty(M)}^{2\sigma_1}\big)\,\d s\Big),
\end{align}
where $C_{\sigma_1,\lambda}$ is independent of $\varepsilon$ and $\delta$.

\noindent By \eqref{eq-mass-dec}, we have
\begin{align}\label{eq-1110-8}
\sup_{t\in[0,T]}\|u_\varepsilon(t)-u_\delta(t)\|_H^2
\leq4\|u_0\|_H^2\quad\text{almost surely}.
\end{align}
For any $K>0$, we split the expectation as follows:
\begingroup\small
\begin{align}\label{eq-1110-7}
\mathbb E\sup_{t\in[0,T]}\|u_\varepsilon(t)-u_\delta(t)\|_H^2
&=\mathbb E\Big[\sup_{t\in[0,T]} \|u_\varepsilon(t)-u_\delta(t)\|_H^2 \mathbf{1}_{\left\{\int_0^T \left(\|u_\varepsilon(s)\|_{L^\infty(M)}^{2\sigma_1}
+\|u_\delta(s)\|_{L^\infty(M)}^{2\sigma_1}\right)\,ds\leq K
\right\}}\Big]\nonumber\\
&\quad+\mathbb E\Big[\sup_{t\in[0,T]} \|u_\varepsilon(t)-u_\delta(t)\|_H^2
\mathbf{1}_{\left\{\int_0^T \left(\|u_\varepsilon(s)\|_{L^\infty(M)}^{2\sigma_1} +\|u_\delta(s)\|_{L^\infty(M)}^{2\sigma_1}\right)\,ds>K
\right\}}\Big].
\end{align}
\endgroup
Using \eqref{eq-1110-6} on the first term of \eqref{eq-1110-7},
and \eqref{eq-1110-8} , Markov's inequality, and
\eqref{est-L-infty-mani} on the second term, we obtain
\begingroup\small
\begin{align*}
&\mathbb E\sup_{t\in[0,T]}
\|u_\varepsilon(t)-u_\delta(t)\|_H^2\\
&\leq C e^{C_{\sigma_1,\lambda}K}
\Big[ \|u_0\|_H^{2-2\alpha} (\varepsilon^{\alpha/2}+\delta^{\alpha/2})
\mathbf1_{\{0<\alpha<1/2\}}
+\|u_0\|_H
(\varepsilon^{(1-\alpha)/2}+\delta^{(1-\alpha)/2})
\mathbf1_{\{1/2\leq\alpha<1\}}
\Big]\\
&\quad+\frac{4\|u_0\|_H^2}{K}\mathbb E\int_0^T
\left(\|u_\varepsilon(s)\|_{L^\infty(M)}^{2\sigma_1}
+\|u_\delta(s)\|_{L^\infty(M)}^{2\sigma_1}\right)\,\d s\\
&\leq Ce^{C_{\sigma_1,\lambda}K}
\Big[ \|u_0\|_H^{2-2\alpha} (\varepsilon^{\alpha/2}+\delta^{\alpha/2})
\mathbf1_{\{0<\alpha<1/2\}}
+\|u_0\|_H
(\varepsilon^{(1-\alpha)/2}+\delta^{(1-\alpha)/2})
\mathbf1_{\{1/2\leq\alpha<1\}}
\Big]
+\frac{8C'_{\sigma_1,T}\|u_0\|_H^2}{K},
\end{align*}
\endgroup
where all constants $C,C_{\sigma_1,\lambda},C'_{\sigma_1,T}$ may depend on $T$ and the fixed parameters, but are independent of $\varepsilon,\delta$, and $K$.

Since $0<\alpha<1$, letting $\varepsilon,\delta\downarrow0$ with $K$ fixed gives
\begin{align*}
\limsup_{\varepsilon,\delta\downarrow0}
\mathbb E\sup_{t\in[0,T]}
\|u_\varepsilon(t)-u_\delta(t)\|_H^2
\leq\frac{8C'_{\sigma_1,T}\|u_0\|_H^2}{K}.
\end{align*}
Letting $K\to\infty$, we conclude that
\begin{align*}
\lim_{\varepsilon,\delta\downarrow0}
\mathbb E\sup_{t\in[0,T]}
\|u_\varepsilon(t)-u_\delta(t)\|_H^2=0.
\end{align*}
Hence $\{u_\varepsilon\}_{0<\varepsilon<1}$ is Cauchy in
$L^2(\Omega;C([0,T];H))$.

\textbf{Step 2.} By the Cauchy property established in Step 1 and the completeness of $L^2(\Omega;C([0,T];H))$, there exists
$u\in L^2(\Omega;C([0,T];H))$ such that
\begin{equation}\label{Th-proof-con-L2}
u_\varepsilon\to u\quad\text{in }L^2(\Omega;C([0,T];H)) \quad\text{as }\varepsilon\downarrow0.
\end{equation}
Since each $u_\varepsilon$ is adapted and $u_\varepsilon(0)=u_0$, the limit $u$ has an adapted continuous version with $u(0)=u_0$.

By \eqref{Th-proof-con-L2}, choose a sequence $\varepsilon_n\downarrow0$ such that
$u_{\varepsilon_n}\to u$ almost surely in $C([0,T];H)$. The lower semicontinuity of the $H^1(M)$ norm, with respect to convergence in $H$, Fatou's lemma, and
\eqref{eq-720-1} then yield
\begin{align}\label{eq-uni-H1-u}
\mathbb E\sup_{t\in[0,T]}\|u(t)\|_{H^1(M)}^R
&\leq\liminf_{n\to\infty} \mathbb E\sup_{t\in[0,T]} \|u_{\varepsilon_n}(t)\|_{H^1(M)}^R
\leq C_{R,T},
\qquad 1\leq R<\infty.
\end{align}
Hence we infer 
$\sup_{t\in[0,T]}\|u(t)\|_{H^1(M)}<\infty$ almost surely.
For any sequence $t_n\to t$, continuity in $H$ gives
$u(t_n)\to u(t)$ in $H$. The $H^1$ bound implies that every subsequence of
$\{u(t_n)\}$ has a further subsequence converging weakly
in $H^1(M)$, whose limit must be $u(t)$ by the convergence
in $H$.   
Thus $u(t_n)\rightharpoonup u(t)$ in $H^1(M)$, proving
$u\in C_w([0,T];H^1(M))$ almost surely.
The estimates \eqref{eq-720-1} and \eqref{eq-uni-H1-u}
with $R=2$ give
\begin{align*}
\sup_{0<\varepsilon<1}
\|u_\varepsilon-u\|_{L^2(\Omega;L^\infty(0,T;H^1(M)))}
\leq C_T.
\end{align*}
Together with \eqref{Th-proof-con-L2}, this implies
\begin{equation}\label{Th-proof-con--weak-H1}
u_\varepsilon\rightharpoonup^*u
\quad\text{in }L^2(\Omega;L^\infty(0,T;H^1(M)))
\quad\text{as }\varepsilon\downarrow0.
\end{equation}
Indeed, first suppose that
$\Phi\in L^2(\Omega;L^1(0,T;H))$.
By the Cauchy--Schwarz inequality and
\eqref{Th-proof-con-L2},
\begin{align*}
&\Big|\mathbb E\int_0^T
(\Phi(t),u_\varepsilon(t)-u(t))_H\,\d t\Big|
\leq
\Big[\mathbb E\Big(
\int_0^T\|\Phi(t)\|_H\,\d t\Big)^2\Big]^{1/2}
\Big[\mathbb E\sup_{t\in[0,T]}
\|u_\varepsilon(t)-u(t)\|_H^2\Big]^{1/2}
\longrightarrow0.
\end{align*}
For a general
$\Phi\in L^2(\Omega;L^1(0,T;H^{-1}(M)))$,
the density of $H$ in $H^{-1}(M)$ allows us to choose
$\Phi_\ell\in L^2(\Omega;L^1(0,T;H))$ such that
\begin{align*}
\|\Phi_\ell-\Phi\|_{L^2(\Omega;L^1(0,T;H^{-1}(M)))}
\rightarrow0
\quad\text{as }\ell\to\infty.
\end{align*}
The uniform bound above yields
\begin{align*}
\Big|\mathbb E\int_0^T
\langle\Phi(t),u_\varepsilon(t)-u(t)\rangle_{H^{-1},H^1}
\,\d t\Big|
&\lesssim
\Big|\mathbb E\int_0^T
(\Phi_\ell(t),u_\varepsilon(t)-u(t))_H\,\d t\Big|
+\|\Phi-\Phi_\ell\|_{L^2(\Omega;L^1(0,T;H^{-1}(M)))}.
\end{align*}
For fixed $\ell$, the first term tends to zero as
$\varepsilon\downarrow0$.
Letting subsequently $\ell\to\infty$ proves
\eqref{Th-proof-con--weak-H1}.

\noindent Moreover, passing to the limit along the same subsequence in
\eqref{eq-mass-dec}, we obtain
\begin{align}\label{mass-bound-1}
  \sup_{t\in[0,T]}\|u(t)\|_H\leq\|u_0\|_H
\quad\text{almost surely}.
\end{align}
Consequently, \eqref{eq-mass-dec},
\eqref{mass-bound-1}, and \eqref{Th-proof-con-L2} imply
\begin{align}\label{Th-proof-con-LR}
u_\varepsilon\to u
\quad\text{in }L^R(\Omega;C([0,T];H)),
\qquad 1\leq R<\infty.
\end{align}
The convergence \eqref{Th-proof-con-LR}, together with
the $H^1$ moment bounds \eqref{eq-720-1} and
\eqref{eq-uni-H1-u}, will be used in Step~4
to pass to the limit in the power nonlinearities.

\medskip

\textbf{Step 3.} Now we shall prove for all $t \in [0,T]$
\begin{align}\label{TH-proof-g-epsilon-con}
 g_{\varepsilon}(u_{\varepsilon}) \rightarrow  g(u) \text { in } L^2(\Omega;L^{\infty}(0,T;L^2(M))) \quad \text { as } \varepsilon \downarrow 0.
\end{align}

\noindent Note that $$\Big| \frac{u_\vep}{\left(|u_\vep|^2 + \vep\right)^{\alpha / 2}} \Big|^{\frac{2}{1-\alpha}} \leq |u_\vep|^2,$$
so:
$$\Big\| \frac{u_\vep(t)}{\left(|u_\vep(t)|^2 + \vep\right)^{\alpha / 2}} \Big\|_{L^{\frac{2}{1-\alpha}}(M)} \leq \|u_\vep(t)\|_H^{1-\alpha} \leq \|u_0\|_H^{1-\alpha}.$$

\noindent Hence  the function $\frac{u_\vep}{\left(|u_\vep|^2 + \vep\right)^{\alpha / 2}}$ is uniformly bounded in $L^\infty(0,T, L^{\frac{2}{1-\alpha}}(M))$ for $0 < \alpha < 1$.
By \eqref{eq-311} and \eqref{eq-501},
\begin{align*}
|g_\varepsilon(u_\varepsilon(t))-g(u(t))|
&\leq3|u_\varepsilon(t)-u(t)|^{1-\alpha}+
\begin{cases}
|u_\varepsilon(t)|^{1-2\alpha}\varepsilon^{\alpha/2},
&0<\alpha<1/2,\\
\varepsilon^{(1-\alpha)/2},&1/2\leq\alpha<1.
\end{cases}
\end{align*}
       By H\"older's inequality and Jensen's inequality,
\begin{align*}
 \mathbb E\sup_{t\le T}
 \|g_\varepsilon(u_\varepsilon(t))-g(u(t))\|_H^2
 &\le C\varepsilon^\alpha\mathbf1_{\{0<\alpha<1/2\}}
 +C\varepsilon^{1-\alpha}\mathbf1_{\{1/2\leq \alpha<1\}}\\
 &\quad+C|M|^\alpha
 \Big(\mathbb E\sup_{t\le T}\|u_\varepsilon(t)-u(t)\|_H^2\Big)^{1-\alpha}
 \longrightarrow0.
\end{align*}

\textbf{Step 4.} In this step, we shall verify that
\begin{align}\label{eq-9-4-1}
 f_1(u_{\varepsilon}) \rightarrow  f_1(u) \text { in } L^2(\Omega;L^{\infty}(0,T;L^2(M))) \quad \text { as } \varepsilon \downarrow 0.
\end{align}
and
\begin{align}\label{eq-9-4-2}
 f_2(u_{\varepsilon}) \rightarrow  f_2(u) \text { in } L^2(\Omega;L^{\infty}(0,T;L^2(M))) \quad \text { as } \varepsilon \downarrow 0.
\end{align}

The case $\sigma=0$ follows directly from \eqref{Th-proof-con-L2}.
For $\sigma>0$, choose $r_1,r_2\in(2,\infty)$ such that
$2\sigma r_1\geq1$ and
$\frac1{r_1}+\frac1{r_2}=\frac12$.
The same pointwise estimate as in
\eqref{eq-f1-pointwise-difference} gives
\begin{align*}
\big||u_\varepsilon|^{2\sigma}u_\varepsilon
-|u|^{2\sigma}u\big|
\leq C_\sigma
\big(|u_\varepsilon|^{2\sigma}+|u|^{2\sigma}\big)
|u_\varepsilon-u|.
\end{align*}
Taking the $L^2$-norm over $M$, applying H\"older's
inequality, we obtain
\begin{align*}
\big\||u_\varepsilon|^{2\sigma}u_\varepsilon
-|u|^{2\sigma}u\big\|_H^2
&\leq C_\sigma
\big(\|u_\varepsilon\|_{L^{2\sigma r_1}(M)}^{4\sigma}
+\|u\|_{L^{2\sigma r_1}(M)}^{4\sigma}\big)
\|u_\varepsilon-u\|_{L^{r_2}(M)}^2.
\end{align*}
Applying H\"older's inequality on $\Omega$ with exponents
$p_1,q_1>1$ satisfying $\frac1{p_1}+\frac1{q_1}=1$, we have
\begin{align}\label{eq-1017-1}
&\mathbb E\sup_{t\in[0,T]}
\big\||u_\varepsilon|^{2\sigma}u_\varepsilon-|u|^{2\sigma}u\big\|_H^2\nonumber\\
&\lesssim
\Big(\mathbb E\sup_{t\in[0,T]}
\big(\|u_\varepsilon\|_{L^{2\sigma r_1}(M)}^{4\sigma p_1}
+\|u\|_{L^{2\sigma r_1}(M)}^{4\sigma p_1}\big)\Big)^{1/p_1}
\Big(\mathbb E\sup_{t\in[0,T]} \|u_\varepsilon-u\|_{L^{r_2}(M)}^{2q_1}\Big)^{1/q_1}.
\end{align}
 For dimensions $d=1, 2$, the Sobolev embedding theorem ensures that $H^1(M) \hookrightarrow L^{2\sigma r_1}(M)$ continuously for any finite $r_1\ge 2$. Meanwhile, by the Gagliardo--Nirenberg inequality with interpolation parameter $\theta=d(1/2-1/r_2)=d/r_1\in(0,1)$ and H\"older's inequality on $\Omega$ with conjugate exponents $1/(1-\theta)$ and $1/\theta$, we obtain
\begin{align*}
\mathbb E\sup_{t\in[0,T]}
\|u_\varepsilon(t)-u(t)\|_{L^{r_2}(M)}^{2q_1}
&\leq C\mathbb E\Big[\sup_{t\in[0,T]}\|u_\varepsilon(t)-u(t)\|_H^{2q_1(1-\theta)}
\sup_{t\in[0,T]}\|u_\varepsilon(t)-u(t)\|_{H^1(M)}^{2q_1\theta}
\Big]\\
&\leq C\Big(\mathbb E\sup_{t\in[0,T]}\|u_\varepsilon(t)-u(t)\|_H^{2q_1}\Big)^{1-\theta}\Big(\mathbb E\sup_{t\in[0,T]}
\|u_\varepsilon(t)-u(t)\|_{H^1(M)}^{2q_1}\Big)^\theta\\
&\leq C\Big(\mathbb E\sup_{t\in[0,T]}\|u_\varepsilon(t)-u(t)\|_H^{2q_1}\Big)^{1-\theta}\longrightarrow0
\quad\text{as }\varepsilon\downarrow0,
\end{align*}
where the last inequality follows from \eqref{eq-720-1} and \eqref{eq-uni-H1-u},
and the convergence follows from \eqref{Th-proof-con-LR}.

Consequently, we conclude that
\begin{align*}
\lim_{\varepsilon\downarrow0}
\mathbb E\sup_{t\in[0,T]}
\big\||u_\varepsilon|^{2\sigma}u_\varepsilon-|u|^{2\sigma}u\big\|_H^2=0.
\end{align*}
Taking $\sigma=\sigma_1$ proves \eqref{eq-9-4-1}.
Taking $\sigma=\sigma_2$, including the case $\sigma_2=0$
treated above, proves \eqref{eq-9-4-2}.

\medskip

\textbf{Step 5.}  In this step, we shall verify that the process $u$ satisfies \eqref{eq-main-solution} in $H^{-1}(M)$ $\mathbb{P}$-a.s.

     Let $w_\varepsilon=u_\varepsilon-u$. We have
\begin{align}\label{eq-1110-10}
  \mathbb E\sup_{t\le T}\Big\|\int_0^t\Delta w_\varepsilon(s)\d s
 \Big\|_{H^{-2}}^2
 \le C T^2\mathbb E\sup_{s\le T}\|w_\varepsilon(s)\|_H^2\to0.
\end{align}
Also, Burkholder-Davis-Gundy inequality gives
\begin{align}\label{eq-1110-11}
 \mathbb E\sup_{t\le T}\Big\|\sum_m\int_0^t
 e_mw_\varepsilon(s)\,\d\beta_m(s)\Big\|_H^2
 \le4K_e T\mathbb E\sup_{s\le T}\|w_\varepsilon(s)\|_H^2\to0.
\end{align}
Using $\mu=\frac12\sum_{m=1}^{\infty}e_m^2$, Assumption~\ref{ass-noise}, the Cauchy--Schwarz inequality, and \eqref{Th-proof-con-L2}, we obtain
\begin{align}\label{eq-1110-9}
\mathbb E\sup_{t\in[0,T]}\Big\|\int_0^t\mu\big(u_\varepsilon(s)-u(s)\big)\,\d s\Big\|_H^2
&\leq T\mathbb E\int_0^T\|\mu(u_\varepsilon(s)-u(s))\|_H^2\,\d s\nonumber\\
&\leq\frac{T^2}{4}\Big(\sum_{m=1}^{\infty}\|e_m\|_{L^\infty(M)}^2\Big)^2
\mathbb E\sup_{s\in[0,T]}\|u_\varepsilon(s)-u(s)\|_H^2 \nonumber\\
&\leq\frac{K_e^2T^2}{4}\mathbb E\sup_{s\in[0,T]}\|u_\varepsilon(s)-u(s)\|_H^2
\longrightarrow0.
\end{align}
Combining \eqref{Th-proof-con-L2}, the nonlinear convergence results \eqref{TH-proof-g-epsilon-con}, \eqref{eq-9-4-1},
and \eqref{eq-9-4-2}, and the preceding estimates \eqref{eq-1110-10}, \eqref{eq-1110-11} and \eqref{eq-1110-9},  we pass to the limit in the integral formulation of \eqref{app-main-Eq-1}  in
$L^2(\Omega;C([0,T];H^{-2}(M)))$.

This yields,  almost surely  for all $t\in[0,T]$,
\begin{align}\label{eq-int-iden-1110-1}
u(t)&=u_0+\int_0^t\big[ \mathrm i\Delta u(s)-\mathrm i\lambda f_1(u(s))
-af_2(u(s))-(\gamma+\mathrm i\eta)g(u(s))-\mu u(s) \big]\,\d s \nonumber\\
&\quad -\mathrm i\sum_{m=1}^{\infty}\int_0^t e_mu(s)\,\d\beta_m(s).
\end{align}

We now verify that this identity also holds in $H^{-1}(M)$. By \eqref{eq-uni-H1-u}, the paths of $u$ are bounded in $H^1(M)$ almost surely. Since $\Delta:H^1(M)\to H^{-1}(M)$ is bounded, the map $t\mapsto\int_0^t\Delta u(s)\,\d s$ has continuous $H^{-1}(M)$ paths. Moreover, Steps~3--4 and the boundedness of $\mu$ give
\begin{align*}
f_1(u),\,f_2(u),\,g(u),\,\mu u
\in L^1(0,T;H)
\quad\text{almost surely},
\end{align*}
so their time integrals have continuous $H$-valued paths. The stochastic integral also has a continuous $H$-valued version by Assumption~\ref{ass-noise} and  \eqref{mass-bound-1}. Thus both sides have continuous $H^{-1}(M)$ paths.
The injectivity of the embedding $H^{-1}(M)\hookrightarrow H^{-2}(M)$ therefore implies that the identity holds in $H^{-1}(M)$ $\mathbb P$-almost surely for every $t\in[0,T]$.

\medskip

\textbf{Step 6: Uniqueness.}
Let $u$ and $v$  be two solutions  in the sense of Definition~\ref{defi-solu-weak}, on the same stochastic basis, driven by the same Brownian motions and with initial value $u_0$.
Set $w=u-v$. Following the Yosida approximation argument in the proof of Proposition \ref{prop-idenentiy-mass} (see also the proof of  \cite[Proposition~6.5]{BHW2019}), we apply the It\^o lemma to
$\frac12\|J_\rho w(t)\|_H^2$, with localization if necessary,
and then let $\rho\to\infty$.
This yields, almost surely for all $t\in[0,T]$
\begin{align*}
\frac12\|w(t)\|_H^2
&=-\int_0^t\big(\mathrm i\lambda[f_1(u(s))-f_1(v(s))],w(s)\big)_H\,\d s-a\int_0^t\big(f_2(u(s))-f_2(v(s)),w(s)\big)_H\,\d s\\
&\quad-\int_0^t\big((\gamma+\mathrm i\eta)
[g(u(s))-g(v(s))],w(s)\big)_H\,\d s\\
&\leq C_{\sigma_1,\lambda}\int_0^t
\big(\|u(s)\|_{L^\infty(M)}^{2\sigma_1}
+\|v(s)\|_{L^\infty(M)}^{2\sigma_1}\big)\|w(s)\|_H^2\,\d s ,
\end{align*}
where in the last inequality we used similar arguments as given in \eqref{eq-913-1} and \eqref{eq-1110-12}.

\noindent Applying Corollary~\ref{cor-L-infty-sol} to both $u$ and $v$, we have
\begin{align*}
\int_0^T\left(\|u(s)\|_{L^\infty(M)}^{2\sigma_1}+\|v(s)\|_{L^\infty(M)}^{2\sigma_1}\right)\,\d s<\infty\quad\mathbb P\text{-almost surely}.
\end{align*}
Since $w(0)=0$, Gronwall's inequality and the continuity of $H$-valued paths of $u$ and $v$ yield
\begin{align*}
\mathbb P\bigl(u(t)=v(t)\text{ for all }t\in[0,T]\bigr)=1.
\end{align*}

\textbf{Step 7:  Exponential decay and finite time  extinction.}
For each $n\in\mathbb N$, apply Steps~1--6 on $[0,n]$ on the same stochastic basis, with the same Brownian motions and initial value $u_0$, and denote the resulting solution by $u^{(n)}$. If $m>n$, the restriction of $u^{(m)}$ to $[0,n]$
solves the same equation as $u^{(n)}$. Pathwise uniqueness from Step~6 therefore gives
\begin{align*}
\mathbb P\bigl(u^{(m)}(t)=u^{(n)}(t) \text{ for all }t\in[0,n] \bigr)=1.
\end{align*}
Consequently, there exists $\Omega_0\in\mathcal F$ with $\mathbb P(\Omega_0)=1$ such that, for every $\omega\in\Omega_0$ and $n\in\mathbb N$,
\begin{align*}
u^{(n)}(\cdot,\omega)\in C([0,n];H)\cap C_w([0,n];H^1(M)),
\qquad u^{(n)}(0,\omega)=u_0,
\end{align*}
and the integral identity \eqref{eq-int-iden-1110-1},
with $u$ replaced by $u^{(n)}$, holds in $H^{-1}(M)$
for every $t\in[0,n]$, and
\begin{align*}
u^{(m)}(t,\omega)=u^{(n)}(t,\omega) \quad\text{for all }m>n \text{ and }t\in[0,n].
\end{align*}
For $\omega\in\Omega_0$ and $t\geq0$, define
\begin{align*}
u(t,\omega):=u^{(n)}(t,\omega),
\qquad n\in\mathbb N,\quad  t\leq n.
\end{align*}
The consistency above makes this definition independent
of the choice of $n$.
On $\Omega\setminus\Omega_0$, set $u(t)=u_0$.
Since the filtration satisfies the usual conditions,
this modification preserves adaptedness.

For every $T>0$, choose an integer $n\geq T$.
Since $u=u^{(n)}$ on $[0,T]$ almost surely, we have
\begin{align*}
u\in C([0,T];H)\cap C_w([0,T];H^1(M))
\quad\text{almost surely}.
\end{align*}
Moreover, the estimate \eqref{eq-uni-H1-u} gives
\begin{align*}
\mathbb E\sup_{t\in[0,T]}\|u(t)\|_{H^1(M)}^R
\leq C_{R,T},
\qquad 1\leq R<\infty.
\end{align*}
The integral identity \eqref{eq-int-iden-1110-1} also holds in $H^{-1}(M)$ almost surely  for all $t\in[0,T]$.

Thus $u$ is a global solution, and Step~6 ensures
its pathwise uniqueness.

        Finally, we establish the exponential decay estimate
\eqref{eq-expo} for the global solution $u$.
Choose $\kappa>0$ no larger than either of the decay
rates in \eqref{expo-decay-H1} and
\eqref{exp-dec-L2-vep}, so that both estimates hold
with the exponential factor $e^{-\kappa t}$.

For each fixed $t\geq0$, choose $T>t$.
By \eqref{Th-proof-con-L2}, there exists a sequence
$\varepsilon_j\downarrow0$ such that
$u_{\varepsilon_j}\to u$ almost surely in $C([0,T];H)$.
Lower semicontinuity, Fatou's lemma, and
\eqref{expo-decay-H1} together with
\eqref{exp-dec-L2-vep} therefore give
\begin{align}\label{proof-exp-dec-1}
\mathbb E\|u(t)\|_{H^1(M)}^2
&\leq\liminf_{j\to\infty}
\mathbb E\|u_{\varepsilon_j}(t)\|_{H^1(M)}^2
\leq Ce^{-\kappa t},
\end{align}
where $C$ is independent of $t$.
Thus \eqref{eq-expo} holds in both dimensions.

Let us recall the definition \eqref{eqn-tau_eps} of the extinction time
\begin{equation*}
\tau_e \coloneqq \inf\{t\geq0:\|u(t)\|_H=0\}.
\end{equation*}
Since $\|u(t)\|_H$ is a continuous $\mathbb{R}$-valued process, we infer that
 $\tau_e$ is a stopping time. If $u_0=0$, then the constant process $u=0$, is a solution to our problem and therefore
 the theorem is proven in this case. So we can assume that $u_0 \not=0 $, i.e.
  $\|u_0\|_H>0$. Applying the It\^o lemma  to $\|J_{\rho} u\|_H^2$, 
 and passing to the limit, as in the proof of Proposition~\ref{prop-idenentiy-mass} (see also \cite{BHW2019}), we obtain, almost surely for all $t\geq0$,
\begin{align}\label{eq-mass-identity-u}
    \|u(t)\|_H^2 +2a\int_0^t\|u(r)\|_{L^{2\sigma_2+2}}^{2\sigma_2+2}\,dr +2\gamma\int_0^t\|u(r)\|_{L^{2-\alpha}}^{2-\alpha}\,\d r
=\|u_0\|_H^2.
\end{align}
 Consequently, $t\mapsto\|u(t)\|_H^2$ is absolutely continuous on every bounded time interval and is nonincreasing. For $0<\rho<1$ and $\delta>0$, the scalar chain rule gives
\begin{align}\label{Ito-L-2-pth}
(\delta+\|u(t\wedge\tau_e)\|_H^2)^{\rho/2}
&=(\delta+\|u_0\|_H^2)^{\rho/2}-\rho\int_0^{t\wedge\tau_e}
\frac{a\|u(r)\|_{L^{2\sigma_2+2}}^{2\sigma_2+2}
+\gamma\|u(r)\|_{L^{2-\alpha}}^{2-\alpha}}{(\delta+\|u(r)\|_H^2)^{1-\rho/2}}\,\d r.
\end{align}

The cases $d=1$ and $d=2$ are treated separately.

\vspace{2mm}
\noindent\textbf{(i) Case $d=1$:} Recall Gagliardo-Nirenberg inequality,
\begin{align*}
\|v\|_{L^2} \leq C_0\left(\|v\|_{L^{2-\alpha}}^{2-\alpha}\right)^{\frac{2}{4-\alpha}}\left(\|v\|_{H^1}\right)^{\frac{\alpha}{4-\alpha}}, \quad \forall v\in H^1(M).
\end{align*}
We apply Young's inequality to obtain, for $\epsilon>0$,
$$\|v\|_{L^2}^{2-\frac{\alpha}{2}} \leq \epsilon \|v\|_{L^{2-\alpha}}^{2-\alpha} + C_\epsilon \|v\|_{H^1}^{\frac{\alpha}{2-\alpha}} \|v\|_{L^2}^{2-\frac{\alpha}{2}}.$$
It follows that
$$-\|v\|_{L^{2-\alpha}}^{2-\alpha} \leq -\frac1{\epsilon}\|v\|_{L^2}^{2-\frac{\alpha}{2}} + \frac{C_\epsilon }{\epsilon }\|v\|_{H^1}^{\frac{\alpha}{2-\alpha}} \|v\|_{L^2}^{2-\frac{\alpha}{2}}.$$

\noindent Take $\rho=\frac\alpha2$. Then \eqref{Ito-L-2-pth} leads to
\begin{align}\label{Ito-L-2-pth-d-1}
(\delta+\|u(t\wedge\tau_e)\|^2_{H})^{\frac{\rho}2}\leq &  (\delta+\|u_0\|^2_{H})^{\frac{\rho}2}  -\int_0^{t\wedge\tau_e} \frac{\gamma \rho}{\epsilon}\frac{\|u(s)\|_{H}^{2-\rho}}{(\delta+\|u(s)\|_{H}^2)^{1-\frac{\rho}2}}\d s\nonumber\\
&+\frac{\gamma \rho  C_\epsilon}{\epsilon}\int_0^{t\wedge\tau_e} \frac{ \|u(s)\|_{H^1}^{\frac{\alpha}{2-\alpha}} \|u(s)\|_{H}^{2-\rho}   }{(\delta+\|u(s)\|_{H}^2)^{1-\frac{\rho}2}}\d s.
\end{align}
For $s<\tau_e$, we have $\|u(s)\|_H>0$ and $\|u(s)\|_H^{2-\rho}/(\delta+\|u(s)\|_H^2)^{1-\rho/2}$ belongs to $(0,1)$  and tends to $1$ as $\delta\downarrow0$. Since $0<\alpha/(2-\alpha)<1$, we also have
$\|u(s)\|_{H^1}^{\alpha/(2-\alpha)}\leq1+\|u(s)\|_{H^1}^2$.
Thus, by \eqref{eq-uni-H1-u} and
\eqref{mass-bound-1}, we may apply Lebesgue DCT  on each finite time interval.

\noindent  Letting $\delta\downarrow0$ in \eqref{Ito-L-2-pth-d-1} and taking expectations, we obtain
\begin{align*}
0\leq\mathbb E\|u(t\wedge\tau_e)\|_H^\rho
&\leq\|u_0\|_H^\rho-\frac{\gamma\rho}{\epsilon}\mathbb E(t\wedge\tau_e)+\frac{\gamma\rho C_\epsilon}{\epsilon}\int_0^t\mathbb E\|u(r)\|_{H^1}^{\frac{\alpha}{2-\alpha}}\,\d r.
\end{align*}
Rearranging and dividing by $\gamma\rho/\epsilon>0$ gives
\begin{align}\label{eq-1110-13}
   \E(t\wedge\tau_e)
\leq\frac{\epsilon}{\gamma\rho}\|u_0\|_H^\rho
+C_\epsilon\int_0^t
\mathbb E\|u(r)\|_{H^1}^{\frac{\alpha}{2-\alpha}}\,\d r.
\end{align}
Since $0<\alpha<1$, Jensen's inequality and the exponential estimate  in \eqref{proof-exp-dec-1} yield
\begin{align*}
\int_0^\infty\E\|u(r)\|_{H^1}^{\frac{\alpha}{2-\alpha}}\,dr
&\leq\int_0^\infty \left(\E\|u(r)\|_{H^1}^2\right)^{\frac{\alpha}{2(2-\alpha)}}\,\d r\leq C^{\frac{\alpha}{2(2-\alpha)}} \int_0^\infty e^{-\frac{\kappa\alpha}{2(2-\alpha)}r}\,\d r
=\frac{2(2-\alpha)}{\kappa\alpha} C^{\frac{\alpha}{2(2-\alpha)}}<\infty.
\end{align*}

Letting $t\to\infty$ in \eqref{eq-1110-13} and applying monotone convergence, we conclude that $\mathbb E\tau_e<\infty$, and hence $\mathbb P(\tau_e<\infty)=1$.

\vspace{2mm}
\noindent
\textbf{(ii) Case $d=2$:} Under the assumptions on $\alpha$ and $\sigma_1$, we can choose $0<\nu<\frac12-\alpha$ and an admissible pair $(q,p)$ such that
\begin{equation}\label{d2-par}
 2<q<\frac1{\alpha+\nu},\qquad
 p=\frac{2q}{q-2},\qquad
 s=1-\alpha-\nu-\frac1q.
\end{equation}
Since $p>2$, we have $H^{s,p}(M)\hookrightarrow W^{s,p}(M)$.
For $0<s<1$ and $s>2/p$, applying the fractional Sobolev--Morrey embedding \cite[Theorem~8.2]{DNPV2012} applied in local charts with a partition of unity, we obtain
\begin{align*}
W^{s,p}(M)
\hookrightarrow C^{s-2/p}(M).
\end{align*}

\noindent Take
\begin{equation}\label{d2repair:rho}
 \rho=\frac{\alpha[1-q(\alpha+\nu)]}{q+3-q(\alpha+\nu)}.
\end{equation}
Since $1-q(\alpha+\nu)>0$ and
$q+3-q(\alpha+\nu)=q+2+[1-q(\alpha+\nu)]$,
we have
\[
 0<\rho<\alpha<\frac12<1.
\]

Set $\theta=\frac{\alpha-\rho}{2-\rho}\in(0,1) $.

Applying \eqref{emb-103} to $H^1(M)=H^{1,2}(M)$
and $H^{s,p}(M)$ with interpolation parameter
$q/(q+2)$, we obtain
\begin{align*}
\|u\|_{H^{b,\ell}(M)}
\leq C
\|u\|_{H^1(M)}^{2/(q+2)}
\|u\|_{H^{s,p}(M)}^{q/(q+2)},
\end{align*}
where
\begin{align*}
b=\frac{2+qs}{q+2},
\qquad
\frac1\ell
=\frac{2}{q+2}\frac12
+\frac{q}{q+2}\frac1p.
\end{align*}

Moreover,
$b-2/\ell=[1-q(\alpha+\nu)]/(q+2)>0$, and the choice
\eqref{d2repair:rho} gives
\begin{align*}
   \frac12=\frac{1-\theta}{2-\alpha}
+\theta\left(\frac1\ell-\frac b2\right).
\end{align*}
The Gagliardo--Nirenberg inequality  between $L^{2-\alpha}(M)$ and $H^{b,\ell}(M)$ therefore gives
\begin{align}\label{eq:GN}
\|u\|_H
\leq C_0\|u\|_{L^{2-\alpha}}^{1-\theta}
\|u\|_{H^1}^{\frac{2\theta}{q+2}}
\|u\|_{H^{s,p}}^{\frac{q\theta}{q+2}}.
\end{align}

Since $(2-\rho)(1-\theta)=2-\alpha$, \eqref{eq:GN} gives
\begin{align*}
\|u\|_H^{2-\rho}
\leq C\|u\|_{L^{2-\alpha}}^{2-\alpha}
\left(\|u\|_{H^1}\|u\|_{H^{s,p}}^{q/2}\right)^{
\frac{2(\alpha-\rho)}{q+2}}.
\end{align*}
Raising both sides to the power $\frac{q+2}{q+2+2(\alpha-\rho)}$ and multiplying by $\|u\|_H^{\frac{2(\alpha-\rho)(2-\rho)}{q+2+2(\alpha-\rho)}}$,
we obtain, by Young's inequality,
\begin{align*}
\|u\|_H^{2-\rho}
	&\leq C^{\frac{q+2}{q+2+2(\alpha-\rho)}} \|u\|_{L^{2-\alpha}}^{ \frac{(2-\alpha)(q+2)}{q+2+2(\alpha-\rho)}} \left(\|u\|_{H^1}\|u\|_{H^{s,p}}^{q/2}
	\|u\|_H^{2-\rho}\right)^{\frac{2(\alpha-\rho)}{q+2+2(\alpha-\rho)}}\\
	&\leq\epsilon\|u\|_{L^{2-\alpha}}^{2-\alpha}+C_\epsilon\|u\|_{H^1}\|u\|_{H^{s,p}}^{q/2}\|u\|_H^{2-\rho},
\end{align*}
for every $\epsilon>0$.
  Dividing by $\epsilon > 0$ and rearranging, equivalently, we have
\begin{align}\label{eq-dam-est-1}
    -\|u\|_{L^{2-\alpha}(M)}^{2-\alpha} \leq -\frac1{\epsilon}\|u\|_H^{2-\rho} + \frac{C_\epsilon}{\epsilon} \|u\|_{H^1(M)} \|u\|_{H^{s,p}(M)}^{\frac{q}2} \|u\|_H^{2-\rho}.
\end{align}
Substitute \eqref{eq-dam-est-1} into  \eqref{Ito-L-2-pth},  we deduce that
\begin{align}\label{Ito-L-2-pth-1}
(\delta+\|u(t\wedge\tau_e)\|^2_{H})^{\frac{\rho}2}\leq &  (\delta+\|u_0\|^2_{H})^{\frac{\rho}2}  -\int_0^{t\wedge\tau_e} \frac{\gamma \rho}{\epsilon}\frac{\|u(r)\|_{H}^{2-\rho}}{(\delta+\|u(r)\|_{H}^2)^{1-\frac{\rho}2}}\d r\nonumber\\
&+\frac{\gamma \rho  C_\epsilon}{\epsilon}\int_0^{t\wedge\tau_e} \frac{ \|u(r)\|_{H^1(M)}\|u(r)\|_{H^{s,p}(M)}^{\frac{q}2} \|u(r)\|_{H}^{2-\rho}   }{(\delta+\|u(r)\|_{H}^2)^{1-\frac{\rho}2}}\d r.
\end{align}

Fix $t>0$. By \eqref{Th-proof-con-L2}, choose a sequence
$\varepsilon_n\downarrow0$ such that
$u_{\varepsilon_n}\to u$ almost surely in $C([0,t];H)$.
Thus, almost surely, $u_{\varepsilon_n}(r)\to u(r)$
in $H$ for every $r\in[0,t]$.
The lower semicontinuity of the Sobolev norms gives
\begin{align*}
\|u(r)\|_{H^1(M)}^2
&\leq\liminf_{n\to\infty}
\|u_{\varepsilon_n}(r)\|_{H^1(M)}^2,\\
\|u(r)\|_{H^{s,p}(M)}^q
&\leq\liminf_{n\to\infty}
\|u_{\varepsilon_n}(r)\|_{H^{s,p}(M)}^q.
\end{align*}
Applying Fatou's lemma and using
\eqref{eq-uni-bou-H-int} and \eqref{est-LqLp}, we obtain
\begin{align*}
\mathbb E\int_0^t\|u(r)\|_{H^1(M)}^2\,\d r
&\leq\liminf_{n\to\infty}
\mathbb E\int_0^t
\|u_{\varepsilon_n}(r)\|_{H^1(M)}^2\,\d r
\leq C_1,\\
\mathbb E\int_0^t\|u(r)\|_{H^{s,p}(M)}^q\,\d r
&\leq\liminf_{n\to\infty}
\mathbb E\int_0^t
\|u_{\varepsilon_n}(r)\|_{H^{s,p}(M)}^q\,\d r
\leq C_2(1+t),
\end{align*}
where $s=1-\alpha-\nu-1/q$ and $C_1,C_2$
are independent of $t$.

Hence, by Cauchy--Schwarz inequality,
\begin{align*}
\mathbb E\int_0^{t\wedge\tau_e}\|u(r)\|_{H^1(M)}\|u(r)\|_{H^{s,p}(M)}^{q/2}\,\d r
&\leq\Big(\mathbb E\int_0^t\|u(r)\|_{H^1(M)}^2\,\d r\Big)^{1/2}\Big(\mathbb E\int_0^t\|u(r)\|_{H^{s,p}(M)}^q\,\d r\Big)^{1/2}\\
&\leq(C_1C_2)^{1/2}(1+t)^{1/2}.
\end{align*}

Hence let $\delta\downarrow0$ in \eqref{Ito-L-2-pth-1}
and take expectations by Lebesgue DCT,  we obtain
\begin{align*}
 0\leq\mathbb{E}\|u(t\wedge\tau_e)\|_H^\rho &\leq\|u_0\|_H^\rho-\frac{\gamma\rho}{\epsilon}\mathbb{E}(t\wedge\tau_e)  +\frac{\gamma\rho C_\epsilon}{\epsilon}
  \mathbb{E}\int_0^{t\wedge\tau_e}\|u(r)\|_{H^1(M)}\|u(r)\|_{H^{s,p}(M)}^{q/2}\,\d r\\
 &\leq\|u_0\|_H^\rho-\frac{\gamma\rho}{\epsilon}\mathbb{E}(t\wedge\tau_e) +C(1+t)^{1/2},
\end{align*}
where $C$ is independent of $t$.
Consequently,
$\mathbb E(t\wedge\tau_e)\leq C'(1+t^{1/2})$
with $C'$ independent of $t$. Therefore,
\begin{align*}
\mathbb P(\tau_e>t)
\leq\frac{\mathbb E(t\wedge\tau_e)}{t}
\leq C'\frac{1+t^{1/2}}{t}\longrightarrow0
\quad\text{as }t\to\infty.
\end{align*}
It follows that
\begin{align*}
\mathbb P(\tau_e=\infty)
=\lim_{t\to\infty}\mathbb P(\tau_e>t)=0.
\end{align*}

\noindent  It remains to show that the solution stays at zero after $\tau_e$. Since $\mathbb P(\tau_e<\infty)=1$, the definition
of $\tau_e$ and the continuity of the mass $t\mapsto\|u(t)\|_H^2$ give
$\|u(\tau_e)\|_H^2=0$ almost surely. By \eqref{eq-mass-identity-u}, the mass is nonincreasing, and hence
\begin{align*}
0\leq\|u(t)\|_H^2
\leq\|u(\tau_e)\|_H^2=0
\end{align*}
almost surely  for all $t\geq\tau_e$.
Thus $u(t)=0$ in $H$ for all $t\geq\tau_e$,
almost surely.

\medskip

\noindent The proof of Theorem \ref{Th-main} is now completed.

\appendix
\renewcommand{\theequation}{\thesection.\arabic{equation}}
\section{Estimates for the sublinear damping}\label{sec-app}

\begin{lemma} Let $\alpha\in(0,1]$ and $\varepsilon>0$, with $u/|u|^\alpha:=0$ at $u=0$.
\begin{enumerate}
\item
For all $u_1, u_2 \in \mathbb{C}$,
\begin{align}\label{eq-101}
\operatorname{Re}\Big(\Big(\frac{u_1}{|u_1|^\alpha}-\frac{u_2}{|u_2|^\alpha}\Big)(\overline{u_1-u_2})\Big) \geq 0
\end{align}
\item  For all $u_1, u_2 \in \mathbb{C}$,
\begin{align}\label{eq-102}
\operatorname{Re}\!\left[
\bigl(g_\varepsilon(u_1)-g_\varepsilon(u_2)\bigr)(\overline{u_1-u_2})
 \right]\geq0.
\end{align}

\end{enumerate}
\end{lemma}
\begin{proof}
Let $h:[0,\infty)\to[0,\infty)$ be nondecreasing and define
$T(0)=0$ and $T(z)=z h(|z|)/|z|$ for $z\ne0$. Let $u_1,u_2\in\mathbb C$.
We may assume that $u_1,u_2\neq0$,
since the result follows directly if either is zero.  Using
$\Re(u_1\overline{u_2})\leq|u_1||u_2|$, we obtain
 \begin{align*}
\Re\big[(T(u_1)-T(u_2))\overline{u_1-u_2}\big]
\geq\big(h(|u_1|)-h(|u_2|)\big)(|u_1|-|u_2|)\geq0.
 \end{align*}
Taking $h(x)=x^{1-\alpha}$ and
$h(x)=x(x^2+\varepsilon)^{-\alpha/2}$ for $x>0$,
with $h(0)=0$ in both cases, proves
\eqref{eq-101} and \eqref{eq-102}, respectively.

\end{proof}

\begin{lemma}\label{lem-holder}

Let $0<\alpha<1$. For every $u_1,u_2\in\mathbb C$,
\begin{align}\label{eq-501}
 |g(u_1)-g(u_2)|\leq3|u_1-u_2|^{1-\alpha},
 \qquad g(0)=0.
\end{align}
Consequently, the Nemytskii map induced by $g$ is continuous from
$L^2(M)$ to $L^2(M)$. More precisely,
 \begin{align*}
 \|g(u)-g(v)\|_{L^2}
 \leq3\operatorname{vol}(M)^{\alpha/2}\|u-v\|_{L^2}^{1-\alpha}.
 \end{align*}

\end{lemma}

\begin{proof}
 Let $u_1,u_2\in \mathbb{C}$ with $u_1,u_2\neq 0$. Otherwise there is nothing to prove. By using the inequality for $0<\theta\leq 1$, $|t^{\theta}-s^{\theta}|\leq |t-s|^{\theta}$, for any $t,s\geq 0$, we have
 \begin{align*}
    \left|g(u_1)-g(u_2)\right|&\leq \left|  |u_1|^{1-\alpha}-|u_2|^{1-\alpha}\right|+\Big|    |u_2|^{1-\alpha}- |u_2|^{1-\alpha}\frac{\overline{u_1}}{|u_1|}\frac{u_2}{|u_2|} \Big|\\
    &\leq |u_1-u_2|^{1-\alpha}+    |u_2|^{1-\alpha} \Big|1- \frac{\overline{u_1}}{|u_1|}\frac{u_2}{|u_2|} \Big|^{1-\alpha} \Big|1- \frac{\overline{u_1}}{|u_1|}\frac{u_2}{|u_2|}  \Big|^{\alpha}\\
    &\leq|u_1-u_2|^{1-\alpha}+ 2^{\alpha} \Big| |u_2| -u_2\frac{\overline{u_1}}{|u_1|}\Big|^{1-\alpha}\\
     &\leq |u_1-u_2|^{1-\alpha}+2^{\alpha} 2^{1-\alpha}|u_1-u_2|^{1-\alpha}\\
     &=3|u_1-u_2|^{1-\alpha}.
 \end{align*}
\end{proof}

In the following lemma, we collect several properties of $g_\varepsilon$.
\begin{lemma}\label{Lemma-est-f-vep-1}Let $0<\alpha<1$ and $\varepsilon>0$.
\begin{enumerate}
\item[(i)] For all $u\in\mathbb{C}$, $$\frac{1}{(|u|^2+\varepsilon)^{\frac{\alpha}2}} \leq \frac{1}{\varepsilon^{\alpha/2}},\quad | g_{\varepsilon}(u)|\leq | g(u)|.$$
\item[(ii)] For all $u_1, u_2 \in \mathbb{C}$,
\begin{align}
&\left| g_{\varepsilon}\left(u_1\right)- g_{\varepsilon}\left(u_2\right)\right|\leq 3|u_1-u_2|^{1-\alpha}\label{Holder-conti-g-vep}\\
&\left| g_{\varepsilon}\left(u_1\right)- g_{\varepsilon}\left(u_2\right)\right| \leq 2\varepsilon^{-\alpha/2}\left|u_1-u_2\right| .\label{uni-eq-f-vep-201}
\end{align}
\item[(iii)]For  $u\in\mathbb C$,
\begin{align}\label{eq-311}
|g_\varepsilon(u)-g(u)|
\leq
\begin{cases}
|u|^{1-2\alpha}\varepsilon^{\alpha/2},&0<\alpha<1/2,\\
\varepsilon^{(1-\alpha)/2},&1/2\leq\alpha<1.
\end{cases}
\end{align}
\end{enumerate}
\end{lemma}

\begin{proof}
\begin{enumerate}
\item[(i)] This follows directly  from the fact that the function $[0,\infty)\ni x\mapsto \frac{1}{(x^2+\vep)^{\frac\alpha2}}\in [0,\infty)$ is decreasing for any $\vep$.

\item[(ii)] Put $\phi_\varepsilon(r)=r(r^2+\varepsilon)^{-\alpha/2}$.
This function is increasing and concave, vanishes at zero, and satisfies
$\phi_\varepsilon(r)\leq r^{1-\alpha}$. Hence, for $r_1\geq r_2\geq0$,
\begin{align*}
     0\leq\phi_\varepsilon(r_1)-\phi_\varepsilon(r_2)
 \leq\phi_\varepsilon(r_1-r_2)\leq(r_1-r_2)^{1-\alpha}.
\end{align*}
Together with $|g_\vep(u)|\leq |u|^{1-\alpha}$, the same argument given in Lemma \ref{lem-holder} used to prove the H\"older continuity of $g$ yields \eqref{Holder-conti-g-vep}.

We next prove the Lipschitz estimate for fixed $\varepsilon>0$.
If either argument is zero, the estimate follows from $|g_\varepsilon(z)|\leq\varepsilon^{-\alpha/2}|z|$. By symmetry, we may therefore assume that $0<|u_2|\leq|u_1|$.  Note that
\begin{align*}
 g_{\varepsilon}(u_1)- g_{\varepsilon}(u_2)=u_2\Big(\frac{1}{(|u_1|^2+\vep)^{\frac\alpha2}}-\frac{1}{(|u_2|^2+\vep)^{\frac\alpha2}}\Big)+(u_1-u_2) \frac{1}{(|u_1|^2+\vep)^{\frac\alpha2}} .
\end{align*}
By the mean value theorem, there exists $\delta\in(0,1)$ such that
\begin{align*}
\Big| \frac{1}{(|u_1|^2+\vep)^{\frac\alpha2}}-\frac{1}{(|u_2|^2+\vep)^{\frac\alpha2}}\Big|
&=\Big| \frac{\alpha(\delta|u_1|+(1-\delta)|u_2|)}{\big((\delta|u_1|+(1-\delta)|u_2|)^2+\varepsilon\big)^{\frac\alpha2+1}}(|u_1|-|u_2|)\Big|\\
&\leq \frac{1}{\big((\delta|u_1|+(1-\delta)|u_2|)^2+\varepsilon\big)^{\frac\alpha2+\frac12}}|u_1-u_2|\\
&\leq  \frac{1}{\big(|u_2|^2+\varepsilon\big)^{\frac\alpha2+\frac12}}|u_1-u_2|\leq  \frac{1}{\varepsilon^{\frac\alpha2}|u_2|}|u_1-u_2|.
\end{align*}
Here we used $0<\alpha<1$,
$\big||u_1|-|u_2|\big|\leq|u_1-u_2|$,
and $\delta|u_1|+(1-\delta)|u_2|\geq|u_2|$. It follows that
\begin{align*}
\big|  g_{\varepsilon}(u_1)- g_{\varepsilon}(u_2)\big|  \leq  2\varepsilon^{-\frac\alpha2} |u_1-u_2|.
\end{align*}

\item[(iii)]  The case $u=0$ is immediate. For $u\in\mathbb C\setminus\{0\}$,
observe that
\begin{align*}
\Big| g_{\varepsilon}(u)-\frac{u}{|u|^{\alpha}}\Big|&= |u| \Big| \frac{(|u|^2+\varepsilon)^{\frac\alpha2}- (|u|^2)^{\frac\alpha2}}{(|u|^2+\varepsilon)^{\frac\alpha2}|u|^{\alpha}}\Big|\leq  |u|^{1-\alpha}   \frac{\varepsilon^{\frac\alpha2}}{(|u|^2+\varepsilon)^{\frac\alpha2}}.
\end{align*}
If $0< \alpha< \frac12$, then we have
\begin{align*}
|u|^{1-\alpha}   \frac{\varepsilon^{\frac\alpha2}}{(|u|^2+\varepsilon)^{\frac\alpha2}}\leq  |u|^{1-\alpha}   \frac{\varepsilon^{\frac\alpha2}}{|u|^{\alpha}} =|u|^{1-2\alpha}  \varepsilon^{\frac\alpha2}
 \end{align*}
 If $\frac12\leq \alpha< 1$, then
 \begin{align*}
|u|^{1-\alpha}   \frac{\varepsilon^{\frac\alpha2}}{(|u|^2+\varepsilon)^{\frac\alpha2}}=|u|^{1-\alpha}   \frac{\varepsilon^{\frac\alpha2}}{(|u|^2+\varepsilon)^{\frac{1-\alpha}2}(|u|^2+\varepsilon)^{\frac{2\alpha-1}2}}\leq |u|^{1-\alpha}   \frac{\varepsilon^{\frac\alpha2}}{|u|^{1-\alpha}\varepsilon^{\alpha-\frac12}}=\varepsilon^{\frac12-\frac{\alpha}2}.
 \end{align*}

\end{enumerate}

\end{proof}

 \begin{lemma}\label{lem-301}
\begin{enumerate}
\item[(i)] For any $0<\alpha<1$ and $u_1, u_2 \in \mathbb{C}$ the following inequality holds true:
\begin{align}\label{826-1}
&\Big|\operatorname{Im}\Big( (\overline{u_1-u_2})\big(g(u_1)-g(u_2)\big)\Big)\Big| \leq  \frac{\alpha}{2 \sqrt{1-\alpha}} \operatorname{Re}\Big((\overline{u_1-u_2})\big(g(u_1)-g(u_2)\big)\Big).
\end{align}
\item[(ii)]
 Let $\varepsilon>0$.
For any $0<\alpha<1$ and $u_1, u_2 \in \mathbb{C}$ the following inequality holds true:
\begin{align}\label{826-2}
&\Big|\operatorname{Im}\Big( (\overline{u_1-u_2})\big(g_\vep(u_1)-g_\vep(u_2)\big)\Big)\Big| \leq  \frac{\alpha}{2 \sqrt{1-\alpha}} \operatorname{Re}\Big((\overline{u_1-u_2})\big(g_\vep(u_1)-g_\vep(u_2)\big)\Big).
\end{align}
\end{enumerate}
\end{lemma}

\begin{proof}
\begin{enumerate}
\item[(i)] Inequality \eqref{826-1}  is due to \cite[Lemma 2.2]{Lis+Perel-95}.
\item[(ii)] Inequality \eqref{826-2} will be established following the approach of \cite[Lemma 2.2]{Lis+Perel-95}.
If $u_1=0$ or $u_2=0$, the inequality is immediate. Assume henceforth that $u_1,u_2\ne0$.  Let $z_\varepsilon= (\overline{u_1-u_2})\big(g_\vep(u_1)-g_\vep(u_2)\big) $.
It follows that
\begin{align*}
&\operatorname{Re} z_{\varepsilon}= \frac{|u_1|^2}{  (|u_1|^2+\varepsilon)^{\alpha/2}  }+ \frac{|u_2|^2}{(|u_2|^2+\varepsilon)^{\alpha/2}}-|u_1||u_2|\cos\theta\Big(\frac{1}{(|u_1|^2+\varepsilon)^{\alpha/2}} +\frac{1}{(|u_2|^2+\varepsilon)^{\alpha/2}}\Big),\\
&\operatorname{Im} z_{\varepsilon}=-|u_1||u_2|\sin\theta\Big(\frac{1}{(|u_1|^2+\varepsilon)^{\alpha/2}}- \frac{1}{(|u_2|^2+\varepsilon)^{\alpha/2}} \Big),
\end{align*}
where $\theta=\operatorname{arg}(u_1\overline{u_2})$.
Let $s=|u_1|$ and $t=|u_2|$. By \eqref{eq-102}, we know that $\operatorname{Re} z_{\varepsilon}\geq 0$. Since $x\mapsto x(x^2+\varepsilon)^{-\alpha/2}$ is strictly increasing, the argument proving \eqref{eq-102} also gives $\operatorname{Re}z_\varepsilon>0$
whenever $|u_1|\neq|u_2|$. By symmetry, we may assume that $s\geq t\geq 0$. The case $s=t$ is trivial. We shall only consider the case $s>t$.

Define
\begin{align*}
F(s,t,\theta)&:=\frac{| \operatorname{Im} z_\vep |}{\operatorname{Re} z_\vep}
=\frac{ \left| \left( (s^2+\vep)^{-\alpha/2} -( t^2+\vep)^{-\alpha/2} \right) s t \sin \theta \right| }{ s^{2}(s^2+\vep)^{-{\alpha}/2} +t^{2}(t^2+\vep)^{-\alpha/2} - s t \left( (s^2+\vep)^{-\alpha/2} + (t^2+\vep)^{-\alpha/2}  \right) \cos \theta }.
\end{align*}
To prove the inequality, it is equivalent to showing
\begin{align}\label{eq-F-1}
\sup_{s>t\geq0} \sup_{\theta \in (-\pi, \pi]} F(s, t, \theta)^{2} \leqslant \frac{\alpha^2}{4 (1 - \alpha)}.
\end{align}
Observe that
\begin{align*}
    F(s, t, \theta)^{2}=\frac{m^2(1-c^2)}{(a-bc)^2}
\end{align*}
where $m=((s^2+\vep)^{-\alpha/2} -( t^2+\vep)^{-\alpha/2} ) s t $, $a= s^{2}(s^2+\vep)^{-{\alpha}/2} +t^{2}(t^2+\vep)^{-\alpha/2}$, $b= s t \left( (s^2+\vep)^{-\alpha/2} + (t^2+\vep)^{-\alpha/2}  \right) $ and $c=\cos\theta$. Consider the right hand side as a function of $c$.

Optimizing $F(s, t, \theta)$ with respect to $c=\cos \theta$, the maximum occurs at $\cos \theta=c=\frac{b}a\in[0,1]$. It follows that
\begin{align*}
\max_{\theta \in (-\pi, \pi]} F(s, t, \theta)^{2} =\frac{ m^2}{a^2-b^2}=\frac{((s^2+\vep)^{-\alpha/2} -( t^2+\vep)^{-\alpha/2} )^2 s^2 t^2  }{(s^2-t^2)[s^2(s^2+\vep)^{-\alpha}-t^2(t^2+\vep)^{-\alpha}]  }:=\frac{A}{B}.
\end{align*}
Observe that by applying the Cauchy-Schwarz inequality, we have
\begin{align*}
\big((s^2+\vep)^{-\alpha/2} -( t^2+\vep)^{-\alpha/2} \big)^2
&=\alpha^2 \Big( \int_{\sqrt{t^2+\vep}}^{\sqrt{s^2+\vep}}z^{-\alpha-1}\d z\Big)^2\\
&\leq \alpha^2\Big( \int_{\sqrt{t^2+\vep}}^{\sqrt{s^2+\vep}}z^{1-2\alpha}\d z\Big) \Big( \int_{\sqrt{t^2+\vep}}^{\sqrt{s^2+\vep}}z^{-3}\d z\Big)\\
&= \frac{\alpha^2}{4(1-\alpha)}\Big( (s^2+\vep)^{1-\alpha}-(t^2+\vep)^{1-\alpha} \Big)\Big( (t^2+\vep)^{-1} -(s^2+\vep)^{-1} \Big).
\end{align*}

Note that for every $\vep>0$ ,
\begin{align*}
  \big( (t^2+\vep)^{-1} -(s^2+\vep)^{-1} \big)s^2t^2\leq   \big( (t^2+\vep)^{-1} -(s^2+\vep)^{-1} \big)(s^2+\vep)(t^2+\vep)  =s^2-t^2.
  \end{align*}
Hence
\begin{align*}
 A&\leq  \frac{\alpha^2}{4(1-\alpha)}\big[ (s^2+\vep)^{1-\alpha}-(t^2+\vep)^{1-\alpha} \big] (s^2-t^2)\\
  &=\frac{\alpha^2}{4(1-\alpha) }[s^2(s^2+\vep)^{-\alpha}-t^2(t^2+\vep)^{-\alpha}+\vep( (s^2+\vep)^{-\alpha}-(t^2+\vep)^{-\alpha})]  (s^2-t^2)\\
 &\leq \frac{\alpha^2}{4(1-\alpha) }[s^2(s^2+\vep)^{-\alpha}-t^2(t^2+\vep)^{-\alpha}]  (s^2-t^2)\\
 &=\frac{\alpha^2}{4(1-\alpha) }B.
\end{align*}
Hence \eqref{eq-F-1} holds.
\end{enumerate}
\end{proof}

\begin{lemma}Assume that condition \eqref{assm-b} holds. Let  $\vep>0$ and $u_1,u_2\in L^2(M)$. Then
\begin{enumerate}
\item for any $u\in H^1(M)$ with $\Delta u \in L^2(M)$, we have
\begin{align}\label{eq-302}
\operatorname{Re}\Big(-(\gamma+\i \eta) \int_{M} g_{\varepsilon}(u) \overline{\Delta u} \mathrm{~d} x\Big) \geqslant 0;
\end{align}
\item  for any $u\in H^1(M)$ with $\Delta u \in L^2(M)$, we have
\begin{align}\label{eq-303}
\operatorname{Re}\Big(-(\gamma+\i \eta) \int_{M} g(u) \overline{\Delta u} \mathrm{~d} x\Big) \geqslant 0;
\end{align}
\item If $(g_\vep(u_1)-g_\vep(u_2))(\overline{u_1-u_2}) \in L^1(M)$, then
\begin{align}\label{eq-314}
\operatorname{Re}\Big((\gamma+\i \eta) \int_{M} (g_\vep(u_1)-g_\vep(u_2)) \overline{ u_1-u_2} \mathrm{~d} x\Big) \geqslant 0;
\end{align}

\item If $(g(u_1)-g(u_2))(\overline{u_1-u_2}) \in L^1(M)$, then
\begin{align}\label{eq-304}
\operatorname{Re}\Big((\gamma+\i \eta) \int_{M} (g(u_1)-g(u_2)) \overline{ u_1-u_2} \mathrm{~d} x\Big) \geqslant 0.
\end{align}

\end{enumerate}

\end{lemma}

\begin{proof}
\begin{enumerate}
\item[(1)]
Observe that
\begin{align*}
\partial_j g_\vep(u)
&=\frac{1}{(|u|^2+\vep)^{\alpha/2}}
\left(
\partial_j u
-\frac{\alpha u\operatorname{Re}(\bar u\partial_j u)}
{|u|^2+\vep}
\right).
\end{align*}
Moreover, a direct computation gives
\begin{align*}
&\left|
\partial_j u
-\frac{\alpha u\operatorname{Re}(\bar u\partial_j u)}
{|u|^2+\vep}
\right|^2 =
|\partial_j u|^2
-\frac{\alpha\big(2\vep+(2-\alpha)|u|^2\big)}
{(|u|^2+\vep)^2}
\big(\operatorname{Re}(\bar u\partial_j u)\big)^2\le |\partial_j u|^2,
\end{align*}
where we have used $0<\alpha\le1$.
Consequently,
\begin{align}\label{eq-82401}
|\nabla g_\vep(u)|
\le \vep^{-\alpha/2}|\nabla u|.
\end{align}

It follows that
\begingroup\small
\begin{align*}
&\Re\Big(-(\gamma+\i \eta) \int_{M} g_{\varepsilon}(u) \overline{\Delta u} \mathrm{~d} x\Big)\\
&=\Re\Big((\gamma+\i \eta) \int_{M} \nabla g_{\varepsilon}(u)\cdot\overline{\nabla u} \mathrm{~d} x\Big)\\
&=\gamma \vep  \int_{M}\frac{|\nabla u|^2  }{(|u|^2+\vep)^{1+\frac{\alpha}2}} \mathrm{~d} x  +\int_{M}\frac{\gamma(1-\alpha)|\Re( u \overline{\nabla u}) |^2+\gamma |\Im(u\overline{\nabla u})|^2 +\eta\alpha \Re( u \overline{\nabla u})\cdot\Im( u \overline{\nabla u}) }{(|u|^2+\vep)^{1+\frac{\alpha}2}} \mathrm{~d} x ,
\end{align*}
\endgroup
where  we used $|\nabla u|^2|u|^2=|\Re(u\overline{\nabla u})|^2+ |\Im(u\overline{\nabla u})|^2$.
Observe that by condition \eqref{assm-b} and Young's inequality,
\begin{align*}
    &\gamma(1-\alpha)|\Re( u \overline{\nabla u}) |^2+\gamma |\Im(u\overline{\nabla u})|^2 +\eta\alpha \Re( u \overline{\nabla u})\cdot\Im( u \overline{\nabla u})\\
    &=\big(\gamma-\frac{|\eta|\alpha}{2\sqrt{1-\alpha}}  \big)(1-\alpha)|\Re( u \overline{\nabla u}) |^2+\big(\gamma-\frac{|\eta|\alpha}{2\sqrt{1-\alpha}}  \big) |\Im(u\overline{\nabla u})|^2 \\
    &\quad +\frac{|\eta|\alpha\sqrt{1-\alpha}}{2}|\Re( u \overline{\nabla u}) |^2+  \frac{|\eta|\alpha}{2\sqrt{1-\alpha}}|\Im(u\overline{\nabla u})|^2+\eta\alpha \Re( u \overline{\nabla u})\cdot\Im( u \overline{\nabla u})\\
    &\geq \big(\gamma-\frac{|\eta|\alpha}{2\sqrt{1-\alpha}}  \big)(1-\alpha)|\nabla u|^2|u|^2+\big(\gamma-\frac{|\eta|\alpha}{2\sqrt{1-\alpha}}  \big)\alpha |\Im(u\overline{\nabla u})|^2.
\end{align*}
Hence
\begin{align}
&\Re\Big(-(\gamma+\i \eta) \int_{M} g_{\varepsilon}(u) \overline{\Delta u} \mathrm{~d} x\Big)\nonumber\\
&\geq \big(\gamma-\frac{|\eta|\alpha}{2\sqrt{1-\alpha}}  \big)(1-\alpha)\int_M \frac{ |\nabla u|^2|u|^2}{(|u|^2+\vep)^{1+\frac{\alpha}2}} \mathrm{~d} x+\gamma \vep  \int_{M}\frac{|\nabla u|^2  }{(|u|^2+\vep)^{1+\frac{\alpha}2}} \mathrm{~d} x \nonumber\\
&\geq \big(\gamma-\frac{|\eta|\alpha}{2\sqrt{1-\alpha}}  \big)(1-\alpha)\int_M \frac{ |\nabla u|^2}{(|u|^2+\vep)^{\frac{\alpha}2}} \mathrm{~d} x \label{eq-sub-inq-826}\\
&\geq 0.\nonumber
\end{align}

\item[(2)]  By \eqref{eq-82401},  if $u\in H^1(M)$, then $g_\vep(u)\in H^1(M)$. Since $u\in H^1(M)$, $u$ is defined almost everywhere on $M$. Thus  $g_{\vep}(u(x))\rightarrow g(u(x))$  for almost every $x\in M$, including points where $u(x)=0$.  Since $M$ has finite volume and $0<\alpha<1$, H\"older's inequality gives $g(u)\in L^2(M)$.
Together with the assumption $\Delta u\in L^2(M)$, Cauchy--Schwarz inequality yields $|u|^{1-\alpha}|\Delta u|\in L^1(M)$.  The bound $|g_\vep(u)|\leq|g(u)|$  and the Lebesgue DCT  give
$$\int_M g_{\varepsilon}(u) \overline{\Delta u}\, \d x \rightarrow \int_M g(u) \overline{\Delta u}\, \d x.$$ Since the limit of a sequence of non-negative real numbers is nonnegative, \eqref{eq-303} holds.

\item[(3)]Since  $u_1,u_2\in L^2(M)$, by \eqref{uni-eq-f-vep-201}, we have $ (g_\vep(u_1)-g_\vep(u_2))( \overline{ u_1-u_2} )\in L^1(M) $.
By using Lemma \ref{lem-301}, we infer
\begin{align*}
&\operatorname{Re}\Big((\gamma+\i \eta) \int_{M} (g_\vep(u_1)-g_\vep(u_2)) \overline{ u_1-u_2} \mathrm{~d} x\Big) \\
&\geq \Big(\gamma -|\eta| \frac{\alpha}{2 \sqrt{1-\alpha}} \Big)\Re\Big(          \int_{M} (g_\vep(u_1)-g_\vep(u_2)) \overline{ u_1-u_2} \mathrm{~d} x\Big)\\
&\geq  0,
\end{align*}
where we also used condition \eqref{assm-b} and \eqref{eq-102}.
\item[(4)] Since $g(u_1),g(u_2)\in L^2(M)$, the integrand in  \eqref{eq-304} belongs to $L^1(M)$. Using $|g_\vep(u_j)|\leq|g(u_j)|$, $j=1,2$, Lebesgue DCT in \eqref{eq-314} proves \eqref{eq-304}.
\end{enumerate}
\end{proof}

\section*{Acknowledgment}
  This work is supported by National Key R\&D Program of China \allowbreak (Nos.  2024YFA1012301, \allowbreak 2022YFA1006001).

 The research of Jianliang Zhai is supported by National Natural Science Foundation of China (No. 12371151, 12131019),  the Fundamental Research Funds for the Central Universities(USTC) \allowbreak(WK3470000031, WK0010000081\allowbreak).

\section*{Declarations}

\noindent 	\textbf{Ethical Approval:}   Not applicable

\noindent  \textbf{Conflict of Interest: } On behalf of all authors, the corresponding author states that there is no conflict of interest.

\noindent 	\textbf{Authors' contributions:} All authors have contributed equally.

\noindent \textbf{Data Availability Statement and materials:} Not applicable.

\end{document}